\documentclass[11pt,a4paper]{article}
\usepackage[margin=25mm,headheight=14pt]{geometry}
\usepackage[T1]{fontenc}
\usepackage{amsmath,amssymb,amsthm,mathtools}
\usepackage{newtxtext,newtxmath}
\usepackage{enumitem,microtype}
\usepackage{array,booktabs}
\usepackage[nocompress]{cite}
\usepackage{indentfirst}
\usepackage{xcolor}
\usepackage[hypertexnames=false]{hyperref}
\definecolor{linkblue}{HTML}{254C68}
\hypersetup{colorlinks=true,linkcolor=linkblue,citecolor=linkblue,urlcolor=linkblue}
\usepackage{aliascnt}
\usepackage[capitalize,nameinlink,sort]{cleveref}
\crefname{equation}{}{}

\DeclareMathAlphabet{\mathsfit}{OT1}{\sfdefault}{m}{it}
\SetMathAlphabet{\mathsfit}{bold}{OT1}{\sfdefault}{b}{it}

\newtheorem{theorem}{Theorem}[section]

\crefname{maintheorem}{Theorem}{Theorems}
\newaliascnt{lemma}{theorem}
\newtheorem{lemma}[lemma]{Lemma}
\aliascntresetthe{lemma}
\newaliascnt{proposition}{theorem}
\newtheorem{proposition}[proposition]{Proposition}
\aliascntresetthe{proposition}
\newaliascnt{corollary}{theorem}
\newtheorem{corollary}[corollary]{Corollary}
\aliascntresetthe{corollary}
\theoremstyle{definition}
\newaliascnt{definition}{theorem}
\newtheorem{definition}[definition]{Definition}
\aliascntresetthe{definition}
\theoremstyle{remark}
\newaliascnt{remark}{theorem}
\newtheorem{remark}[remark]{Remark}
\aliascntresetthe{remark}
\numberwithin{equation}{section}

\providecommand{\C}{\mathbb{C}}
\providecommand{\Z}{\mathbb{Z}}

\NewDocumentCommand{\llrr}{O{1}O{n}}{\left\lBrack #1,#2\right\rBrack}
\DeclareMathOperator{\Der}{Der}

\setlist{topsep=5pt,itemsep=3pt,parsep=0pt,leftmargin=2em,listparindent=2em}
\allowdisplaybreaks[4]

\title{\bfseries Simple modules over the contact \\ superconformal algebras  $\mathcal{K}(n)$ for $n\geq 4$}

\author{Jinxin Hu$^1$ and Rencai L\"u$^2$}
\date{}
\begin{document}
\footnotetext[1]{J. Hu, Department of Mathematics, Soochow University, Suzhou 215506, China,
{\em E-mail address }: \url{20244007004@stu.suda.edu.cn}}
\footnotetext[2]{R. L\"u, Department of Mathematics, Soochow University, Suzhou 215506, China,
{\em E-mail address }: \url{rlu@suda.edu.cn}}
\maketitle

\begin{abstract}
For \(n\geq4\), let \(\mathcal K(1,n)\) be the Lie superalgebra of
contact vector fields with coefficients in
\(A_{1,n}=\C[t^{\pm1}]\otimes\Lambda(n)\), where $\Lambda(n)$ is the Grassmann superalgebra on \(n\) odd generators.
Write \(\mathcal K(n)=\mathcal K(1,n)\) for \(n>4\) and
\(\mathcal K(4)=\mathcal K'(1,4)
=[\mathcal K(1,4),\mathcal K(1,4)]\).
We study a family of tensor modules for \(\mathcal K(n)\), each
constructed from a module over the Laurent Weyl superalgebra 
and a module over the orthogonal Lie algebra.
We give a
sufficient condition for tensor modules to be simple over \(\mathcal K(n)\).
In certain exceptional cases, we use two contact complexes to study
the submodule structure of the corresponding tensor modules and
identify simple submodules and quotients of these modules.
Combining our results on tensor modules with the classification results
due to C.~Mart\'inez, O.~Mathieu and E.~Zelmanov, we obtain an explicit
realization of every simple cuspidal \(\mathcal K(n)\)-module in the
Neveu--Schwarz grading as a tensor module or a simple subquotient of one.
\end{abstract}


\section{Introduction}
\label{sec:introduction}

We denote by $\mathbb{Z}$, $\mathbb{Z}_+$
and $\mathbb{C}$ the set of all integers, nonnegative integers and complex numbers, respectively.

The Neveu--Schwarz and Ramond algebras arose in early string theory
as supersymmetric extensions of the Virasoro algebra
\cite{NeveuSchwarz,Ramond}. In the superspace formulation of
two-dimensional conformal field theory, the orthogonal series of
extended superconformal symmetries has a geometric realization by
contact vector fields \cite{Schoutens,KacVanDeLeur}. 

Let \(A_{1,n}=\C[t^{\pm1}]\otimes\Lambda(n)\), 
where $\Lambda(n)$ is the Grassmann superalgebra on \(n\) odd generators. The Laurent polynomial vector fields over $A_{1,n}$ form the Lie superalgebra
\[
\mathcal W(1,n)
\coloneqq
\Der(A_{1,n})
=
A_{1,n}\frac{\partial}{\partial t}
\oplus
\bigoplus_{i=1}^{n}
A_{1,n}\frac{\partial}{\partial\xi_i}.
\]
The standard contact distribution is the \(A_{1,n}\)-submodule
of \(\mathcal{ W}(1,n)\) generated by the odd
vector fields
\[
  \mathscr D_i
  =\frac{\partial}{\partial\xi_i}
   +\xi_i\frac{\partial}{\partial t}
  \qquad(1\leq i\leq n).
\]
The contact Lie superalgebra \(\mathcal K(1,n)\) consists of the
vector fields that preserve this distribution. Thus
\[
  \mathcal K(1,n)
  =
  \left\{
    X\in\mathcal{W}(1,n)
    \ \middle|\
    [X,\mathscr D_i]\in\sum_{j=1}^{n}A_{1,n}\mathscr D_j
    \text{ for every }1\leq i\leq n
  \right\}.\]
For \(n\ne 4\), the algebra \(\mathcal K(1,n)\) is simple, while for
\(n=4\) its derived algebra \(\mathcal K'(1,4)\) is a simple ideal
of codimension one \cite{KacVanDeLeur}. 
For convenience, write $\mathcal{K}(n)=\mathcal K(1,n)$ for $n\ne 4$ and $\mathcal{K}(4)=\mathcal K^\prime(1,4)$.

The contact Lie superalgebras \(\mathcal K(n)\) appear both in the
conjectural classification of \(\Z\)-graded superconformal algebras
proposed by Kac and van de Leur \cite{KacVanDeLeur}
and in the classification theorem of Chen, Liu and Yang
\cite{ChenLiuYang}. The classification of finite simple
Lie conformal superalgebras by Fattori and Kac
\cite{FattoriKac} includes the corresponding contact series.
The contact series also enters the construction of supersymmetric
vertex algebras and the study of superconformal symmetries in string theory.
For \(n>4\), Heluani and Kac used the contact Lie superalgebra
\(\mathcal K(n)\) to construct a supersymmetric vertex algebra
generated by a single superfield \cite{HeluaniKac}.
For \(n=4\), the coefficient algebra of the large \(N=4\) Lie
conformal superalgebra is a one-dimensional central extension of
\(\mathcal K(4)\) \cite{FattoriKac}.
Gukov, Martinec, Moore and Strominger used this large \(N=4\)
superconformal symmetry to test proposed holographic duals of
string theory on \(\mathrm{AdS}_3\times S^3\times S^3\times S^1\)
\cite{GukovMartinecMooreStrominger}.

Tensor modules for Lie algebras of vector fields arise from the
action of vector fields on tensor fields.
Algebraic constructions of such modules go back to Shen's mixed
products for Lie algebras of Cartan type \cite{Shen1986} and to
Larsson's work on representations of Lie algebras of vector fields
\cite{Larsson1992}. For Witt superalgebras, Xue and Wang
\cite{XueWang} studied tensor modules constructed from a module
over a Weyl superalgebra and a module over a general linear Lie
superalgebra. For the special series, Hu, L\"u and Wang
\cite{HuLuWang} studied the corresponding tensor modules over
\(\mathcal S'(1,n)\).
Cai and L\"u studied simple bounded modules for the contact series
with \(N\ne4\) and described the simple quotients of tensor modules
for \(N=2,3\) \cite{CaiLu}.

In this paper, we study tensor modules for \(\mathcal K(n)\),
\(n\geq4\). Our starting point is Larsson's formula for the
action of contact vector fields on tensor fields
\cite{Larsson2001}. This formula gives
a \(\mathcal K(n)\)-module structure on \(F(P,M)=P\otimes M\) for
any module \(P\) over the Laurent Weyl superalgebra \(K_{1,n}\)
and any module \(M\) over
\(\mathfrak{cso}(n)=\mathfrak{so}(n)\oplus\C H\), where \(H\) is
central. When \(P\) and \(M\) are simple, we give a sufficient
condition for \(F(P,M)\) to be simple. For the exceptional
cases, we use two contact
complexes to identify simple submodules and quotients of \(F(P,M)\).
As an application, we give an explicit realization of every simple
cuspidal \(\mathcal K(n)\)-module in the Neveu--Schwarz grading.

The rest of the paper is organized as follows.
In \cref{sec:preliminaries}, we introduce the background and notation
needed in this paper.
In \cref{sec:tensor-simplicity}, we construct the tensor modules
and give a sufficient
condition for simplicity. This
criterion leaves two families of exceptional cases for which
reducibility can occur.
In \cref{sec:contact-complexes}, we construct the positive and negative
contact complexes associated with these two families.
In \cref{sec:positive-submodule-structure,sec:negative-submodule-structure},
we study the submodule structure of the tensor modules in the positive
and negative contact complexes.
In \cref{sec:derived-contact-n4}, we establish the corresponding
simplicity and submodule results upon restriction to
\(\mathcal K'(1,4)\).
Finally, in \cref{sec:cuspidal-modules}, we apply these results to
realize all simple cuspidal \(\mathcal K(n)\)-modules in the
Neveu--Schwarz grading. The resulting list is given in
\cref{thm:cuspidal-module-list}.

\section{Preliminaries}
\label{sec:preliminaries}

In this section, \(n\) is a positive integer unless a more
restrictive range is specified.
Put \(\Z_2=\{\bar0,\bar1\}\).
A superspace is a \(\Z_2\)-graded vector space
\(V=V_{\bar0}\oplus V_{\bar1}\).
A nonzero vector \(v\in V_\alpha\), where \(\alpha\in\Z_2\),
is called homogeneous of parity (or \(\Z_2\)-degree)
\(|v|=\alpha\).
It is called even if \(\alpha=\bar0\) and odd
if \(\alpha=\bar1\).
Whenever \(|v|\) is used, \(v\) is understood to be homogeneous.
In any associative superalgebra, the supercommutator is
defined by
\[
[X,Y]=XY-(-1)^{|X||Y|}YX
\]
for homogeneous \(X,Y\).

A linear map \(\varphi\colon V\to W\) between superspaces
is homogeneous of parity \(\alpha\in\Z_2\) if
\[
\varphi(V_\beta)\subseteq W_{\alpha+\beta}
\qquad\text{for every }\beta\in\Z_2.
\]
Such a map is even when \(\alpha=\bar0\) and odd when
\(\alpha=\bar1\).

For a supermodule $V$ over a Lie or associative superalgebra $\mathfrak a$,
let $\Pi V$ denote its parity change, with
\begin{align*}
(\Pi V)_\alpha
&\coloneqq V_{\alpha+\bar1},
\\
x\cdot\Pi(v)
&\coloneqq(-1)^{|x|}\Pi(x\cdot v),
\end{align*}
where $\alpha\in\Z_2$, $x\in\mathfrak a$ is homogeneous,
and $\Pi(v)$ denotes $v\in V$ viewed in $\Pi V$.

For integers \(a\leq b\), we write
\(\llrr[a][b]\coloneqq\{a,a+1,\ldots,b\}\).

\subsection{The Laurent superalgebra and the Witt superalgebra}
\label{subsec:laurent-witt}

Let \(\Lambda(n)\) be the Grassmann superalgebra on \(n\) odd generators \(\xi_1,\ldots,\xi_n\), and
let $A_{1,n}
\coloneqq
\C[t^{\pm1}]\otimes\Lambda(n)$ be the supercommutative algebra.

All derivatives with respect to the odd variables are left
derivatives. Thus, for homogeneous \(a,b\in A_{1,n}\),
\[
\frac{\partial(ab)}{\partial\xi_i}
=
\frac{\partial(a)}{\partial\xi_i}b
+
(-1)^{|a|}a\frac{\partial(b)}{\partial\xi_i}.
\]

For \(I=\{i_1,\ldots,i_r\}\subseteq\llrr\), with
\(i_1<\cdots<i_r\), put
\[
\xi_I=\xi_{i_1,\ldots,i_r}\coloneqq\xi_{i_1}\cdots\xi_{i_r}\in \Lambda(n),
\qquad
\xi_\varnothing\coloneqq1.
\]
We write \(|I|\) for the cardinality of \(I\).
The algebra \(A_{1,n}\) is supercommutative:
\[
ab=(-1)^{|a||b|}ba
\]
for homogeneous \(a,b\in A_{1,n}\).

The Witt Lie superalgebra is
\[
\mathcal W(1,n)
\coloneqq
\Der(A_{1,n})
=
A_{1,n}\frac{\partial}{\partial t}
\oplus
\bigoplus_{i=1}^{n}
A_{1,n}\frac{\partial}{\partial\xi_i},
\]
which has the standard basis
\[
\left\{
t^m\xi_I\frac{\partial}{\partial t},
\;
t^m\xi_I\frac{\partial}{\partial\xi_i}
\;\middle|\;
m\in\Z,\ I\subseteq\llrr,\ 1\leq i\leq n
\right\}.
\]
For homogeneous \(f,g\in A_{1,n}\) and coordinate derivations
\(\partial,\partial'\in
\{\frac{\partial}{\partial t},
\frac{\partial}{\partial\xi_1},\ldots,
\frac{\partial}{\partial\xi_n}\}\), we have
\[
[f\partial,g\partial']
=
f\partial(g)\partial'-
(-1)^{(|f|+|\partial|)(|g|+|\partial'|)}
g\partial'(f)\partial.
\]

\subsection{The contact Lie superalgebra}
\label{subsec:standard-contact}

For \(1\leq i\leq n\), put
\[
\mathscr D_i
\coloneqq
\frac{\partial}{\partial\xi_i}
+
\xi_i\frac{\partial}{\partial t}\in \mathcal{W}(1,n).
\]
Consider the linear map $\kappa:A_{1,n}\rightarrow \mathcal{W}(1,n)$ given by
\begin{align*}
\kappa(f)
\coloneqq{}&
2f\frac{\partial}{\partial t}
+
(-1)^{|f|}
\sum_{i=1}^{n}
\mathscr D_i(f)\mathscr D_i\\
={}&
\left(
2f-\sum_{i=1}^{n}
\xi_i\frac{\partial(f)}{\partial\xi_i}
\right)
\frac{\partial}{\partial t}
\\
&+
(-1)^{|f|}
\sum_{i=1}^{n}
\left(
\xi_i\frac{\partial(f)}{\partial t}
+
\frac{\partial(f)}{\partial\xi_i}
\right)
\frac{\partial}{\partial\xi_i},
\end{align*}
where \(f\in A_{1,n}\) is homogeneous.

Define the contact bracket $\{\cdot,\cdot\}_\kappa : A_{1,n}\times  A_{1,n}\rightarrow A_{1,n}$ by
\begin{align*}
\{f,g\}_\kappa
\coloneqq{}&
\kappa(f)(g)
-
2\frac{\partial(f)}{\partial t}g
\\
={}&
2f\frac{\partial(g)}{\partial t}
-
2\frac{\partial(f)}{\partial t}g
+
(-1)^{|f|}
\sum_{i=1}^{n}
\mathscr D_i(f)\mathscr D_i(g),
\end{align*}
where \(f,g\in A_{1,n}\) are homogeneous.
Then
\[
[\kappa(f),\kappa(g)]
=
\kappa\bigl(\{f,g\}_\kappa\bigr),\quad(f,g\in  A_{1,n}).
\]

The contact Lie superalgebra \(\mathcal K(1,n)\) is the subalgebra of
\(\mathcal W(1,n)\) consisting of all elements of the form \(\kappa(f)\)
with \(f\in A_{1,n}\). A basis of \(\mathcal K(1,n)\) is
\[
  \left\{\kappa(t^m\xi_I)\;\middle|\;m\in\Z,\ I\subseteq\llrr\right\}.
\]

We recall the following result from
\cite{KacVanDeLeur}.

\begin{theorem}[{[\citen{KacVanDeLeur}]}]
\label{thm:contact-simplicity}
The Laurent contact Lie superalgebra \(\mathcal K(1,n)\)
is simple for \(n\ne 4\).
For \(n=4\), its derived algebra
\[
\mathcal K'(1,4)
\coloneqq
[\mathcal K(1,4),\mathcal K(1,4)]
\]
is simple and has codimension one in \(\mathcal K(1,4)\).
More precisely, we have
\[
\mathcal K(1,4)
=
\mathcal K'(1,4)
\oplus
\C\,\kappa(t^{-1}\xi_{\llrr[1][4]}).
\]
\end{theorem}

\subsection{The Weyl superalgebra}
\label{subsec:weyl-superalgebra}

The Laurent Weyl superalgebra \(K_{1,n}\) is the unital
associative superalgebra generated by
\[
t,\ t^{-1},\ \xi_1,\ldots,\xi_n,\quad
\frac{\partial}{\partial t},\quad
\frac{\partial}{\partial\xi_1},\ldots,
\frac{\partial}{\partial\xi_n}.
\]
The generators \(t,t^{-1},\frac{\partial}{\partial t}\)
are even, while
\(\xi_i,\frac{\partial}{\partial\xi_i}\) are odd.
The generators satisfy
\[
tt^{-1}=t^{-1}t=1,
\quad
\left[\frac{\partial}{\partial t},t\right]=1,
\quad
[t,\xi_i]=
\left[t,\frac{\partial}{\partial\xi_i}\right]
=0,
\quad
\left[\frac{\partial}{\partial t},\xi_i\right]
=
\left[
\frac{\partial}{\partial t},
\frac{\partial}{\partial\xi_i}
\right]
=0,
\]
and
\begin{align*}
\xi_i\xi_j+\xi_j\xi_i
&=0,
\\
\frac{\partial}{\partial\xi_i}
\frac{\partial}{\partial\xi_j}
+
\frac{\partial}{\partial\xi_j}
\frac{\partial}{\partial\xi_i}
&=0,
\\
\frac{\partial}{\partial\xi_i}\xi_j
+
\xi_j\frac{\partial}{\partial\xi_i}
&=\delta_{i,j},
\end{align*}
where $1\leq i,j\leq n$.

A basis of \(K_{1,n}\) consists of the
normally ordered monomials
\[
t^m\xi_I
\left(\frac{\partial}{\partial t}\right)^r
\frac{\partial}{\partial\xi_{j_1}}\cdots
\frac{\partial}{\partial\xi_{j_s}},
\]
where \(m\in\Z\), \(r\in\Z_{\geq0}\), \(I\subseteq\llrr\),
and \(1\leq j_1<\cdots<j_s\leq n\), with the empty product
understood as \(1\).

The supercommutator makes the Weyl superalgebra \(K_{1,n}\) a Lie
superalgebra.
In this sense, we have the inclusions of Lie superalgebras
\[
\mathcal K(1,n)
\subseteq
\mathcal W(1,n)
\subseteq
K_{1,n}.
\]

\subsection{Orthogonal Lie algebra and highest-weight modules}
\label{subsec:matrix-coefficient-algebras}
\label{subsec:cartan-highest-weights}

Let \(E_{i,j}\) denote the standard \(n\times n\) matrix units and put
\[
  R_{i,j}\coloneqq E_{i,j}-E_{j,i}
  \qquad(1\leq i,j\leq n).
\]
The orthogonal Lie algebra is
\[
  \mathfrak{so}(n)
  =\{B\in\operatorname{Mat}_n(\C)\mid B^{\mathsf T}=-B\}
  =\bigoplus_{1\leq i<j\leq n}\C R_{i,j}.
\]
Let
\[
  \mathfrak{cso}(n)\coloneqq\mathfrak{so}(n)\oplus\C H,
\]
where \(H\) is central.

For the remainder of this subsection, assume \(n\geq3\).
Put \(\mathsf r=\lfloor n/2\rfloor\) and \(\mathrm i=\sqrt{-1}\).
We take
\[
  \mathfrak h_{\mathfrak{so}}
  =\bigoplus_{a=1}^{\mathsf r}\C\mathsf h_a,
  \qquad
  \mathsf h_a=\mathrm iR_{2a-1,2a}
  \quad(1\leq a\leq\mathsf r)
\]
as a Cartan subalgebra of \(\mathfrak{so}(n)\). Let
\(\varepsilon_1,\ldots,\varepsilon_{\mathsf r}\in
\mathfrak h_{\mathfrak{so}}^*\) be the dual basis, so that
\(\varepsilon_a(\mathsf h_b)=\delta_{a,b}\).
We choose the positive root system
\[
  \Delta^+
  =\{\varepsilon_a\pm\varepsilon_b\mid 1\leq a<b\leq\mathsf r\}
  \cup
  \begin{cases}
    \varnothing, & n=2\mathsf r,\\
    \{\varepsilon_a\mid 1\leq a\leq\mathsf r\}, & n=2\mathsf r+1.
  \end{cases}
\]
For each \(\alpha\in\Delta^+\cup(-\Delta^+)\), let
\[
  \mathfrak{so}(n)_\alpha
  =\left\{X\in\mathfrak{so}(n)\ \middle|\
    [\mathsf h_a,X]=\alpha(\mathsf h_a)X
    \quad(1\leq a\leq\mathsf r)\right\}.
\]
Putting
\[
  \mathfrak n^\pm
  =\bigoplus_{\alpha\in\Delta^+}\mathfrak{so}(n)_{\pm\alpha},
\]
we obtain the triangular decompositions
\begin{align*}
  \mathfrak{so}(n)
    &=\mathfrak n^-\oplus\mathfrak h_{\mathfrak{so}}
      \oplus\mathfrak n^+,\\
  \mathfrak{cso}(n)
    &=\mathfrak n^-\oplus
      \bigl(\mathfrak h_{\mathfrak{so}}\oplus\C H\bigr)
      \oplus\mathfrak n^+.
\end{align*}

Let \(\lambda=\sum_{a=1}^{\mathsf r}\lambda_a\varepsilon_a
\in\mathfrak h_{\mathfrak{so}}^*\) and \(h\in\C\).
A \(\mathfrak{cso}(n)\)-module \(V\) is called a highest-weight module
of highest weight \((\lambda,h)\) if it is generated by a nonzero
vector \(v\) satisfying
\[
  \mathfrak n^+v=0,\qquad
  \mathsf h_a v=\lambda_a v\quad(1\leq a\leq\mathsf r),\qquad
  Hv=hv.
\]
Such a vector \(v\) is called a highest-weight vector of \(V\).
By the PBW theorem, \(V=U(\mathfrak n^-)v\).

Let
\[
  \mathfrak b^+
  =\bigl(\mathfrak h_{\mathfrak{so}}\oplus\C H\bigr)
   \oplus\mathfrak n^+,
\]
and let \(\C_{\lambda,h}=\C 1_{\lambda,h}\) be the one-dimensional
\(\mathfrak b^+\)-module on which \(\mathfrak n^+\) acts trivially,
each \(\mathsf h_a\) acts as \(\lambda_a\), and \(H\) acts as \(h\).
Every highest-weight module of highest weight \((\lambda,h)\) is a
quotient of the Verma module
\[
  U(\mathfrak{cso}(n))
  \otimes_{U(\mathfrak b^+)}\C_{\lambda,h}.
\]
We denote its unique simple quotient by \(\mathsf L(\lambda,h)\)
and the image of \(1\otimes 1_{\lambda,h}\) by \(v_{\lambda,h}\).

Let \(P_{\mathfrak{so}}^+\) denote the set of dominant integral weights
relative to \(\Delta^+\). Thus
\(\lambda\in P_{\mathfrak{so}}^+\) if and only if
\(\lambda_a-\lambda_{a+1}\in\Z_{\geq0}\) for \(1\leq a<\mathsf r\)
and
\[
  \begin{cases}
    \lambda_{\mathsf r-1}+\lambda_{\mathsf r}\in\Z_{\geq0},
      & n=2\mathsf r,\\
    2\lambda_{\mathsf r}\in\Z_{\geq0},
      & n=2\mathsf r+1.
  \end{cases}
\]
By the finite-dimensional highest-weight theorem,
\(\mathsf L(\lambda,h)\) is finite-dimensional if and only if
\(\lambda\in P_{\mathfrak{so}}^+\).

\section{Tensor modules and simplicity criteria}
\label{sec:tensor-simplicity}
From this section onward, we assume \(n\geq4\).
For \(1\leq s<i\leq n\) and $f\in A_{1,n}$, set
\begin{align*}
C_{s,i}(f)
\coloneqq{}&
\mathscr D_s\bigl(\mathscr D_i(f)\bigr)
\\
={}&
\frac{\partial^2(f)}{\partial\xi_s\,\partial\xi_i}
-
\xi_i\frac{\partial^2(f)}{\partial\xi_s\,\partial t}
+
\xi_s\frac{\partial^2(f)}{\partial\xi_i\,\partial t}
-
\xi_i\xi_s\frac{\partial^2(f)}{\partial t^2}\in A_{1,n}.
\end{align*}
From \cite{Larsson2001}, we know that
there exists a superalgebra homomorphism
\[
\tau \colon
U(\mathcal K(1,n))
\longrightarrow
K_{1,n}\otimes U(\mathfrak{cso}(n))
\]
satisfying
\[\tau \bigl(\kappa(f)\bigr)
=
\kappa(f)\otimes 1
+
\frac{\partial(f)}{\partial t}\otimes H
+
\sum_{1\leq s<i\leq n}
C_{s,i}(f)
\otimes
R_{s,i},\]
where \(f\in A_{1,n}\) is homogeneous.
This induces the following definition.

\begin{definition}\label{def:contact-tensor-module}
Let $P$ be a $K_{1,n}$-module and $M$ be a \(\mathfrak{cso}(n)\)-module.
We equip the tensor space $P\otimes M$ with a $\mathcal{K}(1,n)$-module structure via
\[X\cdot v=\tau(X)v\]
for all $X\in \mathcal{K}(1,n)$ and $v\in P\otimes M$.
Denote the resulting $\mathcal{K}(1,n)$-module by $F(P,M)$.

\end{definition}

\subsection{A simplicity criterion}
\label{subsec:abstract-simplicity}

Let \(P\) be a \(K_{1,n}\)-module and \(M\) a \(\mathfrak{cso}(n)\)-module.
Write \(P^*=\operatorname{Hom}_{\C}(P,\C)\).
For \(\gamma\in P^*\), the bilinear map 
\[P\times M\mapsto M\quad (p,m)\mapsto\gamma(p)m\]
induces a unique linear map
\[
 \gamma\otimes\operatorname{id}_M\colon P\otimes M\longrightarrow M,
 \qquad p\otimes m\longmapsto\gamma(p)m.
\]
Thus, for any \(v=\sum_{\nu=1}^r p_\nu\otimes m_\nu\in P\otimes M\), we have
\[
 (\gamma\otimes\operatorname{id}_M)(v)
 =\sum_{\nu=1}^r\gamma(p_\nu)m_\nu.
\]
For \(x\in K_{1,n}\) and \(\gamma\in P^*\), define \(\gamma_x\in P^*\) by
\[
 \gamma_x(p)=\gamma(xp)\qquad(p\in P).
\]

\begin{lemma}\label{lem:coefficient-space}
Let \(P\) be a \(K_{1,n}\)-module and \(M\) be a
\(\mathfrak{cso}(n)\)-module. Let
\[
0\neq N\subseteq F(P,M)
\]
be a \(\mathcal K(1,n)\)-submodule. Define the subspace of \(M\) by
\[
\operatorname{Coeff}_M(N)
\coloneqq
\operatorname{span}_{\C}
\left\{
(\gamma\otimes\operatorname{id}_M)(v)
\;\middle|\;
v\in N,\ \gamma\in P^*
\right\}\subseteq M.
\]
Then
\(\operatorname{Coeff}_M(N)\) is a nonzero
\(\mathfrak{cso}(n)\)-submodule of \(M\). In particular, if
\(M\) is simple, then
\[
\operatorname{Coeff}_M(N)=M.
\]
\end{lemma}

\begin{proof}
We first show that
\(\operatorname{Coeff}_M(N)\neq0\). Choose an arbitrary
\(0\neq v\in N\) and write
\[
v
=
\sum_{\nu=1}^{r}p_\nu\otimes m_\nu,
\]
where \(p_1,\ldots,p_r\) are linearly independent and
\(m_\nu\neq0\) for every \(\nu\). There exists some
\(\mu \in P^*\) such that
\[
\mu (p_1)=1,
\qquad
\mu (p_\nu)=0
\quad
\text{for }2\leq\nu\leq r.
\]
Consequently, $(\mu \otimes\operatorname{id}_M)(v)
=
m_1\neq 0$,
and hence
\(\operatorname{Coeff}_M(N)\neq0\).

We next prove that $\operatorname{Coeff}_M(N)$ is stable under
\(\mathfrak{cso}(n)\). 
It suffices to prove that
\[
X\cdot (\gamma\otimes\operatorname{id}_M)(v)\in \operatorname{Coeff}_M(N)
\]
for all $X\in \mathfrak{cso}(n)$, $v\in N$ and $\gamma \in P^*$.

Using $\tau\bigl(\kappa(t)\bigr)
=
\kappa(t)\otimes1+1\otimes H$,
we have
\[H\cdot (\gamma\otimes\operatorname{id}_M)(v)
=
(\gamma\otimes\operatorname{id}_M)
\left(
\kappa(t) v
\right)-
\bigl(
\gamma_{\kappa(t)}
\otimes\operatorname{id}_M
\bigr)(v)\in \operatorname{Coeff}_M(N).\]
Fix \(1\leq s<i\leq n\). From $\tau\bigl(\kappa(\xi_s\xi_i)\bigr)
=
\kappa(\xi_s\xi_i)\otimes1
-
1\otimes R_{s,i}$,
we obtain
\[
R_{s,i}\cdot (\gamma\otimes\operatorname{id}_M)(v)=
\bigl(
\gamma_{\kappa(\xi_s\xi_i)}
\otimes\operatorname{id}_M
\bigr)(v)
-
(\gamma\otimes\operatorname{id}_M)
\left(
\kappa(\xi_s\xi_i)v
\right)
\in \operatorname{Coeff}_M(N).\]

Since \(H\) and the \(R_{s,i}\) with \(1\leq s<i\leq n\)
span \(\mathfrak{cso}(n)\), it follows that
\(\operatorname{Coeff}_M(N)\) is a \(\mathfrak{cso}(n)\)-submodule of $M$.
If \(M\) is simple, the nonzero submodule
\(\operatorname{Coeff}_M(N)\) must equal \(M\).
\end{proof}

\begin{definition}\label{def:coefficient-ideal}
Let $\mathcal K_{\tau}
\coloneqq
\tau\bigl(U(\mathcal K(1,n))\bigr)
\subseteq
K_{1,n}\otimes U(\mathfrak{cso}(n))$.
Define
\[
\mathcal I_{\tau}
\coloneqq
\left\{
x\in U(\mathfrak{cso}(n))
\;\middle|\;
K_{1,n}\otimes x
\subseteq
\mathcal K_{\tau}
\right\}\subseteq U(\mathfrak{cso}(n)).
\]
\end{definition}

\begin{lemma}\label{lem:coefficient-ideal}
\(\mathcal I_{\tau}\)
is a two-sided ideal of
\(U(\mathfrak{cso}(n))\).
\end{lemma}

\begin{proof}
It is immediate from the definition that
\(\mathcal I_{\tau}\) is a linear subspace of
\(U(\mathfrak{cso}(n))\).
It remains to prove that it is stable under left and right
multiplication by the generators of
\(\mathfrak{cso}(n)\).

Let \(x\in\mathcal I_{\tau}\) and \(d\in K_{1,n}\).
By definition, $d\otimes x\in\mathcal K_{\tau}$.
Using $\tau\bigl(\kappa(t)\bigr)=
\kappa(t)\otimes1+1\otimes H$,
we have
\begin{align*}
\tau\bigl(\kappa(t)\bigr)(d\otimes x)
-
\kappa(t)d\otimes x
&=
d\otimes Hx,
\\
(d\otimes x)\tau\bigl(\kappa(t)\bigr)
-
d\kappa(t)\otimes x
&=
d\otimes xH.
\end{align*}
Since \(\mathcal K_{\tau}\) is a subalgebra of $K_{1,n}\otimes U(\mathfrak{cso}(n))$,
all terms on the left-hand sides belong to
\(\mathcal K_{\tau}\). Hence $d\otimes Hx$, $d\otimes xH\in
\mathcal K_{\tau}$.
Since \(d\in K_{1,n}\) is arbitrary, it follows that
$Hx$ and $xH$ belong to $\mathcal I_{\tau}$.

Fix \(1\leq s<i\leq n\). Using $\tau\bigl(\kappa(\xi_s\xi_i)\bigr)
=
\kappa(\xi_s\xi_i)\otimes1
-
1\otimes R_{s,i}$,
we obtain
\begin{align*}
\tau\bigl(\kappa(\xi_s\xi_i)\bigr)(d\otimes x)
-
\kappa(\xi_s\xi_i)d\otimes x
={}&
-d\otimes R_{s,i}x,
\\
(d\otimes x)\tau\bigl(\kappa(\xi_s\xi_i)\bigr)
-
d\kappa(\xi_s\xi_i)\otimes x
={}&
-d\otimes xR_{s,i}.
\end{align*}
Again, every term on the left-hand sides belongs to
\(\mathcal K_{\tau}\). Therefore,
$R_{s,i}x$ and $
xR_{s,i}
$ belong to
$
\mathcal I_{\tau}$.

The elements $H$ and $R_{s,i}$, $1\leq s<i\leq n$,
span \(\mathfrak{cso}(n)\) and generate
\(U(\mathfrak{cso}(n))\) as an associative algebra.
Consequently, \(\mathcal I_{\tau}\) is stable under left and
right multiplication by every element of
\(U(\mathfrak{cso}(n))\). Thus $\mathcal I_{\tau}$ is a two-sided ideal of $U(\mathfrak{cso}(n))$.
\end{proof}

\begin{theorem}\label{thm:abstract-simplicity-criterion}
Let \(P\) be a simple \(K_{1,n}\)-module and \(M\) be a
simple \(\mathfrak{cso}(n)\)-module. If
$\mathcal I_{\tau}M\neq 0$,
then the \(\mathcal K(1,n)\)-module \(F(P,M)\) is simple.
\end{theorem}

\begin{proof}
Let $0\neq N\subseteq F(P,M)$
be a \(\mathcal K(1,n)\)-submodule. 
Since \(\mathcal I_{\tau}M\neq0\), there exists
\(x\in\mathcal I_{\tau}\) such that \(xM\neq 0\).
Since $M$ is simple,
\cref{lem:coefficient-space} gives $\operatorname{Coeff}_M(N)=M$.
Therefore, there exist \(v=\sum_{j=1}^{r}p_j\otimes m_j\in N\) and \(\gamma\in P^*\) such that
\begin{equation}\label{e3}
  0
\neq
x\bigl((\gamma\otimes\operatorname{id}_M)(v)\bigr)
=
\sum_{j=1}^{r}\gamma(p_j)xm_j.
\end{equation}
Without loss of generality,
we assume that \(p_1,\ldots,p_r\) are linearly independent.
It follows from \cref{e3} that there exists \(k\in\{1,\ldots,r\}\) such that $xm_k\neq 0$.
Let \(p\in P\) be arbitrary. Since \(P\) is a simple \(K_{1,n}\)-module, by the Jacobson density theorem, there exists
\(d\in K_{1,n}\) satisfying
\[
dp_k=p,
\qquad
dp_j=0
\quad
\text{for }j\neq k.
\]
Since \(x\in\mathcal I_{\tau}\), we have $d\otimes x\in\mathcal K_{\tau}$.
Moreover, \(N\) is stable under
\(\mathcal K_{\tau}=\tau(U(\mathcal K(1,n)))\). It follows that
\[
(d\otimes x)v
=
\sum_{j=1}^{r}dp_j\otimes xm_j
=
p\otimes xm_k
\in N.
\]
Since \(p\in P\) is arbitrary, we obtain $P\otimes xm_k\subseteq N$.

Define
\[
\widetilde M_N
\coloneqq
\left\{
m\in M
\;\middle|\;
P\otimes m\subseteq N
\right\}.
\]
The preceding argument shows that $0\neq xm_k\in\widetilde M_N$.
Thus \(\widetilde M_N\) is a nonzero subspace of \(M\).

We next prove that \(\widetilde M_N\) is a
\(\mathfrak{cso}(n)\)-submodule. Let
\(m\in\widetilde M_N\) and \(p\in P\). Since
\(p\otimes m\in N\), the identity $\tau\bigl(\kappa(t)\bigr)
=
\kappa(t)\otimes1+1\otimes H$
gives
\[
p\otimes Hm
=
\kappa(t)(p\otimes m)
-
\kappa(t)p\otimes m.
\]
The first term on the right-hand side belongs to \(N\) because
\(N\) is a \(\mathcal K(1,n)\)-submodule, while the second one
belongs to \(N\) because \(m\in\widetilde M_N\). Hence $p\otimes Hm\in N$.
Since \(p\in P\) is arbitrary, this proves that $Hm\in\widetilde M_N$.

Similarly, for \(1\leq s<i\leq n\), the identity 
$\tau\bigl(\kappa(\xi_s\xi_i)\bigr)
=
\kappa(\xi_s\xi_i)\otimes1
-
1\otimes R_{s,i}$
implies that
\[
p\otimes R_{s,i}m
=
\kappa(\xi_s\xi_i)p\otimes m-
\kappa(\xi_s\xi_i)(p\otimes m).
\]
Both terms on the right-hand side belong to \(N\), and hence $p\otimes R_{s,i}m\in N$.
As \(p\in P\) is arbitrary, we obtain $R_{s,i}m\in\widetilde M_N$.

Therefore, \(\widetilde M_N\) is stable under \(H\) and under
every \(R_{s,i}\). Hence it is a nonzero
\(\mathfrak{cso}(n)\)-submodule of \(M\). Since \(M\) is simple, $\widetilde M_N=M$.
It follows from the definition of \(\widetilde M_N\) that
\[
P\otimes M\subseteq N.
\]
Therefore, $N=F(P,M)$,
and \(F(P,M)\) is simple.
\end{proof}

\begin{corollary}\label{cor:necessary-exceptional-condition}
Let \(P\) be a simple \(K_{1,n}\)-module and let \(M\) be a
simple \(\mathfrak{cso}(n)\)-module. If \(F(P,M)\) is not
simple, then $\mathcal I_{\tau}M=0$.
\end{corollary}

\begin{proof}
This is the contrapositive of
\cref{thm:abstract-simplicity-criterion}.
\end{proof}

\begin{remark}
Since
\(\mathcal I_{\tau}\) is a two-sided ideal and \(M\) is simple,
the condition $\mathcal I_{\tau}M\neq0$
implies $\mathcal I_{\tau}M=M$.
\end{remark}

\subsection{The Casimir and Pfaffian elements}
\label{subsec:conductors}

Define $\mathcal{C}  
\coloneqq
H(H+n-2)
+
\sum_{1\leq s<i\leq n}
R_{s,i}^2
\in U(\mathfrak{cso}(n))$.
Since \(H\) is central in \(\mathfrak{cso}(n)\) and
\(\sum_{1\leq s<i\leq n}R_{s,i}^2\)
is a quadratic Casimir element of \(\mathfrak{so}(n)\),
the element \(\mathcal C\) is central in
\(U(\mathfrak{cso}(n))\).

For \(1\leq i<j<r<s\leq n\), define
\begin{align*}
\mathcal P_{i,j,r,s}\coloneqq{}&
R_{i,j}R_{r,s}-R_{i,r}R_{j,s}+R_{i,s}R_{j,r}
\in U(\mathfrak{cso}(n)).
\end{align*}

\begin{proposition}
\label{prop:casimir-conductor}
\label{prop:pfaffian-conductor}
We have
\[
K_{1,n}\otimes\mathcal C
\subseteq
\mathcal K_\tau.
\]
Moreover, for every \(1\leq i<j<r<s\leq n\), we have
\[
K_{1,n}\otimes\mathcal P_{i,j,r,s}
\subseteq
\mathcal K_\tau.
\]
In particular,
\[
\mathcal C\in\mathcal I_\tau,
\qquad
\mathcal P_{i,j,r,s}\in\mathcal I_\tau
\quad
\text{for every }1\leq i<j<r<s\leq n.
\]
\end{proposition}

\begin{proof}
We first prove the assertion for \(\mathcal C\).

For \(m,r\in\Z\), we have
\begin{align}
\tau\bigl(\kappa(t^m)\bigr)
={}&
\kappa(t^m)\otimes1
+mt^{m-1}\otimes H \notag\\
&+
m(m-1)t^{m-2}
\sum_{1\leq s<i\leq n}
\xi_s\xi_i\otimes R_{s,i}, \label{eq:casimir-extraction-actions}\\
\tau\bigl(\kappa(t^r\xi_{\llrr})\bigr)
={}&
\kappa(t^r\xi_{\llrr})\otimes1
+rt^{r-1}\xi_{\llrr}\otimes H \notag\\
&+
t^r
\sum_{1\leq s<i\leq n}
\frac{\partial^2(\xi_{\llrr})}
{\partial\xi_s\,\partial\xi_i}
\otimes R_{s,i}. \notag
\end{align}

Fix \(q\in\Z\). For \(m\in\Z\), set
\[
Y_{q,m}
\coloneqq
\tau\bigl(\kappa(t^{q-m}\xi_{\llrr})\bigr)
\cdot
\tau\bigl(\kappa(t^m)\bigr)
\in\mathcal K_\tau.
\]
We have
\begin{align*}
Y_{q,m}
={}&
\Biggl(
2(2-n)t^q\xi_{\llrr}
\frac{\partial^2}{\partial t^2}
+
2(-1)^nt^q
\sum_{i=1}^{n}
\frac{\partial(\xi_{\llrr})}{\partial\xi_i}
\frac{\partial}{\partial\xi_i}
\frac{\partial}{\partial t}
\\
&\qquad
+
2(2-n)m t^{q-1}\xi_{\llrr}
\frac{\partial}{\partial t}
+
(-1)^n m t^{q-1}
\sum_{i=1}^{n}
\frac{\partial(\xi_{\llrr})}{\partial\xi_i}
\frac{\partial}{\partial\xi_i}
\Biggr)\otimes1
\\
&+
\Biggl(
(2-n)m(m-1)t^{q-2}\xi_{\llrr}
+
(2q-nm)t^{q-1}\xi_{\llrr}
\frac{\partial}{\partial t}
\\
&\qquad
+
(-1)^n m t^{q-1}
\sum_{i=1}^{n}
\frac{\partial(\xi_{\llrr})}{\partial\xi_i}
\frac{\partial}{\partial\xi_i}
\Biggr)\otimes H
\\
&+
(q-m)m t^{q-2}\xi_{\llrr}\otimes H^2
\\
&+
2t^q
\sum_{1\leq s<i\leq n}
\frac{\partial^2(\xi_{\llrr})}
{\partial\xi_s\,\partial\xi_i}
\frac{\partial}{\partial t}
\otimes
R_{s,i}
\\
&+
m t^{q-1}
\sum_{1\leq s<i\leq n}
\frac{\partial^2(\xi_{\llrr})}
{\partial\xi_s\,\partial\xi_i}
\left(\sum_{j=1}^{n}\xi_j\frac{\partial}{\partial\xi_j}\right)
\otimes
R_{s,i}
\\
&+
m t^{q-1}
\sum_{1\leq s<i\leq n}
\frac{\partial^2(\xi_{\llrr})}
{\partial\xi_s\,\partial\xi_i}
\otimes
R_{s,i}H
\\
&-
m(m-1)t^{q-2}\xi_{\llrr}
\otimes
\sum_{1\leq s<i\leq n}
R_{s,i}^2.
\end{align*}

The expansion is quadratic in \(m\), so
\[
Y_{q,m}=m^2z_2+mz_1+z_0
\]
where $z_2$, $z_1$ and $z_0$ belong to $K_{1,n}\otimes U(\mathfrak{cso}(n))$ and are
independent of $m$.
Moreover, we have
\begin{align*}
z_2
={}&
-t^{q-2}\xi_{\llrr}\otimes H^2
+
(2-n)t^{q-2}\xi_{\llrr}\otimes H
\\
&-
t^{q-2}\xi_{\llrr}
\otimes
\sum_{1\leq s<i\leq n}
R_{s,i}^2
\\
={}&
-t^{q-2}\xi_{\llrr}
\otimes
\left(
H(H+n-2)
+
\sum_{1\leq s<i\leq n}
R_{s,i}^2
\right)
\\
={}&
-t^{q-2}\xi_{\llrr}\otimes\mathcal{C}  .
\end{align*}
Therefore, we have
\[
t^{q-2}\xi_{\llrr}\otimes\mathcal{C}  
=
-\frac12
\bigl(
Y_{q,2}-2Y_{q,1}+Y_{q,0}
\bigr)
\in
\mathcal K_\tau.
\]
Since \(q\in\mathbb Z\) is arbitrary, it follows that
\begin{equation}\label{e1}
  t^\ell\xi_{\llrr}\otimes\mathcal{C}  
\in
\mathcal K_\tau
\qquad
\text{for every }\ell\in\mathbb Z.
\end{equation}

If \(I\subseteq\llrr\) and \(i\in I\), we have
\begin{equation}\label{e2}
  [\tau(\kappa(\xi_i)), t^\ell\xi_I\otimes\mathcal{C}  ]=
-t^\ell
\frac{\partial(\xi_I)}{\partial\xi_i}
\otimes\mathcal{C} \in \mathcal K_\tau .
\end{equation}
Starting from \cref{e1} and applying \cref{e2} repeatedly, we obtain
\[t^\ell\xi_{I}\otimes\mathcal{C}  
\in
\mathcal K_\tau\]
for all $\ell\in\Z$ and $I\subseteq \llrr$.
Hence,
\begin{equation}\label{eq:function-casimir-conductor}
A_{1,n}\otimes\mathcal{C}  
\subseteq
\mathcal K_\tau.
\end{equation}

The Weyl superalgebra \(K_{1,n}\) is generated by elements 
\[\left\{ t^{\pm 1},\frac{\partial}{\partial t},\xi _i,\frac{\partial}{\partial \xi _i}\; \middle| \;1\le i\le n \right\}.\]
Since $\frac{\partial}{\partial\xi_i}
=
\xi_i\frac{\partial}{\partial t}-\kappa(\xi_i)$,
it follows that \(K_{1,n}\) is equivalently generated by elements
\[\left\{ t^{\pm 1},\frac{\partial}{\partial t},\xi _i,\kappa (\xi _i)\; \middle| \;1\le i\le n \right\}\]

Since
\[\frac{\partial}{\partial t}\otimes 1
=
\frac{1}{2}\tau\bigl(\kappa(1)\bigr)
\in \mathcal K_\tau,
\qquad
\kappa(\xi_i)\otimes 1
=
\tau\bigl(\kappa(\xi_i)\bigr)
\in \mathcal K_\tau,\]
\cref{eq:function-casimir-conductor} implies that $K_{1,n}\otimes\mathcal{C}  
\subseteq
\mathcal K_\tau$.
By the definition of \(\mathcal I_\tau\), this proves that $\mathcal{C}  
\in
\mathcal I_\tau$.

We next prove the assertion for \(\mathcal P_{i,j,r,s}\).

Fix \(1\leq i<j<r<s\leq n\), and put
\[
S
\coloneqq
\{i,j,r,s\},
\qquad
I
\coloneqq
\llrr\setminus S.
\]
Fix \(q\in\Z\). For \(m\in\Z\), consider
\[
Z^S_{q,m}
\coloneqq
\tau\bigl(\kappa(t^{q-m}\xi_I)\bigr)\cdot
\tau\bigl(\kappa(t^m)\bigr)
\in
\mathcal K_\tau.
\]
We expand the product as a polynomial in $m$ as follows
\[
Z^S_{q,m}=m^4x_4+m^3x_3+m^2x_2+mx_1+x_0,
\]
where $x_k$, $0\leq k\leq 4$, belong to $K_{1,n}\otimes U(\mathfrak{cso}(n))$ and are
independent of $m$.
Moreover, we have
\[x_4=(-1)^{i+j+r+s}2t^{q-4}\xi_{\llrr}\otimes \mathcal P_{i,j,r,s}.\]
Taking the fourth finite difference gives
\begin{align*}
t^{q-4}\xi_{\llrr}\otimes \mathcal P_{i,j,r,s}={} & \frac{1}{(-1)^{i+j+r+s}\times 2} x_4\\
={}&
\frac{1}{(-1)^{i+j+r+s}\times 2\times 4!}
\sum_{\nu=0}^{4}
(-1)^{4-\nu}
\binom{4}{\nu}
Z^S_{q,\nu}
\in
\mathcal K_\tau.
\end{align*}
Since \(q\in\Z\) is arbitrary, this shows that 
\[
t^{\ell}\xi_{\llrr}\otimes \mathcal P_{i,j,r,s}\in \mathcal K_\tau
\]
for all $\ell\in\Z$.

A similar discussion as above 
gives
\[
K_{1,n}\otimes\mathcal P_{i,j,r,s}
\subseteq\mathcal K_\tau.
\]
Hence, \(\mathcal P_{i,j,r,s}\in\mathcal I_\tau\).
\end{proof}

\begin{theorem}\label{thm:simplicity-criterion-n4}
Let \(P\) be a simple \(K_{1,n}\)-module and
let \(M\) be a simple \(\mathfrak{cso}(n)\)-module. If $\mathcal{C}   M\neq0$,
or if $\mathcal P_{i,j,r,s}M\neq0$
for some \(1\leq i<j<r<s\leq n\), then \(F(P,M)\) is a simple
\(\mathcal K(1,n)\)-module. Equivalently, if \(F(P,M)\) is not
simple, then
$\mathcal{C} M=0$ and $\mathcal P_{i,j,r,s}M=0$ for all $1\leq i<j<r<s\leq n$.
\end{theorem}

\begin{proof}
By
\cref{prop:casimir-conductor},
the elements
\[
\mathcal{C}  
\quad\text{and}\quad
\mathcal P_{i,j,r,s},
\qquad
1\leq i<j<r<s\leq n,
\]
belong to \(\mathcal I_\tau\). Since $\mathcal{C}   M\neq 0$,
or $\mathcal P_{i,j,r,s}M\neq 0$
for some \(1\leq i<j<r<s\leq n\), we have
\[
\mathcal I_\tau M\neq0.
\]
The simplicity of \(F(P,M)\) now follows from
\cref{thm:abstract-simplicity-criterion}.
\end{proof}

\subsection{Necessary highest-weight conditions for reducibility}
\label{subsec:highest-weight-exceptions}

The following result is a reformulation, in our notation, of the
highest-weight classification in \cite[Theorem~4.1]{BalibanuVanDeLeur}.
Its finite-dimensional specialization was obtained earlier in
\cite{Dzhumadildaev}.
\begin{lemma}[{[\citen{BalibanuVanDeLeur}, Theorem~4.1]}]\label{lem:pfaffian-highest-weight}
Let \(h\in\C\) and $\lambda\in\mathfrak h_{\mathfrak{so}}^{*} $.
Then
\begin{equation}\label{p-condition}
\mathcal P_{i,j,r,s}\mathsf L(\lambda,h)
=
0
\qquad
\text{for every }
1\leq i<j<r<s\leq n,
\end{equation}
if and only if
there exist
\(p\in\{1,\ldots,\mathsf r\}\) and \(x\in\C\) such that
\begin{equation*}
\lambda
=
-\sum_{a=1}^{p-1}\varepsilon_a
+
x\varepsilon_p.
\end{equation*}
If, moreover, $\lambda\in P_{\mathfrak{so}}^{+} $,
then the condition \cref{p-condition} holds if and only if $\lambda\in \Z_{\geq 0}\varepsilon_1$.
\end{lemma}

\begin{lemma}\label{lem:highest-weight-casimir}
Let $h\in\C$ and
$\lambda=\sum_{a=1}^{\mathsf r}\lambda_a\varepsilon_a
\in\mathfrak h_{\mathfrak{so}}^{*}$.
Then $\mathcal C$ acts on $\mathsf L(\lambda,h)$ as multiplication by
the scalar
\begin{equation*}
h(h+n-2)
-
\sum_{a=1}^{\mathsf r}
\lambda_a(\lambda_a+n-2a).
\end{equation*}
\end{lemma}

\begin{proof}
For the invariant bilinear form
\(B(X,Y)=\tfrac12\operatorname{tr}(XY)\) on \(\mathfrak{so}(n)\),
the associated Casimir element is
\[
  \Omega_B=-\sum_{1\leq s<i\leq n}R_{s,i}^2.
\]
Since \(B(\mathsf h_a,\mathsf h_b)=\delta_{a,b}\), the induced
form on \(\mathfrak h_{\mathfrak{so}}^*\) satisfies
\((\varepsilon_a,\varepsilon_b)_B=\delta_{a,b}\).

Let \(\rho\) be the half-sum of the positive roots in \(\Delta^+\).
For our choice of positive roots,
\[
  2\rho=\sum_{\alpha\in\Delta^+}\alpha
       =\sum_{a=1}^{\mathsf r}(n-2a)\varepsilon_a.
\]
By \cite[Lemma~26.6]{Etingof},
\(\Omega_B\) acts on \(\mathsf L(\lambda,h)\) as the scalar
\[
  (\lambda,\lambda+2\rho)_B
  =\sum_{a=1}^{\mathsf r}\lambda_a(\lambda_a+n-2a).
\]
The assertion follows from \(\mathcal C=H(H+n-2)-\Omega_B\)
and the fact that \(H\) acts as \(h\) on \(\mathsf L(\lambda,h)\).
\end{proof}

\begin{theorem}\label{thm:highest-weight-parameter-criterion}
Let $P$ be a simple $K_{1,n}$-module
and $(\lambda,h)\in \mathfrak h_{\mathfrak{so}}^{*}\times \C$.
If $F(P,\mathsf L(\lambda,h))$ is not a simple
$\mathcal K(1,n)$-module, then there exist
$p\in\{1,\ldots,\mathsf r\}$ and $x\in\C$ such that
\begin{align*}
\lambda
&=
-\sum_{a=1}^{p-1}\varepsilon_a+x\varepsilon_p,
\\
h
&\in
\{x-p+1,\,-x-n+p+1\}.
\end{align*}
\end{theorem}

\begin{proof}
Suppose that \(F(P,\mathsf L(\lambda,h))\) is not simple.
By \cref{cor:necessary-exceptional-condition}, we have
\begin{equation*}
\mathcal I_\tau\mathsf L(\lambda,h)=0.
\end{equation*}
Since \(\mathcal C\in\mathcal I_\tau\), by
\cref{prop:casimir-conductor}, it follows from
\cref{lem:highest-weight-casimir} that
\begin{equation}\label{e4}
h(h+n-2)
=
\sum_{a=1}^{\mathsf r}
\lambda_a(\lambda_a+n-2a).
\end{equation}
By \cref{prop:pfaffian-conductor}, we have
\(\mathcal P_{i,j,r,s}\in\mathcal I_\tau\) for every
\(1\leq i<j<r<s\leq n\). Therefore,
\begin{equation*}
\mathcal P_{i,j,r,s}\mathsf L(\lambda,h)=0
\qquad
\text{for every }1\leq i<j<r<s\leq n.
\end{equation*}
We may now apply \cref{lem:pfaffian-highest-weight} to obtain
\begin{equation*}
\lambda
=
-\sum_{a=1}^{p-1}\varepsilon_a+x\varepsilon_p
\end{equation*}
for some \(p\in\{1,\ldots,\mathsf r\}\) and \(x\in\C\).
For a highest weight of this form, we have
\begin{align*}
\sum_{a=1}^{\mathsf r}
\lambda_a(\lambda_a+n-2a)
&=
\sum_{a=1}^{p-1}(2a+1-n)
+
x(x+n-2p)
\\
&=
-(p-1)(n-p-1)
+
x(x+n-2p)
\\
&=
(x-p+1)(x+n-p-1).
\end{align*}
Consequently, the condition \cref{e4} gives
\begin{align*}
0
&=
h(h+n-2)
-
(x-p+1)(x+n-p-1)
\\
&=
(h-x+p-1)(h+x+n-p-1).
\end{align*}
It follows that
\begin{equation*}
h=x-p+1
\qquad\text{or}\qquad
h=-x-n+p+1.
\end{equation*}
This proves the required conditions.
\end{proof}

\begin{corollary}\label{cor:finite-coefficient-exceptions}
Let $P$ be a simple $K_{1,n}$-module
and $(\lambda,h)\in P_{\mathfrak{so}}^+\times \C$.
Suppose that the $\mathcal{K}(1,n)$-module $F(P,\mathsf L(\lambda,h))$ is not simple.
Then
\begin{equation*}
\lambda=k\varepsilon_1,
\qquad
k\in\Z_{\geq0},
\qquad
h\in\{k,\,-k-n+2\}.
\end{equation*}
\end{corollary}

\begin{proof}
By \cref{thm:highest-weight-parameter-criterion}, there exist
$p\in\{1,\ldots,\mathsf r\}$ and $x\in\C$ such that
\begin{align*}
\lambda
&=
-\sum_{a=1}^{p-1}\varepsilon_a+x\varepsilon_p,
\\
h
&\in
\{x-p+1,\,-x-n+p+1\}.
\end{align*}

If $p>1$, then $\lambda_1=-1$, contradicting the dominance
of $\lambda$, which implies $\lambda_1\geq0$.
Hence $p=1$ and $\lambda=x\varepsilon_1$.
Since $\mathsf r\geq2$, the dominant integrality conditions
give $x\in\Z_{\geq0}$.
Taking $k=x$, we obtain
\begin{equation*}
h\in\{k,\,-k-n+2\}.
\end{equation*}
This proves the assertion.
\end{proof}

\section{Contact complexes}
\label{sec:contact-complexes}

Put \(\boldsymbol{z}=(z_1,\ldots,z_n)\) and
\(\C[\boldsymbol{z}]=\C[z_1,\ldots,z_n]\). 
For $k\geq 0$,
let \(\C[\boldsymbol{z}]_k\) be the subspace of $\C[\boldsymbol{z}]$
consisting of all homogeneous polynomials of degree \(k\).
Moreover, we set $\C[\boldsymbol{z}]_k=0$ for all $k<0$.
Set
\[
  \mathsfit q=\sum_{i=1}^n z_i^2\in \C[\boldsymbol{z}]_2,\qquad
  \sigma_z=\sum_{i=1}^n\frac{\partial^2}{\partial z_i^2}\in \operatorname{End}(\C[\boldsymbol{z}]),\qquad
  \mathsf H_k=\{g\in\C[\boldsymbol{z}]_k\mid\sigma_z(g)=0\}.
\]
Then we have 
\[
  \C[\boldsymbol{z}]_k
    =\mathsf H_k\oplus\mathsfit q\,\C[\boldsymbol{z}]_{k-2}
    \qquad(k\geq0)
\]
Write
\(\mathsf{pr}_k\colon\C[\boldsymbol{z}]_k\to\mathsf H_k\) for the natural projection.

Define
the action of \(\mathfrak{so}(n)\) on \(\C[\boldsymbol{z}]\) via
\[
  R_{s,i}g
  =z_s\frac{\partial (g)}{\partial z_i}
    -z_i\frac{\partial( g)}{\partial z_s}
  \qquad(1\leq s,i\leq n).
\]
This give an \(\mathfrak{so}(n)\)-module structure on \(\C[\boldsymbol{z}]\).
For $k\geq 0$,
$\mathsf H_k$ is a simple \(\mathfrak{so}(n)\)-submodule of \(\C[\boldsymbol{z}]\).

For \(h\in\C\), let \(\mathsf H_k(h)\) denote the simple
\(\mathfrak{cso}(n)\)-module obtained by letting the central element
\(H\) act on the \(\mathfrak{so}(n)\)-module \(\mathsf H_k\)
as multiplication by \(h\).

\begin{lemma}\label{l1}
For every \(k\geq0\) and \(h\in\C\), we have 
\[
  \mathsf H_k(h)\cong\mathsf L(k\varepsilon_1,h)
\]
as \(\mathfrak{cso}(n)\)-modules.
\end{lemma}

\begin{proof}
Since \(\mathsf H_k\) is a simple \(\mathfrak{so}(n)\)-module and
\((z_1-\mathrm i z_2)^k\) is a highest-weight vector of weight
\(k\varepsilon_1\), we have
\(\mathsf H_k(h)\cong\mathsf L(k\varepsilon_1,h)\)
as \(\mathfrak{so}(n)\)-modules.
Since \(H\) acts by the same scalar \(h\) on both modules,
this is also an isomorphism of \(\mathfrak{cso}(n)\)-modules.
\end{proof}

For \(g\in\mathsf H_k\), we have
\[
  \sigma_z(z_i g)
    =2\frac{\partial (g)}{\partial z_i}\quad\text{and}\quad
  \sigma_z\left(\mathsfit q\,\frac{\partial (g)}{\partial z_i}\right)
    =2(n+2k-2)\frac{\partial (g)}{\partial z_i}.\]
Since \(n\geq4\), it follows that
\begin{equation}\label{eq:contact-harmonic-multiplication}
  \mathsf{pr}_{k+1}(z_i g)
  =z_i g-\frac{\mathsfit q}{n+2k-2}\frac{\partial (g)}{\partial z_i}
  \qquad(g\in\mathsf H_k,\ k\geq0).
\end{equation}

\begin{definition}\label{def:contact-differentials}
Let \(P\) be a \(K_{1,n}\)-module. For \(k\geq0\), define
\[
  d_k^+\colon F(P,\mathsf H_k(k))
  \longrightarrow F(P,\mathsf H_{k+1}(k+1))
\]
by
\[
  d_k^+(p\otimes g)=\sum_{i=1}^n\mathscr D_ip\otimes\mathsf{pr}_{k+1}(z_i g).
\]
For \(k\geq1\), define
\[
  d_k^-\colon F(P,\mathsf H_k(-k-n+2))
  \longrightarrow F(P,\mathsf H_{k-1}(-k-n+3))
\]
by
\[
  d_k^-(p\otimes g)=\sum_{i=1}^n\mathscr D_ip\otimes
    \frac{\partial( g)}{\partial z_i}.
\]
\end{definition}

Define the algebra homomorphisms
\[
  \vartheta^\pm\colon U(\mathfrak{cso}(n))
     \longrightarrow\operatorname{End}_{\C}(\C[\boldsymbol{z}])
\]
by
\begin{align*}
  \vartheta^\pm(R_{s,i})
  &=z_s\frac{\partial}{\partial z_i}-z_i\frac{\partial}{\partial z_s}
     \qquad(1\leq s,i\leq n),\\
  \vartheta^+(H)&=\sum_{i=1}^n z_i\frac{\partial}{\partial z_i},
  \qquad
  \vartheta^-(H)=(2-n)\operatorname{id}_{\C[\boldsymbol{z}]}
       -\sum_{i=1}^n z_i\frac{\partial}{\partial z_i}.
\end{align*}
Write \(\widetilde{\tau}^\pm=(\operatorname{id}\otimes\vartheta^\pm)
\circ\tau\). Put
\[
  d^+=\sum_{i=1}^n\mathscr D_i\otimes z_i\in K_{1,n}\otimes \operatorname{End}(\C[\boldsymbol{z}]),\qquad
  d^-=\sum_{i=1}^n\mathscr D_i\otimes\frac{\partial}{\partial z_i}\in K_{1,n}\otimes \operatorname{End}(\C[\boldsymbol{z}]).
\]
By definition, we have
\begin{equation}\label{eq:contact-projected-differential}
  (1\otimes\mathsf{pr}_{k+1})\bigl(d^+(x)\bigr)
  =d_k^+\bigl((1\otimes\mathsf{pr}_k)x\bigr)
  \qquad(x\in P\otimes\C[\boldsymbol{z}]_k,\ k\geq0).
\end{equation}

\begin{proposition}\label{prop:contact-differentials}
Let \(P\) be a \(K_{1,n}\)-module.
\begin{enumerate}
\item[\textup{(1)}]
The maps \(d_k^+\) for \(k\geq0\) and \(d_k^-\) for \(k\geq1\)
are odd \(\mathcal K(1,n)\)-module homomorphisms. Moreover,
\[
  d_{k+1}^+d_k^+=0\quad(k\geq0),\qquad
  d_{k-1}^-d_k^-=0\quad(k\geq2).
\]
\item[\textup{(2)}]
For every \(k\geq1\), we have
\begin{align*}
  0\neq\operatorname{im}d_{k-1}^+
    &\subseteq\ker d_k^+\subsetneq F(P,\mathsf H_k(k)),\\
  0\neq\operatorname{im}d_{k+1}^-
    &\subseteq\ker d_k^-\subsetneq F(P,\mathsf H_k(-k-n+2)).
\end{align*}
In particular, both $F(P,\mathsf H_k(k))$ and $F(P,\mathsf H_k(-k-n+2))$ are not simple for every \(k\geq1\).
\end{enumerate}
\end{proposition}

\begin{proof}
\noindent\textup{(1)}
The relations \([\partial/\partial t,\mathscr D_i]=0\) and
\([\mathscr D_j,\mathscr D_i]=2\delta_{i,j}\partial/\partial t\)
give, for homogeneous \(f\in A_{1,n}\),
\begin{align*}
  [\kappa(f),\mathscr D_i]
  &=\left[2f\frac{\partial}{\partial t},\mathscr D_i\right]
    +(-1)^{|f|}\sum_{j=1}^n
      [\mathscr D_j(f)\mathscr D_j,\mathscr D_i]\\
  &=-2(-1)^{|f|}\mathscr D_i(f)\frac{\partial}{\partial t}
    +(-1)^{|f|}\sum_{j=1}^n\mathscr D_j(f)[\mathscr D_j,\mathscr D_i]
    -\sum_{j=1}^n\mathscr D_i(\mathscr D_j(f))\mathscr D_j\\
  &=-\sum_{j=1}^n\mathscr D_i(\mathscr D_j(f))\mathscr D_j .
\end{align*}
Substitution into the formula for \(\widetilde{\tau}^\pm\) gives, for homogeneous \(f\in A_{1,n}\),
\begin{align*}
  [\widetilde{\tau}^+(\kappa(f)),d^+]
    &=(-1)^{|f|+1}\sum_{i=1}^n
      \mathscr D_i\!\left(\frac{\partial (f)}{\partial t}\right)
        \otimes\mathsfit q\,\frac{\partial}{\partial z_i},\\
  [\widetilde{\tau}^-(\kappa(f)),d^-]
    &=(-1)^{|f|}\sum_{i=1}^n
      \mathscr D_i\!\left(\frac{\partial (f)}{\partial t}\right)
        \otimes z_i\sigma_z.
\end{align*}

Let \(p\in P\) and \(g\in\mathsf H_k\). For \(k\geq0\) and homogeneous \(f\in A_{1,n}\),
\cref{eq:contact-projected-differential} gives
\begin{align*}
  &\widetilde{\tau}^+(\kappa(f))\bigl(d_k^+(p\otimes g)\bigr)
   -(-1)^{|f|}d_k^+\bigl(\widetilde{\tau}^+(\kappa(f))(p\otimes g)\bigr)\\
  &\quad=(1\otimes\mathsf{pr}_{k+1})
       \bigl([\widetilde{\tau}^+(\kappa(f)),d^+](p\otimes g)\bigr)\\
  &\quad=(-1)^{|f|+1}\sum_{i=1}^n
       \mathscr D_i\!\left(\frac{\partial (f)}{\partial t}\right)p
       \otimes\mathsf{pr}_{k+1}\!\left(\mathsfit q\,\frac{\partial (g)}{\partial z_i}\right)
       =0.
\end{align*}
For \(k\geq1\) and homogeneous \(f\in A_{1,n}\), we have
\begin{align*}
  &\widetilde{\tau}^-(\kappa(f))\bigl(d_k^-(p\otimes g)\bigr)
   -(-1)^{|f|}d_k^-\bigl(\widetilde{\tau}^-(\kappa(f))(p\otimes g)\bigr)\\
  &\quad=[\widetilde{\tau}^-(\kappa(f)),d^-](p\otimes g)\\
  &\quad=(-1)^{|f|}\sum_{i=1}^n
       \mathscr D_i\!\left(\frac{\partial (f)}{\partial t}\right)p
       \otimes z_i\sigma_z(g)=0.
\end{align*}
Thus \(d_k^+\) for \(k\geq0\) and \(d_k^-\) for \(k\geq1\)
are odd \(\mathcal K(1,n)\)-module homomorphisms.

Since \(\mathscr D_i^2=\partial/\partial t\) and
\(\mathscr D_i\mathscr D_j+\mathscr D_j\mathscr D_i=0\) for \(i\ne j\), we have
\begin{align*}
  (d^+)^2
  &=\left(\sum_{i=1}^n\mathscr D_i\otimes z_i\right)
    \left(\sum_{j=1}^n\mathscr D_j\otimes z_j\right)\\
  &=\sum_{i,j=1}^n\mathscr D_i\mathscr D_j\otimes z_i z_j\\
  &=\sum_{i=1}^n\mathscr D_i^2\otimes z_i^2
    +\sum_{1\leq i<j\leq n}
      (\mathscr D_i\mathscr D_j+\mathscr D_j\mathscr D_i)\otimes z_i z_j\\
  &=\frac{\partial}{\partial t}\otimes\mathsfit q
\end{align*}
and 
\begin{align*}
  (d^-)^2
  &=\left(\sum_{i=1}^n\mathscr D_i\otimes\frac{\partial}{\partial z_i}\right)
    \left(\sum_{j=1}^n\mathscr D_j\otimes\frac{\partial}{\partial z_j}\right)\\
  &=\sum_{i,j=1}^n\mathscr D_i\mathscr D_j
    \otimes\frac{\partial^2}{\partial z_i\,\partial z_j}\\
  &=\sum_{i=1}^n\mathscr D_i^2\otimes\frac{\partial^2}{\partial z_i^2}
    +\sum_{1\leq i<j\leq n}
      (\mathscr D_i\mathscr D_j+\mathscr D_j\mathscr D_i)
      \otimes\frac{\partial^2}{\partial z_i\,\partial z_j}\\
  &=\frac{\partial}{\partial t}\otimes
    \sum_{i=1}^n\frac{\partial^2}{\partial z_i^2}\\
  &=\frac{\partial}{\partial t}\otimes\sigma_z.
\end{align*}
Let \(k\geq0\) and \(x\in P\otimes\mathsf H_k\). Using
\cref{eq:contact-projected-differential}, we obtain
\begin{align*}
  d_{k+1}^+\bigl(d_k^+(x)\bigr)
  &=d_{k+1}^+\bigl((1\otimes\mathsf{pr}_{k+1})(d^+(x))\bigr)\\
  &=(1\otimes\mathsf{pr}_{k+2})\bigl(d^+(d^+(x))\bigr)\\
  &=(1\otimes\mathsf{pr}_{k+2})
    \left(\left(\frac{\partial}{\partial t}\otimes\mathsfit q\right)(x)\right)\\
  &=0.
\end{align*}
This shows that $d_{k+1}^+d_k^+=0$ for all $k\geq 0$.

For \(k\geq2\), write
\[
  x=\sum_{\nu=1}^m p_\nu\otimes g_\nu,
  \qquad p_\nu\in P,\quad g_\nu\in\mathsf H_k.
\]
We have
\begin{align*}
  d_{k-1}^-\bigl(d_k^-(x)\bigr)
  &=d^-\bigl(d^-(x)\bigr)\\
  &=\left(\frac{\partial}{\partial t}\otimes\sigma_z\right)
    \left(\sum_{\nu=1}^m p_\nu\otimes g_\nu\right)\\
  &=\sum_{\nu=1}^m
    \frac{\partial}{\partial t}p_\nu\otimes\sigma_z(g_\nu)\\
  &=0.
\end{align*}
This shows that $d_{k-1}^-d_k^-=0$ for all $k\geq 2$.

Furthermore, we obtain \(\operatorname{im}d_{k-1}^+\subseteq\ker d_k^+\) and
\(\operatorname{im}d_{k+1}^-\subseteq\ker d_k^-\) for $k\geq 1$.

\medskip
\noindent\textup{(2)}
Fix \(0\neq p\in P\). Put
\(g=(z_1-\mathrm i z_2)^j\in\mathsf H_j\).
Note that
\(\mathsf{pr}_{j+1}(z_3g)=z_3g\). 

For $j\geq 0$,
using the definition of \(d_j^+\), we obtain
\begin{align*}
  &d_j^+(\xi_3p\otimes g)
    +(\xi_3\otimes1)\,d_j^+(p\otimes g)\\
  &\quad=\sum_{i=1}^n\mathscr D_i\xi_3p\otimes\mathsf{pr}_{j+1}(z_i g)
       +\sum_{i=1}^n\xi_3\mathscr D_i p\otimes\mathsf{pr}_{j+1}(z_i g)\\
  &\quad=\sum_{i=1}^n
       (\mathscr D_i\xi_3+\xi_3\mathscr D_i)p
       \otimes\mathsf{pr}_{j+1}(z_i g)\\
  &\quad=\sum_{i=1}^n\delta_{i,3}p\otimes\mathsf{pr}_{j+1}(z_i g)\\
  &\quad=p\otimes\mathsf{pr}_{j+1}(z_3g)\\
  &\quad=p\otimes z_3(z_1-\mathrm i z_2)^j\ne 0.
\end{align*}
Therefore, we have \(d_j^+\neq0\) for every \(j\geq0\).

For \(j\geq1\), the definition of \(d_j^-\) gives
\begin{align*}
  &d_j^-(\xi_1p\otimes g)
    +(\xi_1\otimes1)\,d_j^-(p\otimes g)\\
  &\quad=\sum_{i=1}^n\mathscr D_i\xi_1p\otimes\frac{\partial(g)}{\partial z_i}
       +\sum_{i=1}^n\xi_1\mathscr D_i p\otimes\frac{\partial(g)}{\partial z_i}\\
  &\quad=\sum_{i=1}^n
       (\mathscr D_i\xi_1+\xi_1\mathscr D_i)p
       \otimes\frac{\partial(g)}{\partial z_i}\\
  &\quad=\sum_{i=1}^n\delta_{i,1}p\otimes\frac{\partial(g)}{\partial z_i}\\
  &\quad=p\otimes\frac{\partial(g)}{\partial z_1}\\
  &\quad=p\otimes j(z_1-\mathrm i z_2)^{j-1}\neq0.
\end{align*}
Therefore, we have \(d_j^-\neq0\) for every \(j\geq 1\).

Thus, for $k\geq 1$, \(\operatorname{im}d_{k-1}^+\) and \(\ker d_k^+\) are nonzero proper
submodules of \(F(P,\mathsf H_k(k))\), and
\(\operatorname{im}d_{k+1}^-\) and \(\ker d_k^-\) are nonzero proper
submodules of \(F(P,\mathsf H_k(-k-n+2))\).
\end{proof}

By \cref{prop:contact-differentials}, these maps give the following complexes
\begin{equation}\label{positive complex}
    0\longrightarrow F(P,\mathsf H_0(0))
    \xrightarrow{d_0^+} F(P,\mathsf H_1(1))
    \xrightarrow{d_1^+} F(P,\mathsf H_2(2))
    \xrightarrow{d_2^+}\cdots 
\end{equation}
and
\begin{equation}\label{negative complex}
  \cdots\xrightarrow{d_3^-} F(P,\mathsf H_2(-n))
    \xrightarrow{d_2^-} F(P,\mathsf H_1(-n+1))
    \xrightarrow{d_1^-} F(P,\mathsf H_0(-n+2))
    \longrightarrow0 ,
\end{equation}
where $P$ is any $K_{1,n}$-module.

\section{Submodule structure of the positive complex}
\label{sec:positive-submodule-structure}

In this section, we study the complex \cref{positive complex}.

\begin{proposition}\label{prop:positive-complex-exactness}
Let \(P\) be a \(K_{1,n}\)-module. For every \(k\geq2\),
\begin{equation}\label{eq:positive-complex-exactness}
  \ker d_k^+=\operatorname{im}d_{k-1}^+.
\end{equation}
\end{proposition}

\begin{proof}
Let
\[
  P^\flat=\left\{p\in P\ \middle|\
    \frac{\partial}{\partial\xi_i}(p)=0
    \text{ for all }1\leq i\leq n\right\}.
\]
We use the decomposition
\begin{equation}\label{eq:positive-direct-odd-decomposition}
  P=\bigoplus_{r=0}^n P^\flat\otimes\Lambda^r(n),
\end{equation}
where \(\Lambda^r(n)\) is spanned by the monomials \(\xi_I\) with
\(|I|=r\).

\medskip
\noindent\textit{Claim.}
Let \(j\geq1\) and let \(x\in P\otimes\C[\boldsymbol z]_j\) satisfy
\[
  \left(\sum_{i=1}^n\frac{\partial}{\partial\xi_i}\otimes z_i\right)x=0.
\]
We claim that there exists \(y\in P\otimes\C[\boldsymbol z]_{j-1}\)
such that
\[
  \left(\sum_{i=1}^n\frac{\partial}{\partial\xi_i}\otimes z_i\right)y
  =x.
\]

By \cref{eq:positive-direct-odd-decomposition}, write
\[
  x=\sum_{r=0}^n x_r,\qquad
  x_r\in P^\flat\otimes\Lambda^r(n)\otimes\C[\boldsymbol z]_j.
\]
Since
$  \left[
    \sum_{i=1}^n\frac{\partial}{\partial\xi_i}\otimes z_i,\,
    \sum_{s=1}^n\xi_s\otimes\frac{\partial}{\partial z_s}
  \right]
  =\sum_{i=1}^n\xi_i\frac{\partial}{\partial\xi_i}\otimes1 
   +\sum_{i=1}^n1\otimes z_i\frac{\partial}{\partial z_i}$, we have
\begin{align*}
  &\left(\sum_{i=1}^n\frac{\partial}{\partial\xi_i}\otimes z_i\right)
   \left(\sum_{s=1}^n\xi_s\otimes\frac{\partial}{\partial z_s}\right)x_r\\
  &\quad=
   \left[
     \sum_{i=1}^n\frac{\partial}{\partial\xi_i}\otimes z_i,\,
     \sum_{s=1}^n\xi_s\otimes\frac{\partial}{\partial z_s}
   \right]x_r\\
  &\qquad-
   \left(\sum_{s=1}^n\xi_s\otimes\frac{\partial}{\partial z_s}\right)\left(\sum_{i=1}^n
     \frac{\partial}{\partial\xi_i}\otimes z_i\right)x_r\\
  &\quad=
   \left(\sum_{i=1}^n\xi_i\frac{\partial}{\partial\xi_i}\otimes1\right)x_r
   +\left(\sum_{s=1}^n1\otimes z_s\frac{\partial}{\partial z_s}\right)x_r\\
  &\quad=(r+j)x_r.
\end{align*}
Since \(r+j>0\), the required element is
\[
  y=\sum_{r=0}^n\frac{1}{r+j}
    \left(\sum_{s=1}^n\xi_s\otimes\frac{\partial}{\partial z_s}\right)x_r
    \in P\otimes\C[\boldsymbol z]_{j-1}.
\]
This proves the claim.

Fix \(k\geq2\) and take \(u\in\ker d_k^+\subseteq P\otimes\mathsf H_k\).
Write \(u=\sum_{\nu=1}^m p_\nu\otimes g_\nu\), where \(p_\nu\in P\)
and \(g_\nu\in\mathsf H_k\). Set
\[
  a=\frac{1}{n+2k-2}d^-(u)
   =\frac{1}{n+2k-2}\sum_{\nu=1}^m\sum_{i=1}^n
     \mathscr D_i p_\nu\otimes\frac{\partial(g_\nu)}{\partial z_i}
   \in P\otimes\mathsf H_{k-1}.
\]
By \cref{eq:contact-harmonic-multiplication} and the definition of \(d_k^+\),
\begin{align*}
  d^+(u)
  &=\sum_{\nu=1}^m\sum_{i=1}^n
    \mathscr D_i p_\nu\otimes z_i g_\nu\\
  &=\sum_{\nu=1}^m\sum_{i=1}^n\mathscr D_i p_\nu\otimes
    \left(
      \mathsf{pr}_{k+1}(z_i g_\nu)
      +\frac{\mathsfit q}{n+2k-2}
       \frac{\partial(g_\nu)}{\partial z_i}
    \right)\\
  &=\sum_{\nu=1}^m\sum_{i=1}^n
    \mathscr D_i p_\nu\otimes\mathsf{pr}_{k+1}(z_i g_\nu)\\
  &\quad+(1\otimes\mathsfit q)
    \left(
      \frac{1}{n+2k-2}\sum_{\nu=1}^m\sum_{i=1}^n
      \mathscr D_i p_\nu\otimes\frac{\partial(g_\nu)}{\partial z_i}
    \right)\\
  &=d_k^+(u)+(1\otimes\mathsfit q)a\\
  &=(1\otimes\mathsfit q)a.
\end{align*}
Then we have 
\[
(1\otimes\mathsfit q)\left(\frac{\partial}{\partial t}\otimes1\right)u
=
d^+(d^+(u))=d^+((1\otimes\mathsfit q)a)=(1\otimes\mathsfit q)d^+(a).
\]
Since
the operator \(1\otimes\mathsfit q\) acts injectively
on \(P\otimes\C[\boldsymbol z]\), we obtain
\begin{equation}
  \label{eq1}
    d^+(a)=\left(\frac{\partial}{\partial t}\otimes1\right)u.
\end{equation}
Set \(b=u-\bigl(\sum_{i=1}^n\xi_i\otimes z_i\bigr)a\).
Since \(d^+=\sum_{i=1}^n(\partial/\partial\xi_i)\otimes z_i
  +(\sum_{i=1}^n\xi_i\otimes z_i)((\partial/\partial t)\otimes1)\),
we deduce from \cref{eq1} that
\[
  \left(\sum_{i=1}^n\frac{\partial}{\partial\xi_i}\otimes z_i\right)a
    =\left(\frac{\partial}{\partial t}\otimes1\right)b.
\]

From the relations
\[
  \left[d^+,\sum_{i=1}^n\xi_i\otimes z_i\right]=1\otimes\mathsfit q,
  \qquad \left(\sum_{i=1}^n\xi_i\otimes z_i\right)^2=0,
\]
we obtain
\begin{align*}
  d^+(b)
  &=d^+(u)-(1\otimes\mathsfit q)a
    +\left(\sum_{i=1}^n\xi_i\otimes z_i\right)d^+(a)\\
  &=\left(\sum_{i=1}^n\xi_i\otimes z_i\right)
    \left(\frac{\partial}{\partial t}\otimes1\right)u.
\end{align*}
This gives 
\begin{align*}
  \left(\sum_{i=1}^n\frac{\partial}{\partial\xi_i}\otimes z_i\right)b
    &=\left(\sum_{i=1}^n\xi_i\otimes z_i\right)
      \left(\frac{\partial}{\partial t}\otimes1\right)(u-b)\\
    &=\left(\sum_{i=1}^n\xi_i\otimes z_i\right)^2
      \left(\frac{\partial}{\partial t}\otimes1\right)a=0.
\end{align*}

By the Claim, there exists
\(v\in P\otimes\C[\boldsymbol z]_{k-1}\) such that
\[
  \left(\sum_{i=1}^n\frac{\partial}{\partial\xi_i}\otimes z_i\right)v=b.
\]
Then we have
\[
  \left(\sum_{i=1}^n\frac{\partial}{\partial\xi_i}\otimes z_i\right)
  \left(a-\left(\frac{\partial}{\partial t}\otimes1\right)v\right)
  =\left(\frac{\partial}{\partial t}\otimes1\right)b
   -\left(\frac{\partial}{\partial t}\otimes1\right)b=0.
\]
As \(k-1>0\), by the Claim, there exists
\(w\in P\otimes\C[\boldsymbol z]_{k-2}\) satisfying
\[
  \left(\sum_{i=1}^n\frac{\partial}{\partial\xi_i}\otimes z_i\right)w
  =a-\left(\frac{\partial}{\partial t}\otimes1\right)v.
\]
Therefore, we obtain
\begin{align*}
  u
  &=b+\left(\sum_{i=1}^n\xi_i\otimes z_i\right)a\\
  &=d^+(v)+\left(\sum_{i=1}^n\xi_i\otimes z_i\right)
    \left(a-\left(\frac{\partial}{\partial t}\otimes1\right)v\right)\\
  &=d^+(v)+\left(\sum_{i=1}^n\xi_i\otimes z_i\right)
    \left(\sum_{s=1}^n\frac{\partial}{\partial\xi_s}\otimes z_s\right)w\\
  &=d^+(v)+\left(\sum_{i=1}^n\xi_i\otimes z_i\right)d^+(w)\\
  &=d^+\!\left(v-\left(\sum_{i=1}^n\xi_i\otimes z_i\right)w\right)
    +(1\otimes\mathsfit q)w.
\end{align*}
Put \(\omega=v-\bigl(\sum_{i=1}^n\xi_i\otimes z_i\bigr)w
\in P\otimes\C[\boldsymbol z]_{k-1}\).
We have
\[
  u=(1\otimes\mathsf{pr}_k)d^+(\omega)
    =d_{k-1}^+\bigl((1\otimes\mathsf{pr}_{k-1})\omega\bigr)
    \in\operatorname{im}d_{k-1}^+.
\]
Since $u\in\ker d_k^+$ is arbitrary, we obtain $\ker d_k^+\subseteq \operatorname{im}d_{k-1}^+$ for $k\geq 2$.

The reverse inclusion follows from \cref{prop:contact-differentials}.
\end{proof}

Let \(P\) be a \(K_{1,n}\)-module. For \(k\geq1\), set
\[
  B^+_k(P)\coloneqq\operatorname{im}d_{k-1}^+
    \subseteq F(P,\mathsf H_k(k)).
\]
For homogeneous \(f\in A_{1,n}\) and \(k\geq1\), define the linear map
\[
  \mathtt I_{f,k}\colon F(P,\mathsf H_k(k))
      \longrightarrow F(P,\mathsf H_{k-1}(k-1))
\]
by
\begin{equation}\label{eq:positive-polynomial-operator}
  \mathtt I_{f,k}\!\left(\sum_{\nu=1}^m p_\nu\otimes g_\nu\right)
  =\sum_{\nu=1}^m\sum_{i=1}^n
     \left((-1)^{|f|}\mathscr D_i(f)p_\nu
          +\frac{2}{n+2k-2}\,f\mathscr D_i p_\nu\right)
        \otimes\frac{\partial(g_\nu)}{\partial z_i},
\end{equation}
where \(p_\nu\in P\) and \(g_\nu\in\mathsf H_k\).
Set \(\mathtt I_{f,0}=0\).

\begin{lemma}\label{lem:positive-universal-submodule}
Let \(P\) be a \(K_{1,n}\)-module and \(k\geq1\).
For every nonzero \(\mathcal K(1,n)\)-submodule \(N\) of
\(F(P,\mathsf H_k(k))\), there exists a nonzero \(K_{1,n}\)-submodule \(P'\subseteq P\)
such that \(
B_k^+(P')
=d_{k-1}^+\bigl(P'\otimes\mathsf H_{k-1}\bigr)
\subseteq N\).
\end{lemma}

\begin{proof}
Put
\[
L=\left\{ x\in F(P,\mathsf{H}_{k-1}(k-1)) \middle| d_{k-1}^{+}\left( x \right) \in N \right\}.
\]
Since \(d_{k-1}^+\) is an odd \(\mathcal K(1,n)\)-module homomorphism,
\(L\) is a \(\mathcal K(1,n)\)-submodule of $ F(P,\mathsf{H}_{k-1}(k-1))$.
We first prove the following claim.

\medskip
\noindent\textit{Claim.}
There exists a nonzero vector
\(v\in P\otimes\mathsf H_{k-1}\) such that
\((g\otimes1)v\in L\) for every \(g\in A_{1,n}\).

Let \(f\in A_{1,n}\) be homogeneous. By definition,
\[
 \bigl(\widetilde{\tau}^+(\kappa(f))
       -\widetilde{\tau}^-(\kappa(f))\bigr)w
 =(n+2j-2)\left(\frac{\partial(f)}{\partial t}\otimes1\right)w
 \qquad(w\in P\otimes\mathsf H_j,\ j\geq0).
\]
Moreover, we have
\begin{align}
 &(-1)^{|f|}d^-\left(
   \left(\frac{\partial(f)}{\partial t}\otimes1\right)u
 \right) \notag\\
 &\quad=
 (-1)^{|f|}\sum_{i=1}^n
 \left(\mathscr D_i\otimes\frac{\partial}{\partial z_i}\right)
 \left(\frac{\partial(f)}{\partial t}\otimes1\right)u \notag\\
 &\quad=
 (-1)^{|f|}\sum_{i=1}^n
 \left(
   \mathscr D_i\,\frac{\partial(f)}{\partial t}
   \otimes\frac{\partial}{\partial z_i}
 \right)u \notag\\
 &\quad=
 (-1)^{|f|}\sum_{i=1}^n
 \left[
   \left(
     \mathscr D_i\!\left(\frac{\partial(f)}{\partial t}\right)
     +(-1)^{|f|}\frac{\partial(f)}{\partial t}\mathscr D_i
   \right)
   \otimes\frac{\partial}{\partial z_i}
 \right]u \notag\\
 &\quad=
 (-1)^{|f|}\sum_{i=1}^n
 \left(
   \mathscr D_i\!\left(\frac{\partial(f)}{\partial t}\right)
   \otimes\frac{\partial}{\partial z_i}
 \right)u
 +\sum_{i=1}^n
 \left(
   \frac{\partial(f)}{\partial t}\mathscr D_i
   \otimes\frac{\partial}{\partial z_i}
 \right)u \notag\\
 &\quad=
 \left(\frac{\partial(f)}{\partial t}\otimes1\right)
 \left(\sum_{i=1}^n
   \mathscr D_i\otimes\frac{\partial}{\partial z_i}\right)u
 +(-1)^{|f|}\sum_{i=1}^n
 \left(
   \mathscr D_i\!\left(\frac{\partial(f)}{\partial t}\right)
   \otimes\frac{\partial}{\partial z_i}
 \right)u \notag\\
 &\quad=
 \left(\frac{\partial(f)}{\partial t}\otimes1\right)d^-(u)
 +(-1)^{|f|}\sum_{i=1}^n
 \left(
   \mathscr D_i\!\left(\frac{\partial(f)}{\partial t}\right)
   \otimes\frac{\partial}{\partial z_i}
 \right)u, \label{eq:positive-derivative-product-rule}
\end{align}
where \(u\in P\otimes\mathsf H_k\).
Using \cref{eq:positive-derivative-product-rule}, we obtain
\begin{align}
 &\widetilde{\tau}^+(\kappa(f))d^-(u)
   -(-1)^{|f|}d^-\bigl(\widetilde{\tau}^+(\kappa(f))u\bigr) \notag\\
 &\quad=(n+2k-4)
       \left(\frac{\partial(f)}{\partial t}\otimes1\right)d^-(u)
       -(-1)^{|f|}(n+2k-2)d^-\left(
         \left(\frac{\partial(f)}{\partial t}\otimes1\right)u
       \right) \notag\\
 &\quad=-2\left(\frac{\partial(f)}{\partial t}\otimes1\right)d^-(u)
       -(-1)^{|f|}(n+2k-2)\sum_{i=1}^n
        \left(
          \mathscr D_i\!\left(\frac{\partial(f)}{\partial t}\right)
          \otimes\frac{\partial}{\partial z_i}
        \right)u \notag\\
 &\quad=-(n+2k-2)\mathtt I_{\partial(f)/\partial t,k}(u), \label{eq:positive-mixed-action-dminus}
\end{align}
where \(u\in P\otimes\mathsf H_k\).
Using \cref{eq:positive-mixed-action-dminus}, we obtain
\begin{equation}
 \bigl[\widetilde{\tau}^+(\kappa(f)),d_{k-1}^+d^-\bigr](u)
 =-(-1)^{|f|}(n+2k-2)\,
   d_{k-1}^+\!\left(\mathtt I_{\partial(f)/\partial t,k}(u)\right) \label{eq:positive-action-commutator}
\end{equation}
for all
\(u\in P\otimes\mathsf H_k\).

For \(u\in P\otimes\mathsf H_k\), we have
\begin{align}
 d^+\bigl(d^-(u)\bigr)
 &=\left(\sum_{s=1}^n\mathscr D_s\otimes z_s\right)
   \left(\sum_{i=1}^n\mathscr D_i\otimes
         \frac{\partial}{\partial z_i}\right)u \notag\\
 &=\sum_{s,i=1}^n
   \left(\mathscr D_s\mathscr D_i
         \otimes z_s\frac{\partial}{\partial z_i}\right)u \notag\\
 &=\sum_{i=1}^n
   \left(\mathscr D_i^2\otimes z_i\frac{\partial}{\partial z_i}\right)u \notag\\
 &\quad+\sum_{1\leq s<i\leq n}
   \left(
     \mathscr D_s\mathscr D_i\otimes z_s\frac{\partial}{\partial z_i}
     +\mathscr D_i\mathscr D_s\otimes z_i\frac{\partial}{\partial z_s}
   \right)u \notag\\
 &=\left(\frac{\partial}{\partial t}
         \otimes\sum_{i=1}^n z_i\frac{\partial}{\partial z_i}\right)u
   +\sum_{1\leq s<i\leq n}
   \left(
     \mathscr D_s\mathscr D_i\otimes
     \left(z_s\frac{\partial}{\partial z_i}
          -z_i\frac{\partial}{\partial z_s}\right)
   \right)u \notag\\
 &=k\left(\frac{\partial}{\partial t}\otimes1\right)u
   +\sum_{1\leq s<i\leq n}
   \left(
     \mathscr D_s\mathscr D_i\otimes
     \left(z_s\frac{\partial}{\partial z_i}
          -z_i\frac{\partial}{\partial z_s}\right)
   \right)u
   \in P\otimes\mathsf H_k. \label{eq:positive-unprojected-composition}
\end{align}
Using \cref{eq:positive-unprojected-composition}, we obtain
\begin{align}
 d_{k-1}^+\bigl(d^-(u)\bigr)
 &=(1\otimes\mathsf{pr}_k)\bigl(d^+(d^-(u))\bigr) \notag\\
 &=d^+\bigl(d^-(u)\bigr) \notag\\
 &=k\left(\frac{\partial}{\partial t}\otimes1\right)u
   +\sum_{1\leq s<i\leq n}
   \left(
     \mathscr D_s\mathscr D_i\otimes
     \left(z_s\frac{\partial}{\partial z_i}
          -z_i\frac{\partial}{\partial z_s}\right)
   \right)u, \label{eq:positive-projected-composition}
\end{align}
where \(u\in P\otimes\mathsf H_k\).

By definition, we have
\begin{alignat}{2}
 \mathscr D_s\mathscr D_i-\kappa(\xi_s)\kappa(\xi_i)
 &= -2\frac{\partial}{\partial t}\kappa(\xi_s\xi_i)
 &\qquad& (1\leq s,i\leq n,\ s\neq i),
 \label{eq:positive-contact-odd-product}\\
 \kappa(\xi_s)\kappa(\xi_i)\kappa(\xi_s\xi_i)
 &= \frac{\partial}{\partial t}\kappa(\xi_s\xi_i)^2
 &\qquad& (1\leq s,i\leq n),
 \label{eq:positive-contact-cubic-product}\\
 \widetilde{\tau}^+(\kappa(\xi_s\xi_i))
 &= \kappa(\xi_s\xi_i)\otimes1-1\otimes R_{s,i}
 &\qquad& (1\leq s,i\leq n),
 \label{eq:positive-action-xi-pair}\\
 \widetilde{\tau}^+(\kappa(\xi_i))
 &= \kappa(\xi_i)\otimes1
 &\qquad& (1\leq i\leq n),
 \label{eq:positive-action-xi-single}\\
 \widetilde{\tau}^+(\kappa(1))
 &= 2\frac{\partial}{\partial t}\otimes1.
 \label{eq:positive-action-constant}
\end{alignat}
For each \(s<i\), applying \crefrange{eq:positive-action-xi-pair}{eq:positive-action-constant} and simplifying with \cref{eq:positive-contact-odd-product,eq:positive-contact-cubic-product}, we obtain
\begin{align}
 &\widetilde{\tau}^+\left(
   \tfrac12\kappa(1)\kappa(\xi_s\xi_i)^2
   -\kappa(\xi_s)\kappa(\xi_i)\kappa(\xi_s\xi_i)
 \right) \notag\\
 &\qquad=
 \mathscr D_s\mathscr D_i\otimes
 \left(
   z_s\frac{\partial}{\partial z_i}
   -z_i\frac{\partial}{\partial z_s}
 \right)
 +\frac{\partial}{\partial t}\otimes
 \left(
   z_s\frac{\partial}{\partial z_i}
   -z_i\frac{\partial}{\partial z_s}
 \right)^2. \label{eq:positive-cubic-rotation-action}
\end{align}
For \(u\in P\otimes\mathsf H_k\), using \cref{eq:positive-projected-composition,eq:positive-cubic-rotation-action}, we obtain
\begin{align}
 d_{k-1}^+\bigl(d^-(u)\bigr)
 &=k\left(\frac{\partial}{\partial t}\otimes1\right)u
   +\sum_{1\leq s<i\leq n}
    \left(
      \mathscr D_s\mathscr D_i\otimes
      \left(
        z_s\frac{\partial}{\partial z_i}
        -z_i\frac{\partial}{\partial z_s}
      \right)
    \right)u
    \notag\\
 &=k\left(\frac{\partial}{\partial t}\otimes1\right)u
   +\sum_{1\leq s<i\leq n}
    \widetilde{\tau}^+\!\left(
      \tfrac12\kappa(1)\kappa(\xi_s\xi_i)^2
      -\kappa(\xi_s)\kappa(\xi_i)\kappa(\xi_s\xi_i)
    \right)u
    \notag\\
 &\quad
   -\left(
      \frac{\partial}{\partial t}\otimes
      \sum_{1\leq s<i\leq n}
      \left(
        z_s\frac{\partial}{\partial z_i}
        -z_i\frac{\partial}{\partial z_s}
      \right)^2
    \right)u
    \notag\\
 &=k\left(\frac{\partial}{\partial t}\otimes1\right)u
   +k(k+n-2)\left(\frac{\partial}{\partial t}\otimes1\right)u
    \notag\\
 &\quad
   +\sum_{1\leq s<i\leq n}
    \widetilde{\tau}^+\!\left(
      \tfrac12\kappa(1)\kappa(\xi_s\xi_i)^2
      -\kappa(\xi_s)\kappa(\xi_i)\kappa(\xi_s\xi_i)
    \right)u
    \notag\\
 &=\frac{k(k+n-1)}{2}\,\widetilde{\tau}^+(\kappa(1))u
    \notag\\
 &\quad
   +\sum_{1\leq s<i\leq n}
    \widetilde{\tau}^+\!\left(
      \tfrac12\kappa(1)\kappa(\xi_s\xi_i)^2
      -\kappa(\xi_s)\kappa(\xi_i)\kappa(\xi_s\xi_i)
    \right)u
    \notag\\
 &=\widetilde{\tau}^+\!\Biggl(
     \frac{k(k+n-1)}{2}\kappa(1)
     +\sum_{1\leq s<i\leq n}
      \Bigl(
        \tfrac12\kappa(1)\kappa(\xi_s\xi_i)^2
        -\kappa(\xi_s)\kappa(\xi_i)\kappa(\xi_s\xi_i)
      \Bigr)
   \Biggr)u. \label{eq:positive-uniqueness-action-algebra}
\end{align}

Since \(N\) is a \(\mathcal K(1,n)\)-submodule,
\cref{eq:positive-uniqueness-action-algebra} shows that
\(d_{k-1}^+d^-(N)\subseteq N\). Therefore, we have
\[
[\widetilde{\tau}^+(\kappa(f)),d_{k-1}^+d^-](N)\subseteq N.
\]
By \cref{eq:positive-action-commutator}, we have
\(d_{k-1}^+(\mathtt I_{\partial(f)/\partial t,k}(N))\subseteq N\),
so \[
\mathtt I_{\partial(f)/\partial t,k}(N)\subseteq L.
\]
In particular, taking
\(f=t^{r+1}\xi_{\llrr}/(r+1)\), we obtain
\begin{equation}
 \mathtt I_{t^r\xi_{\llrr},k}(N)\subseteq L \qquad(r\geq0). \label{eq:positive-top-operator}
\end{equation}

Take a nonzero homogeneous vector \(x\in N\). 
Using the decomposition $P=\bigoplus_{r=0}^n P^\flat\otimes\Lambda^r(n)$,
where \(\Lambda^r(n)\) is spanned by the monomials \(\xi_I\) with
\(|I|=r\),
we write
\[
 x=\sum_{J\subseteq\llrr}(\xi_J\otimes1)x_J,
 \qquad x_J\in P^\flat\otimes\mathsf H_k.
\]
Choose \(I=\{i_1<\cdots<i_m\}\) such that \(x_I\ne0\) and
\(|I|=\min\{|J|\mid x_J\ne0\}\). Set
\begin{align}
 \varpi&=\bigl(\kappa(\xi_{i_m})\cdots\kappa(\xi_{i_1})\otimes1\bigr)x \notag\\
  &=\widetilde{\tau}^+(\kappa(\xi_{i_m}))\cdots
    \widetilde{\tau}^+(\kappa(\xi_{i_1}))x\in N. \label{eq:positive-extracted-varpi}
\end{align}
Here we used \cref{eq:positive-action-xi-single}.
Let \(\varpi_0\) be the component
of \(\varpi\) in \(P^\flat\otimes\Lambda^0(n)\otimes\mathsf H_k\).
Using \cref{eq:positive-extracted-varpi} and
\(\kappa(\xi_{i})=\xi_{i}\partial/\partial t
-\partial/\partial\xi_{i}\) for $1\leq i\leq n$,
we obtain \(\varpi_0=\pm x_I\ne0\).

Set \(w=\mathtt I_{\xi_{\llrr},k}(\varpi)\). By \cref{eq:positive-top-operator,eq:positive-extracted-varpi}, \(w\in L\). Then
\begin{align}
 w&=\mathtt I_{\xi_{\llrr},k}(\varpi) \notag\\
  &=(-1)^{|\xi_{\llrr}|}\sum_{s=1}^n
    \left(\mathscr D_s(\xi_{\llrr})
          \otimes\frac{\partial}{\partial z_s}\right)\varpi
    +\frac{2}{n+2k-2}(\xi_{\llrr}\otimes1)d^-(\varpi) \notag\\
  &=(-1)^n\sum_{s=1}^n
    \left(\frac{\partial(\xi_{\llrr})}{\partial\xi_s}
          \otimes\frac{\partial}{\partial z_s}\right)\varpi
    +\frac{2}{n+2k-2}(\xi_{\llrr}\otimes1)d^-(\varpi). \label{eq:positive-direct-w}
\end{align}

For \(r\geq0\),
since \(\varpi\in N\), \cref{eq:positive-top-operator} gives
\begin{align}
 (t^r\otimes1)w
 &=(t^r\otimes1)\mathtt I_{\xi_{\llrr},k}(\varpi) \notag\\
 &=\mathtt I_{t^r\xi_{\llrr},k}(\varpi)
   \in \mathtt I_{t^r\xi_{\llrr},k}(N)\subseteq L. \label{eq:positive-multiples-of-w}
\end{align}
Since $
\varpi_0\in P^\flat\otimes\Lambda^0(n)\otimes\mathsf H_k
$, we have
\[
 \sum_{s=1}^n(1\otimes z_s)
 \left(1\otimes\frac{\partial}{\partial z_s}\right)\varpi_0
 =k\varpi_0\ne0.
\]
Then we can
choose \(1\leq i_0\leq n\) such that
\(\left(1\otimes\frac{\partial}{\partial z_{i_0}}\right)\varpi_0\ne0\).
By \cref{eq:positive-direct-w},
\[
 w\in P^\flat\otimes
 \bigl(\Lambda^{n-1}(n)\oplus\Lambda^n(n)\bigr)
 \otimes\mathsf H_{k-1}.
\]
Set $v=(\xi_{i_0}\otimes1)w$.
Using \cref{eq:positive-direct-w}, we obtain
\begin{align}
 v&=(\xi_{i_0}\otimes1)w \notag\\
  &=(-1)^n\sum_{s=1}^n
    \left(\xi_{i_0}\frac{\partial(\xi_{\llrr})}{\partial\xi_s}
          \otimes\frac{\partial}{\partial z_s}\right)\varpi \notag\\
  &=(-1)^n\left(\xi_{\llrr}\otimes
          \frac{\partial}{\partial z_{i_0}}\right)\varpi \notag\\
  &=(-1)^n(\xi_{\llrr}\otimes1)
    \left(1\otimes\frac{\partial}{\partial z_{i_0}}\right)\varpi_0\ne 0. \label{eq:positive-extracted-v}
\end{align}

For \(r\geq0\), using \cref{eq:positive-direct-w,eq:positive-extracted-v}, we obtain
\begin{align}
 &\widetilde{\tau}^+(\kappa(t\xi_{i_0}))(t^r\otimes1)w
  -(\kappa(\xi_{i_0})\otimes1)(t^{r+1}\otimes1)w \notag\\
 &\quad=(t\kappa(\xi_{i_0})t^r\otimes1)w
        -(\kappa(\xi_{i_0})t^{r+1}\otimes1)w \notag\\
 &\qquad+(t^r\otimes1)
    \left(\xi_{i_0}
      \left(\sum_{s=1}^n\xi_s\frac{\partial}{\partial\xi_s}+k-1\right)
      \otimes1\right)w \notag\\
 &\qquad+(t^r\otimes1)\sum_{s=1}^n
    \left(\xi_s\otimes
      \left(z_s\frac{\partial}{\partial z_{i_0}}
           -z_{i_0}\frac{\partial}{\partial z_s}\right)\right)w \notag\\
 &\quad=\bigl((t\kappa(\xi_{i_0})-\kappa(\xi_{i_0})t)t^r
              \otimes1\bigr)w \notag\\
 &\qquad+\bigl((n-1)+(k-1)\bigr)(t^r\otimes1)(\xi_{i_0}\otimes1)w
        +(k-1)(t^r\otimes1)v \notag\\
 &\quad=-\bigl([\kappa(\xi_{i_0}),t]t^r\otimes1\bigr)w
        +(n+k-2)(t^r\otimes1)v+(k-1)(t^r\otimes1)v \notag\\
 &\quad=-(t^r\otimes1)(\xi_{i_0}\otimes1)w
        +(n+k-2)(t^r\otimes1)v+(k-1)(t^r\otimes1)v \notag\\
 &\quad=\bigl(-1+(n+k-2)+(k-1)\bigr)(t^r\otimes1)v \notag\\
 &\quad=(n+2k-4)(t^r\otimes1)v. \label{eq:positive-direct-odd-extraction}
\end{align}
Using \cref{eq:positive-action-xi-single,eq:positive-multiples-of-w,eq:positive-direct-odd-extraction}, we obtain
\((t^r\otimes1)v\in L\) for every \(r\geq0\).

Let \(m,r\in\Z\). By \cref{eq:positive-extracted-v},
\(v\in P^\flat\otimes\Lambda^n(n)\otimes\mathsf H_{k-1}\),
so we obtain
\begin{align}
 &\widetilde{\tau}^+(\kappa(t^m))(t^r\otimes1)v
  -2\left(\frac{\partial}{\partial t}\otimes1\right)
      (t^{m+r}\otimes1)v \notag\\
 &\quad=2\left(t^m\frac{\partial}{\partial t}\otimes1\right)
          (t^r\otimes1)v
        +m(n+k-1)(t^{m+r-1}\otimes1)v \notag\\
 &\qquad-2\left(\frac{\partial}{\partial t}\otimes1\right)
           (t^{m+r}\otimes1)v \notag\\
 &\quad=2\left(t^{m+r}\frac{\partial}{\partial t}\otimes1\right)v
        +2r(t^{m+r-1}\otimes1)v
        +m(n+k-1)(t^{m+r-1}\otimes1)v \notag\\
 &\qquad-2\left(t^{m+r}\frac{\partial}{\partial t}\otimes1\right)v
        -2(m+r)(t^{m+r-1}\otimes1)v \notag\\
 &\quad=\bigl(2r+m(n+k-1)-2(m+r)\bigr)(t^{m+r-1}\otimes1)v \notag\\
 &\quad=\bigl(m(n+k-1)-2m\bigr)(t^{m+r-1}\otimes1)v \notag\\
 &\quad=m(n+k-3)(t^{m+r-1}\otimes1)v. \label{eq:derived-pure-t-identity}
\end{align}
Taking \(m=-1\) in \cref{eq:derived-pure-t-identity} and using \cref{eq:positive-action-constant}, we obtain
\begin{align}
 (n+k-3)(t^{r-2}\otimes1)v
 &=2\left(\frac{\partial}{\partial t}\otimes1\right)
     (t^{r-1}\otimes1)v
   -\widetilde{\tau}^+(\kappa(t^{-1}))(t^r\otimes1)v \notag\\
 &=\widetilde{\tau}^+(\kappa(1))
     (t^{r-1}\otimes1)v
   -\widetilde{\tau}^+(\kappa(t^{-1}))(t^r\otimes1)v. \label{eq:positive-negative-power-recursion}
\end{align}
Using \cref{eq:positive-direct-odd-extraction,eq:positive-negative-power-recursion}, we obtain
\((t^{i}\otimes1)v\in L\) for all $i<0$.
Finally, since \((\xi_s\otimes1)v=0\) for every \(1\leq s\leq n\), we have
\[
 (A_{1,n}\otimes 1)v
 =\operatorname{span}_{\C}\{(t^r\otimes1)v\mid r\in\Z\}
 \subseteq L.
\]
This proves the claim.

Set
\[
 S=\{x\in P\otimes \mathsf H_{k-1}\mid (g\otimes1)x\in L
                         \text{ for every }g\in A_{1,n}\}.
\]
We have \(0\ne v\in S\subseteq L\). By definition,
\((A_{1,n}\otimes1)S\subseteq S\). For homogeneous
\(f,g\in A_{1,n}\), the identity
\[
 [\widetilde{\tau}^+(\kappa(f)),g\otimes1]=\kappa(f)(g)\otimes1
\]
shows that
\(\widetilde{\tau}^+(\kappa(f))S\subseteq S\). Using \cref{eq:positive-action-xi-single,eq:positive-action-constant}, we obtain
\[
\left(\frac{\partial}{\partial t}\otimes1\right)S\subseteq S\quad,\quad
(\kappa(\xi_i)\otimes1)S\subseteq S.
\]
Since $ \frac{\partial}{\partial\xi_i}
 =\xi_i\frac{\partial}{\partial t}-\kappa(\xi_i)$,
it follows that 
\[
(K_{1,n}\otimes1)S\subseteq S.
\]
Moreover, by \cref{eq:positive-action-xi-pair},
\[
 1\otimes\left(z_s\frac{\partial}{\partial z_i}
              -z_i\frac{\partial}{\partial z_s}\right)
 =\kappa(\xi_s\xi_i)\otimes1-\widetilde{\tau}^+(\kappa(\xi_s\xi_i)),
\]
so
\[
 \left(1\otimes
   \left(z_s\frac{\partial}{\partial z_i}
        -z_i\frac{\partial}{\partial z_s}\right)\right)S
 \subseteq S.
\]
Thus \((1\otimes U(\mathfrak{so}(n)))S\subseteq S\).
Since \(\mathsf H_{k-1}\) is a finite-dimensional simple
\(\mathfrak{so}(n)\)-module by \cref{l1}, the density theorem gives
\[
 (1\otimes\operatorname{End}_{\C}(\mathsf H_{k-1}))S\subseteq S.
\]

Define
\[
 P'=\{p\in P\mid p\otimes e\in S\text{ for every }e\in \mathsf H_{k-1}\}.
\]
Fix a basis \(e_1,\ldots,e_d\) of \(\mathsf H_{k-1}\).
For \(1\leq a,b\leq d\), let
\(E_{b,a}\in\operatorname{End}_{\C}(\mathsf H_{k-1})\) be
defined by \(E_{b,a}(e_c)=\delta_{a,c}e_b\) for \(1\leq c\leq d\).
Let \(x\in S\) and write \(x=\sum_{c=1}^d p_c\otimes e_c\), with \(p_c\in P\).
Then
\[
 (1\otimes E_{b,a})x
 =\sum_{c=1}^d p_c\otimes E_{b,a}(e_c)
 =p_a\otimes e_b\in S
 \qquad(1\leq a,b\leq d).
\]
For each \(1\leq a\leq d\) and every \(e=\sum_{b=1}^d\lambda_b e_b\in\mathsf H_{k-1}\), we have
\[
 p_a\otimes e=\sum_{b=1}^d\lambda_b(p_a\otimes e_b)\in S.
\]
Thus \(p_a\in P'\) for every \(1\leq a\leq d\) , and hence \(x\in P'\otimes\mathsf H_{k-1}\).
Therefore, we have
\[
S\subseteq P'\otimes\mathsf H_{k-1}.
\]
By definition of \(P'\), we have
\[
 P'\otimes\mathsf H_{k-1}
 =\operatorname{span}_{\C}\{p\otimes e\mid p\in P',\ e\in\mathsf H_{k-1}\}
 \subseteq S.
\]
It follows that \(S=P'\otimes\mathsf H_{k-1}\), so \(S\ne0\) implies \(P'\ne0\).

For \(a\in K_{1,n}\), \(p\in P'\), and \(e\in\mathsf H_{k-1}\), we have
\[
 ap\otimes e=(a\otimes1)(p\otimes e)\in S,
\]
since \((a\otimes1)S\subseteq S\). Hence \(ap\in P'\), and \(P'\) is a
nonzero \(K_{1,n}\)-submodule of \(P\). Since \(S\subseteq L\), we obtain
\[
 B_k^+(P')
 =d_{k-1}^+(P'\otimes\mathsf H_{k-1})
 =d_{k-1}^+(S)
 \subseteq d_{k-1}^+(L)
 \subseteq N.
\]
\end{proof}

\begin{proposition}\label{prop:unique-simple-positive-image}
Let \(P\) be a simple \(K_{1,n}\)-module and \(k\geq1\).
Every nonzero \(\mathcal K(1,n)\)-submodule of \(F(P,\mathsf H_k(k))\)
contains \(B_k^+(P)\). In particular, \(F(P,\mathsf H_k(k))\) is
indecomposable as a \(\mathcal K(1,n)\)-module and \(B_k^+(P)\) is the
unique simple submodule.
\end{proposition}

\begin{proof}
Let \(N\) be a nonzero \(\mathcal K(1,n)\)-submodule of
\(F(P,\mathsf H_k(k))\). By \cref{lem:positive-universal-submodule},
there exists a nonzero \(K_{1,n}\)-submodule \(P'\subseteq P\) such that
\(B_k^+(P')\subseteq N\). Since \(P\) is simple, \(P'=P\), and hence
\[
 B_k^+(P)\subseteq N.
\]
This shows that 
any nonzero \(\mathcal K(1,n)\)-submodule of
\(F(P,\mathsf H_k(k))\) contains \(B_k^+(P)\). Therefore, \(B_k^+(P)\) is the
unique simple submodule and \(F(P,\mathsf H_k(k))\) is indecomposable.
\end{proof}

\begin{corollary}\label{cor:positive-simple-quotient}
Let \(P\) be a simple \(K_{1,n}\)-module and \(k\geq0\).
Then \(\ker d_k^+\) is a maximal proper \(\mathcal K(1,n)\)-submodule
of \(F(P,\mathsf H_k(k))\), and
\[
 F(P,\mathsf H_k(k))/\ker d_k^+\cong\Pi B_{k+1}^+(P)
\]
as \(\mathcal K(1,n)\)-modules.
\end{corollary}

\begin{proof}
By \cref{prop:contact-differentials}, \(d_k^+\) is an odd
\(\mathcal K(1,n)\)-module homomorphism with image \(B_{k+1}^+(P)\).
Hence it induces the even isomorphism
\[
 F(P,\mathsf H_k(k))/\ker d_k^+\cong \Pi B_{k+1}^+(P).
\]
Since \(k+1\geq1\), \cref{prop:unique-simple-positive-image} gives
that \(B_{k+1}^+(P)\) is simple. Thus
\(\ker d_k^+\) is a maximal proper submodule.
\end{proof}

By definition, 
\(\mathsf H_0(0)=\C1\) is the trivial
\(\mathfrak{cso}(n)\)-module, whence
we identify $F(P,\mathsf H_0(0))= P$.

\begin{proposition}\label{prop:positive-degree-zero}
Let \(P\) be a simple \(K_{1,n}\)-module. Under the identification
\(F(P,\mathsf H_0(0))=P\), we have
\[
 \ker d_0^+
 =\left\{p\in P\ \middle|\
   \frac{\partial}{\partial t}\,p=0,\quad
   \frac{\partial}{\partial\xi_i}\,p=0
   \quad(1\leq i\leq n)\right\}.
\]
Up to parity change of \(P\), the following statements hold.
\begin{enumerate}
\item[\textup{(1)}]
If $P\ncong A_{1,n}$, we have
\(\ker d_0^+=0\) and \(F(P,\mathsf H_0(0))=P\) is simple as a \(\mathcal K(1,n)\)-module.

\item[\textup{(2)}]
If 
\(P=A_{1,n}\), then \(\ker d_0^+=\C\) is the unique nonzero proper \(\mathcal K(1,n)\)-submodule
of \(F(P,\mathsf H_0(0))=P\), and $A_{1,n}/\C\cong \Pi B_1^+(A_{1,n})$.
\end{enumerate}
In both cases, \(P\) is indecomposable as a \(\mathcal K(1,n)\)-module.
\end{proposition}

\begin{proof}
Since \(z_1,\ldots,z_n\) form a basis of \(\mathsf H_1\), for every
\(p\in P\) we have
\[
 d_0^+(p)=\sum_{i=1}^n\mathscr D_i p\otimes z_i=0
 \quad\Longleftrightarrow\quad
 \mathscr D_i p=0\quad(1\leq i\leq n).
\]
Since $\mathscr D_i^2=\frac{\partial}{\partial t}$ and
$\frac{\partial}{\partial\xi_i}
 =\mathscr D_i-\xi_i\frac{\partial}{\partial t}$ for all $1\leq i\leq n$,
 we have
\[
 \ker d_0^+
 =\left\{p\in P\ \middle|\
   \frac{\partial}{\partial t}\,p=0,\quad
   \frac{\partial}{\partial\xi_i}\,p=0
   \quad(1\leq i\leq n)\right\}.
\]

If $P\cong A_{1,n}$ up to parity change, it is easy to see that \(\ker d_0^+=\C\ne0\).
Suppose that \(\ker d_0^+\ne0\), and choose a nonzero homogeneous
\(p_0\in\ker d_0^+\). After a parity change of \(P\) if necessary,
we may assume that \(p_0\) is even. Since 
$\frac{\partial}{\partial t}\,p_0=\frac{\partial}{\partial\xi_i}\,p_0=0$ for all $1\leq i\leq n$,
$P=K_{1,n}p_0$ is a simple subquotient of $K_{1,n}/I$,
where $I$ is the left ideal of $K_{1,n}$ generated by $\frac{\partial}{\partial t},\frac{\partial}{\partial\xi_1},\cdots,\frac{\partial}{\partial\xi_n}$.
Since $K_{1,n}/I=A_{1,n}$ is simple as $K_{1,n}$-module, we know that $P\cong A_{1,n}$ up to parity change.
It follows that, up to parity change,
$$\ker d_0^+=\begin{cases}
	\mathbb{C},&\mathrm{if }\,\, P\cong A_{1,n}\\
	0,&\mathrm{if } \,\,P\ncong A_{1,n}.\\
\end{cases}$$

In case \textup{(1)}, \(\ker d_0^+=0\). Hence
\cref{cor:positive-simple-quotient} gives the simplicity of
\(P\cong P/\ker d_0^+\) as a \(\mathcal K(1,n)\)-module.

In case \textup{(2)}, take \(P=A_{1,n}\). Since \(\ker d_0^+=\C\),
\cref{cor:positive-simple-quotient} shows that $A_{1,n}/\C\cong \Pi B_1^+(A_{1,n})$ is
simple.
Let \(N\) be a nonzero \(\mathcal K(1,n)\)-submodule of \(A_{1,n}\) with
\(N\ne \C\). By simplicity of \(A_{1,n}/\C\),
\[
 0\ne (N+\C)/\C=A_{1,n}/\C.
\]
Hence \(N+\C=A_{1,n}\), so \(t+c\in N\) for some \(c\in\C\).
Since \(\kappa(1)=2\partial/\partial t\), we have
\[
 \kappa(1)(t+c)=2\in N.
\]
Thus \(\C\subseteq N\) and \(N=N+\C=A_{1,n}\). Therefore \(\C\)
is the unique nonzero proper \(\mathcal K(1,n)\)-submodule of
\(A_{1,n}\). 

In both cases, \(P\) is indecomposable.
\end{proof}

\section{Submodule structure of the negative complex}
\label{sec:negative-submodule-structure}

In this section, we study the complex \cref{negative complex}.

 For \(k\geq0\) and \(g,v\in\C[\boldsymbol z]_k\),
define the Fischer pairing by
\begin{equation}\label{eq:fischer-polynomial-pairing}
  (g,v)_F
    \coloneqq\left.
       g\!\left(\frac{\partial}{\partial z_1},\ldots,
                \frac{\partial}{\partial z_n}\right)(v)
       \right|_{\boldsymbol z=0}.
\end{equation}
For $\alpha\in \Z^n_+$, we define $\boldsymbol{z}^\alpha:=z_1^{\alpha_1}\cdots z_n^{\alpha_n}\in \C[\boldsymbol{z}]$,
$|\alpha|:=\alpha_1+\cdots+\alpha_n$ and $\alpha!:=\alpha_1!\cdots\alpha_n!$.

\begin{lemma}\label{lem:negative-fischer-pairing}
For every \(k\geq0\), the Fischer pairing restricts to a
nondegenerate bilinear form on \(\mathsf H_k\).
\end{lemma}

\begin{proof}
For \(|\alpha|=|\beta|=k\), the definition of the Fischer pairing gives
\[
 (\boldsymbol z^\alpha,\boldsymbol z^\beta)_F
 =\alpha!\,\delta_{\alpha,\beta}.
\]
Thus the Fischer pairing is symmetric and nondegenerate on
\(\C[\boldsymbol z]_k\). For \(k=0,1\), we have
\(\mathsf H_k=\C[\boldsymbol z]_k\), so the assertion follows.

Suppose that \(k\geq2\). For \(r\in\C[\boldsymbol z]_{k-2}\) and
\(v\in\C[\boldsymbol z]_k\), we have
\begin{align}
 (\mathsfit q r,v)_F
 &=\sum_{i=1}^n(z_i^2r,v)_F \notag\\
 &=\sum_{i=1}^n
   \left(r,\frac{\partial^2(v)}{\partial z_i^2}\right)_F
  =(r,\sigma_z(v))_F.
 \label{eq:negative-fischer-adjoint}
\end{align}

Let \(v\in\mathsf H_k\) satisfy \((h,v)_F=0\) for every
\(h\in\mathsf H_k\). Since $\C[\boldsymbol{z}]_k=\mathsf H_k\oplus \mathsfit q\C[\boldsymbol{z}]_{k-2}$, each
\(g\in\C[\boldsymbol z]_k\) can be written as
\(g=h+\mathsfit q r\), with \(h\in\mathsf H_k\) and
\(r\in\C[\boldsymbol z]_{k-2}\). Since \(\sigma_z(v)=0\),
\cref{eq:negative-fischer-adjoint} gives
\[
 (g,v)_F=(h,v)_F+(\mathsfit q r,v)_F
        =(h,v)_F+(r,\sigma_z(v))_F=0.
\]
Nondegeneracy on \(\C[\boldsymbol z]_k\) now gives \(v=0\).
\end{proof}

There is an involutive super antiautomorphism 
\(a\mapsto a^\star\) of \(K_{1,n}\) determined by
\[
  g^\star=g\quad(g\in A_{1,n}),\qquad
  \left(\frac{\partial}{\partial t}\right)^\star
      =-\frac{\partial}{\partial t},\qquad
  \left(\frac{\partial}{\partial\xi_i}\right)^\star
      =-\frac{\partial}{\partial\xi_i}\quad(1\leq i\leq n).
\]
Thus \((ab)^\star=(-1)^{|a||b|}b^\star a^\star\) for homogeneous
\(a,b\in K_{1,n}\).
Let $P$ be a $K_{1,n}$-module. Write \(P^\vee\) for the space \(P^*=\operatorname{Hom}(P,\C)\) with the
\(K_{1,n}\)-action
\[
  (a\varphi)(p)=(-1)^{|a||\varphi|}\varphi(a^\star p)
  \qquad(a\in K_{1,n},\ \varphi\in P^\vee,\ p\in P).
\]

Let \(F\) be a \(\mathcal{K}(1,n)\)-module. Write \(F^\vee\) for
the space \(F^*=\operatorname{Hom}_{\C}(F,\C)\) with the
\(\mathcal{K}(1,n)\)-action given by
\[
 (x\Phi)(u)=-(-1)^{|x||\Phi|}\Phi(xu)
\]
for homogeneous \(x\in\mathcal{K}(1,n)\) and \(\Phi\in F^\vee\),
and all \(u\in F\).

\begin{lemma}\label{lem:negative-full-dual}
Let \(P\) be a \(K_{1,n}\)-module, \(k\geq0\), and \(h\in\C\).
The bilinear pairing
\[
 \langle\cdot,\cdot\rangle\colon
 F(P^\vee,\mathsf H_k(2-n-h))\times F(P,\mathsf H_k(h))
 \longrightarrow\C
\]
defined on pure tensors by
\begin{equation}\label{eq:negative-tensor-pairing}
 \langle\varphi\otimes g,p\otimes v\rangle
 =\varphi(p)(g,v)_F
 \qquad(\varphi\in P^\vee,\ p\in P,\ g,v\in\mathsf H_k)
\end{equation}
induces an even isomorphism of \(\mathcal K(1,n)\)-modules
\begin{equation}\label{eq:negative-full-dual-isomorphism}
 F(P^\vee,\mathsf H_k(2-n-h))
 \longrightarrow F(P,\mathsf H_k(h))^\vee,\qquad
 X\longmapsto\langle X,\cdot\rangle.
\end{equation}
\end{lemma}

\begin{proof}
By \cref{lem:negative-fischer-pairing}, the map
\(g\mapsto(g,\cdot)_F\) identifies \(\mathsf H_k\) with
\(\mathsf H_k^*\). Since \(\mathsf H_k\) is finite-dimensional, we have
\[
 P^*\otimes\mathsf H_k
 \cong P^*\otimes\mathsf H_k^*
 \cong (P\otimes\mathsf H_k)^*.
\]
By \cref{eq:negative-tensor-pairing}, 
the map given by $\cref{eq:negative-full-dual-isomorphism}$ is a bijection.

Let \(f\in A_{1,n}\) be homogeneous. Since
\(\mathscr D_i^\star=-\mathscr D_i\) and
\(\mathscr D_i^2=\partial/\partial t\), we have
\begin{align*}
 \left(2f\frac{\partial}{\partial t}\right)^\star
 &=-2f\frac{\partial}{\partial t}
   -2\frac{\partial(f)}{\partial t},\\
 \bigl((-1)^{|f|}\mathscr D_i(f)\mathscr D_i\bigr)^\star
 &=-(-1)^{|f|}\mathscr D_i(f)\mathscr D_i
   +\frac{\partial(f)}{\partial t}
 \qquad(1\leq i\leq n).
\end{align*}
Thus \(\kappa(f)^\star=-\kappa(f)+(n-2)\frac{\partial(f)}{\partial t}\),
and hence
\[
 \kappa(f)^\star+(2-n-h)\frac{\partial(f)}{\partial t}
 =-\left(\kappa(f)+h\frac{\partial(f)}{\partial t}\right).
\]
For \(j\geq0\), \(a\in\C[\boldsymbol z]_j\),
\(b\in\C[\boldsymbol z]_{j+1}\), and \(1\leq i\leq n\), the definition
and symmetry of the Fischer pairing give
\[
 (z_i a,b)_F
 =\left(a,\frac{\partial(b)}{\partial z_i}\right)_F,
 \qquad
 \left(\frac{\partial(b)}{\partial z_i},a\right)_F
 =(b,z_i a)_F.
\]
Hence, for \(g,v\in\mathsf H_k\) and \(1\leq s<i\leq n\), we have
\begin{align*}
 &\left(
   z_s\frac{\partial(g)}{\partial z_i}
        -z_i\frac{\partial(g)}{\partial z_s},v
 \right)_F\\
 &\quad=
 \left(z_s\frac{\partial(g)}{\partial z_i},v\right)_F
 -\left(z_i\frac{\partial(g)}{\partial z_s},v\right)_F\\
 &\quad=
 \left(\frac{\partial(g)}{\partial z_i},
       \frac{\partial(v)}{\partial z_s}\right)_F
 -\left(\frac{\partial(g)}{\partial z_s},
        \frac{\partial(v)}{\partial z_i}\right)_F\\
 &\quad=
 \left(g,z_i\frac{\partial(v)}{\partial z_s}\right)_F
 -\left(g,z_s\frac{\partial(v)}{\partial z_i}\right)_F\\
 &\quad=
 -\left(
   g,z_s\frac{\partial(v)}{\partial z_i}
          -z_i\frac{\partial(v)}{\partial z_s}
 \right)_F.
\end{align*}

Now take \(X=\varphi\otimes g\) and \(u=p\otimes v\), with
\(\varphi\in P^\vee\) homogeneous, \(p\in P\), and
\(g,v\in\mathsf H_k\). Then \(|X|=|\varphi|\). Then we obtain
\begin{align*}
 &\langle\kappa(f)X,u\rangle\\
 &\quad=
   \bigl(\kappa(f)\varphi\bigr)(p)(g,v)_F
   +(2-n-h)
    \left(\frac{\partial(f)}{\partial t}\varphi\right)(p)(g,v)_F\\
 &\qquad
   +\sum_{1\leq s<i\leq n}
    \bigl(C_{s,i}(f)\varphi\bigr)(p)
    \left(z_s\frac{\partial(g)}{\partial z_i}
         -z_i\frac{\partial(g)}{\partial z_s},v\right)_F\\
 &\quad=
   (-1)^{|f||X|}\biggl(
    \varphi\!\left(\kappa(f)^\star p\right)(g,v)_F
    +(2-n-h)\varphi\!\left(\frac{\partial(f)}{\partial t}p\right)(g,v)_F\\
 &\qquad\qquad
    +\sum_{1\leq s<i\leq n}
     \varphi\!\left(C_{s,i}(f)^\star p\right)
     \left(z_s\frac{\partial(g)}{\partial z_i}
          -z_i\frac{\partial(g)}{\partial z_s},v\right)_F
   \biggr)\\
 &\quad=
   (-1)^{|f||X|}\biggl(
    \varphi\!\left(
      \left(\kappa(f)^\star
           +(2-n-h)\frac{\partial(f)}{\partial t}\right)p
    \right)(g,v)_F\\
 &\qquad\qquad
    +\sum_{1\leq s<i\leq n}
     \varphi\!\left(C_{s,i}(f)p\right)
     \left(z_s\frac{\partial(g)}{\partial z_i}
          -z_i\frac{\partial(g)}{\partial z_s},v\right)_F
   \biggr)\\
 &\quad=
   (-1)^{|f||X|}\biggl(
    \varphi\!\left(
      \left(-\kappa(f)+(n-2)\frac{\partial(f)}{\partial t}
                      +(2-n-h)\frac{\partial(f)}{\partial t}\right)p
    \right)(g,v)_F\\
 &\qquad\qquad
    +\sum_{1\leq s<i\leq n}
     \varphi\!\left(C_{s,i}(f)p\right)
     \left(z_s\frac{\partial(g)}{\partial z_i}
          -z_i\frac{\partial(g)}{\partial z_s},v\right)_F
   \biggr)\\
 &\quad=
   (-1)^{|f||X|}\biggl(
    -\varphi\!\left(
      \left(\kappa(f)+h\frac{\partial(f)}{\partial t}\right)p
    \right)(g,v)_F\\
 &\qquad\qquad
    +\sum_{1\leq s<i\leq n}
     \varphi\!\left(C_{s,i}(f)p\right)
     \left(g,z_i\frac{\partial(v)}{\partial z_s}
            -z_s\frac{\partial(v)}{\partial z_i}\right)_F
   \biggr)\\
 &\quad=
   -(-1)^{|f||X|}\biggl(
    \varphi\!\left(
      \left(\kappa(f)+h\frac{\partial(f)}{\partial t}\right)p
    \right)(g,v)_F\\
 &\qquad\qquad
    +\sum_{1\leq s<i\leq n}
     \varphi\!\left(C_{s,i}(f)p\right)
     \left(g,z_s\frac{\partial(v)}{\partial z_i}
            -z_i\frac{\partial(v)}{\partial z_s}\right)_F
   \biggr)\\
 &\quad=
   -(-1)^{|f||X|}
   \biggl\langle X,\,
    \left(\kappa(f)+h\frac{\partial(f)}{\partial t}\right)p\otimes v\\
 &\qquad\qquad
    +\sum_{1\leq s<i\leq n}
     C_{s,i}(f)p\otimes
     \left(z_s\frac{\partial(v)}{\partial z_i}
          -z_i\frac{\partial(v)}{\partial z_s}\right)
   \biggr\rangle\\
 &\quad=-(-1)^{|f||X|}
    \langle X,\kappa(f)(p\otimes v)\rangle\\
 &\quad=-(-1)^{|f||X|}\langle X,\kappa(f)u\rangle.
\end{align*}
By linearity, this identity holds for every homogeneous \(X\) and
every \(u\). The definition of the dual action therefore gives
\[
 \langle\kappa(f)X,\cdot\rangle
 =\kappa(f)\langle X,\cdot\rangle.
\]
Hence \cref{eq:negative-full-dual-isomorphism} is an even isomorphism of
\(\mathcal K(1,n)\)-modules.
\end{proof}

\cref{lem:negative-full-dual}
shows that, for any $K_{1,n}$-module $P$, we have
\[
 F(P^\vee,\mathsf H_k(k))
\cong
 F(P,\mathsf H_k(-k-n+2))^\vee,
 \qquad(k\geq0).
\]
In what follows, we use the differentials
\begin{align*}
 d_k^-&\colon F(P,\mathsf H_k(-k-n+2))
       \longrightarrow F(P,\mathsf H_{k-1}(-k-n+3))
       &&(k\geq1),\\
 d_k^+&\colon F(P^\vee,\mathsf H_k(k))
       \longrightarrow F(P^\vee,\mathsf H_{k+1}(k+1))
       &&(k\geq0).
\end{align*}
For subspaces \(M\subseteq P\otimes\mathsf H_k\) and
\(N\subseteq P^\vee\otimes\mathsf H_k\), set
\begin{align*}
 M^\perp
 &=\{X\in P^\vee\otimes\mathsf H_k
     \mid \langle X,u\rangle=0 \text{ for all }u\in M\},\\
 N^\perp
 &=\{u\in P\otimes\mathsf H_k
     \mid \langle X,u\rangle=0 \text{ for all }X\in N\}.
\end{align*}

\begin{lemma}\label{lem:negative-annihilators}
In \(F(P^\vee,\mathsf H_k(k))\), we have
\begin{align}
  \operatorname{im}d_{k-1}^+
    &=(\ker d_k^-)^\perp &&(k\geq1),\label{eq:negative-transpose-image}\\
  \ker d_k^+
    &=(\operatorname{im}d_{k+1}^-)^\perp
      &&(k\geq0).\label{eq:negative-transpose-kernel}
\end{align}
\end{lemma}

\begin{proof}
Fix \(k\geq1\). Let \(\varphi\in P^\vee\) be homogeneous, let
\(g\in\mathsf H_{k-1}\), \(p\in P\), and \(v\in\mathsf H_k\), and set
\[
 \Phi=\varphi\otimes g\in P^\vee\otimes\mathsf H_{k-1},
 \qquad
 u=p\otimes v\in P\otimes\mathsf H_k.
\]
For each \(1\leq i\leq n\), the action of \(\mathscr D_i\) on
\(P^\vee\) gives
\[
 (\mathscr D_i\varphi)(p)
 =-(-1)^{|\varphi|}\varphi(\mathscr D_i p).
\]
Since \(z_i g-\mathsf{pr}_k(z_i g)\in
\mathsfit q\C[\boldsymbol z]_{k-2}\) and \(\sigma_z(v)=0\), we also have
\[
 \bigl(\mathsf{pr}_k(z_i g),v\bigr)_F
 =(z_i g,v)_F
 =\left(g,\frac{\partial(v)}{\partial z_i}\right)_F
 \qquad(1\leq i\leq n).
\]
Using these identities, we obtain
\begin{align}
 \bigl\langle d_{k-1}^+(\Phi),u\bigr\rangle
 &=\sum_{i=1}^n(\mathscr D_i\varphi)(p)
   \bigl(\mathsf{pr}_k(z_i g),v\bigr)_F \notag\\
 &=-(-1)^{|\varphi|}\sum_{i=1}^n\varphi(\mathscr D_i p)
   \left(g,\frac{\partial(v)}{\partial z_i}\right)_F \notag\\
 &=-(-1)^{|\Phi|}\bigl\langle\Phi,d_k^-(u)\bigr\rangle.
 \label{eq:negative-differential-transpose}
\end{align}
By linearity, \cref{eq:negative-differential-transpose} holds for every
homogeneous \(\Phi\in P^\vee\otimes\mathsf H_{k-1}\) and every
\(u\in P\otimes\mathsf H_k\).

The ordinary transpose of \(d_k^-\) is the map
\[
 (d_k^-)^*\colon
 (P\otimes\mathsf H_{k-1})^*
 \longrightarrow (P\otimes\mathsf H_k)^*,\qquad
 \lambda\longmapsto\lambda\circ d_k^-.
\]
Under the identification in \cref{eq:negative-full-dual-isomorphism},
for \(\varphi\in P^\vee\), \(g\in\mathsf H_{k-1}\), \(p\in P\),
and \(v\in\mathsf H_k\), we have
\begin{align*}
 \bigl((d_k^-)^*(\varphi\otimes g)\bigr)(p\otimes v)
 &=\langle\varphi\otimes g,d_k^-(p\otimes v)\rangle\\
 &=\left\langle\varphi\otimes g,\,
   \sum_{i=1}^n\mathscr D_i p\otimes
   \frac{\partial(v)}{\partial z_i}\right\rangle\\
 &=\sum_{i=1}^n\varphi(\mathscr D_i p)
   \left(g,\frac{\partial(v)}{\partial z_i}\right)_F.
\end{align*}
Hence, for every homogeneous \(\Phi\in P^\vee\otimes\mathsf H_{k-1}\),
\cref{eq:negative-differential-transpose} gives
\[
 d_{k-1}^+(\Phi)=-(-1)^{|\Phi|}(d_k^-)^*(\Phi).
\]
This shows that, for every \(k\geq1\),
\begin{align*}
 \ker d_{k-1}^+
 &=\ker\bigl((d_k^-)^*\bigr)
 \subseteq P^\vee\otimes\mathsf H_{k-1},\\
 \operatorname{im}d_{k-1}^+
 &=\operatorname{im}\bigl((d_k^-)^*\bigr)
 \subseteq P^\vee\otimes\mathsf H_k.
\end{align*}

Let \(U,W\) be complex vector spaces and \(L\colon U\to W\) a linear
map. Its transpose \(L^*\colon W^*\to U^*\) satisfies
\[
 (L^*(\lambda))(u)=\lambda(L(u))
 \qquad(\lambda\in W^*,\ u\in U).
\]
By a standard result in linear algebra, we have
\begin{align*}
 \ker L^*
 &=\{\lambda\in W^*\mid
       \lambda(w)=0\text{ for every }w\in\operatorname{im}L\}
   =(\operatorname{im}L)^\perp,\\
 \operatorname{im}L^*
 &=\{\mu\in U^*\mid
       \mu(u)=0\text{ for every }u\in\ker L\}
   =(\ker L)^\perp.
\end{align*}

Applying the result to \(L=d_k^-\) and 
\(L=d_{k+1}^-\), we obtain the following equalities of subspaces of
\(P^\vee\otimes\mathsf H_k\):
\begin{align*}
 \operatorname{im}d_{k-1}^+
 &=\operatorname{im}(d_k^-)^*
  =(\ker d_k^-)^\perp
  &&(k\geq1),\\
 \ker d_k^+
 &=\ker(d_{k+1}^-)^*
  =(\operatorname{im}d_{k+1}^-)^\perp
  &&(k\geq0).
\end{align*}
\end{proof}

\begin{corollary}\label{cor:negative-complex-exactness}
For every \(K_{1,n}\)-module \(P\) and \(k\geq2\), we have
\begin{equation}\label{eq:negative-high-exactness}
  \ker d_k^-=\operatorname{im}d_{k+1}^-.
\end{equation}
\end{corollary}

\begin{proof}
By \cref{lem:negative-annihilators} and
\cref{prop:positive-complex-exactness} for \(P^\vee\), we have
\[
  (\ker d_k^-)^\perp=\operatorname{im}d_{k-1}^+
    =\ker d_k^+=(\operatorname{im}d_{k+1}^-)^\perp.
\]
It follows that
\(\ker d_k^-=\operatorname{im}d_{k+1}^-\).
\end{proof}

\begin{lemma}\label{lem:negative-kernel-action}
For every \(K_{1,n}\)-module \(P\), we have
\begin{align*}
  \mathcal K(1,n)\ker d_k^-&\subseteq\operatorname{im}d_{k+1}^-
        \quad(k\geq1),\\
  \mathcal K(1,n)F(P,\mathsf H_0(2-n))& \subseteq\operatorname{im}d_1^- .
\end{align*}
\end{lemma}

\begin{proof}
For \(k\geq2\), \cref{prop:contact-differentials,cor:negative-complex-exactness}
give
\[
 \mathcal K(1,n)\ker d_k^-
 \subseteq\ker d_k^-=\operatorname{im}d_{k+1}^-.
\]

It remains to consider the cases \(k=0\) and \(k=1\).
Let \(f\in A_{1,n}\) be homogeneous.
Recall that the first two positive differentials for the $K_{1,n}$-module $P^\vee$ are
\[
 P^\vee\otimes \mathsf H_0\cong P^\vee
 \xrightarrow{\ d_0^+\ } P^\vee\otimes\mathsf H_1
 \xrightarrow{\ d_1^+\ } P^\vee\otimes\mathsf H_2.
\]
For \(\varphi,\varphi_1,\ldots,\varphi_n\in P^\vee\), they are given by
\begin{align*}
 d_0^+(\varphi)
 &=\sum_{i=1}^n\mathscr D_i\varphi\otimes z_i,\\
 d_1^+\left(\sum_{i=1}^n\varphi_i\otimes z_i\right)
 &=\sum_{i,j=1}^n\mathscr D_j\varphi_i\otimes
   \left(z_jz_i-\frac{\delta_{i,j}}{n}\mathsfit q\right).
\end{align*}
For \(k=0\), let \(\varphi\in\ker d_0^+\subseteq P^\vee\). Since
\[
 0=d_0^+(\varphi)=\sum_{i=1}^n\mathscr D_i\varphi\otimes z_i,
\]
we have \(\mathscr D_i\varphi=0\) for \(1\leq i\leq n\) and
\((\partial/\partial t)\varphi=\mathscr D_1^2\varphi=0\).
Thus \(\kappa(f)\varphi=0\) on \(F(P^\vee,\mathsf H_0(0))\).

For \(k=1\), let \(\Phi=\sum_{i=1}^n\varphi_i\otimes z_i
\in\ker d_1^+\) be homogeneous, with \(\varphi_i\in P^\vee\).
Since \(d_1^+(\Phi)=0\) and \(\ker\mathsf{pr}_2=\C\mathsfit q\),
there exists \(b\in P^\vee\) such that
\[
 \sum_{i,j=1}^n\mathscr D_j\varphi_i\otimes z_jz_i
 =b\otimes\mathsfit q.
\]
Using \( \mathscr D_i\mathscr D_j+\mathscr D_j\mathscr D_i
 =2\delta_{i,j}\frac{\partial}{\partial t}\) for $1\leq i,j\leq n$,
we obtain
\[
 \mathscr D_j\varphi_i+\mathscr D_i\varphi_j=2\delta_{i,j}b,
 \qquad
 \mathscr D_j b=\mathscr D_j^2\varphi_j
               =\frac{\partial}{\partial t}\varphi_j
 \qquad(1\leq i,j\leq n).
\]
Set \(y=\sum_{i=1}^n\mathscr D_i(f)\varphi_i+2(-1)^{|f|}fb\in P^\vee\).
For \(1\leq j\leq n\), we have
\begin{align}
 \mathscr D_j y
 &=\sum_{i=1}^n\mathscr D_j(\mathscr D_i(f))\varphi_i
   -(-1)^{|f|}\sum_{i=1}^n\mathscr D_i(f)\mathscr D_j\varphi_i
   +2(-1)^{|f|}\mathscr D_j(f)b+2f\mathscr D_j b \notag\\
 &=\sum_{i=1}^n\mathscr D_j(\mathscr D_i(f))\varphi_i
   +(-1)^{|f|}\sum_{i=1}^n\mathscr D_i(f)\mathscr D_i\varphi_j
   +2f\frac{\partial}{\partial t}\varphi_j \notag\\
 &=\kappa(f)\varphi_j
   +\sum_{i=1}^n\mathscr D_j(\mathscr D_i(f))\varphi_i.
 \label{eq:negative-degree-one-action-coefficient}
\end{align}

Using \cref{eq:negative-degree-one-action-coefficient},
we obtain
\begin{align*}
 \kappa(f)\Phi
 &=\sum_{j=1}^n
   \left(\kappa(f)\varphi_j
         +\frac{\partial(f)}{\partial t}\varphi_j\right)\otimes z_j\\
 &\quad+\sum_{1\leq s<i\leq n}
   \mathscr D_s(\mathscr D_i(f))
   \bigl(\varphi_i\otimes z_s-\varphi_s\otimes z_i\bigr)\\
 &=\sum_{j=1}^n
   \left(
     \kappa(f)\varphi_j
     +\frac{\partial(f)}{\partial t}\varphi_j
     +\sum_{\substack{1\leq i\leq n\\ i\ne j}}
       \mathscr D_j(\mathscr D_i(f))\varphi_i
   \right)\otimes z_j\\
 &=\sum_{j=1}^n
   \left(
     \kappa(f)\varphi_j
     +\sum_{i=1}^n\mathscr D_j(\mathscr D_i(f))\varphi_i
   \right)\otimes z_j\\
 &=\sum_{j=1}^n\mathscr D_j y\otimes z_j
  =d_0^+(y)\in\operatorname{im}d_0^+.
\end{align*}

For \(k=0\), take \(u\in F(P,\mathsf H_0(2-n))\), and for \(k=1\),
take \(u\in\ker d_1^-\). Let \(\Phi\in\ker d_k^+\) be homogeneous.
For \(k=0\), we have \(\kappa(f)\Phi=0\). For \(k=1\),
\cref{eq:negative-transpose-image} gives
\[
 \kappa(f)\Phi\in\operatorname{im}d_0^+
 =(\ker d_1^-)^\perp.
\]
Thus, in both cases, \cref{lem:negative-full-dual} gives
\[
 \langle\Phi,\kappa(f)u\rangle
 =-(-1)^{|f||\Phi|}\langle\kappa(f)\Phi,u\rangle=0.
\]
By \cref{eq:negative-transpose-kernel}, we obtain
\[
 \kappa(f)u\in(\ker d_k^+)^\perp
 =\bigl((\operatorname{im}d_{k+1}^-)^\perp\bigr)^\perp
 =\operatorname{im}d_{k+1}^-.
\]
This proves the conclusions for \(k=0,1\).
\end{proof}

For a \(K_{1,n}\)-module \(P\), set
\[
  B^-_k(P)\coloneqq\operatorname{im}d_{k+1}^-
    \subseteq F(P,\mathsf H_k(-k-n+2))\qquad(k\geq0).
\]

\begin{lemma}\label{lem:negative-annihilator-containment}
Let \(P\) be a simple \(K_{1,n}\)-module.
For \(k\geq1\), every proper \(\mathcal K(1,n)\)-submodule
\(M\subsetneq F(P,\mathsf H_k(-k-n+2))\) satisfies
\begin{equation}\label{eq:negative-annihilator-containment}
  B^+_k(P^\vee)\subseteq M^\perp.
\end{equation}
\end{lemma}

\begin{proof}
Since \(M\) is proper, its annihilator in the full dual is nonzero.
By \cref{lem:negative-full-dual}, \(M^\perp\) is a
\(\mathcal K(1,n)\)-submodule of \(F(P^\vee,\mathsf H_k(k))\).
Applying \cref{lem:positive-universal-submodule} to \(P^\vee\) and
\(M^\perp\), we obtain a nonzero \(K_{1,n}\)-submodule
\(Q\subseteq P^\vee\) such that
\[
 d_{k-1}^+(Q\otimes\mathsf H_{k-1})\subseteq M^\perp.
\]

Let
\[
 Q^\perp=\{p\in P\mid \varphi(p)=0
                  \text{ for every }\varphi\in Q\}.
\]
For homogeneous \(a\in K_{1,n}\) and \(\varphi\in Q\), we have
\(a^\star\varphi\in Q\). Thus, for every \(p\in Q^\perp\),
\[
 \varphi(ap)=(-1)^{|a||\varphi|}(a^\star\varphi)(p)=0.
\]
Hence \(Q^\perp\) is a \(K_{1,n}\)-submodule of \(P\).
Since \(Q\ne0\), we have \(Q^\perp\subsetneq P\), and simplicity of
\(P\) gives \(Q^\perp=0\).

Fix \(u\in M\). Let \(e_1,\ldots,e_d\) and \(g_1,\ldots,g_d\) be bases
of \(\mathsf H_{k-1}\) such that
\[
 (g_j,e_i)_F=\delta_{j,i}\qquad(1\leq i,j\leq d).
\]
Write
\[
 d_k^-(u)=\sum_{i=1}^d p_i\otimes e_i,\qquad p_i\in P.
\]
For every homogeneous \(\varphi\in Q\) and \(1\leq j\leq d\),
we have \(d_{k-1}^+(\varphi\otimes g_j)\in M^\perp\).
Using \cref{eq:negative-tensor-pairing,eq:negative-differential-transpose},
we obtain
\begin{align*}
 \varphi(p_j)
 &=\sum_{i=1}^d\varphi(p_i)\delta_{j,i}\\
 &=\sum_{i=1}^d\varphi(p_i)(g_j,e_i)_F\\
 &=\left\langle\varphi\otimes g_j,\,
       \sum_{i=1}^d p_i\otimes e_i\right\rangle\\
 &=\big\langle\varphi\otimes g_j,d_k^-(u)\big\rangle\\
 &=-(-1)^{|\varphi|}
   \big\langle d_{k-1}^+(\varphi\otimes g_j),u\big\rangle\\
 &=0.
\end{align*}
By linearity, \(\varphi(p_j)=0\) for every
\(\varphi\in Q\). Thus \(p_j\in Q^\perp=0\) for every \(j\), so
\(d_k^-(u)=0\). Therefore \(M\subseteq\ker d_k^-\), and
\cref{eq:negative-transpose-image} gives
\[
 B_k^+(P^\vee)=\operatorname{im}d_{k-1}^+
 =(\ker d_k^-)^\perp\subseteq M^\perp.
\]
\end{proof}

\begin{proposition}\label{prop:negative-unique-simple-image}
\label{prop:negative-images-maximal-kernels}
Let \(P\) be a simple \(K_{1,n}\)-module. For every \(k\geq0\),
\(B_k^-(P)\) is the  unique simple 
\(\mathcal K(1,n)\)-submodule of \(F(P,\mathsf H_k(-k-n+2))\). In particular,
\(F(P,\mathsf H_k(-k-n+2))\) is indecomposable.
\end{proposition}

\begin{proof}
Let \(j\geq1\), and let \(N\) be an arbitrary proper \(\mathcal K(1,n)\)-submodule
of \(F(P,\mathsf H_j(-j-n+2))\). By
\cref{lem:negative-annihilator-containment,eq:negative-transpose-image},
\[
 (\ker d_j^-)^\perp=B_j^+(P^\vee)\subseteq N^\perp.
\]
It follows that \(N\subseteq\ker d_j^-\). Since \(\ker d_j^-\) is proper and contains every proper submodule,
it is the unique maximal proper submodule.

Fix \(k\geq0\). Taking \(j=k+1\), we see that the quotient
\(F(P,\mathsf H_{k+1}(-k-n+1))/\ker d_{k+1}^-\cong \Pi B_k^-(P)\) is simple.
Hence \(B_k^-(P)\) is simple for $k\geq 0$.

We show that every nonzero submodule of \(F(P,\mathsf H_k(-k-n+2))\)
contains \(B_k^-(P)\). 

Let \(u\in F(P,\mathsf H_k(-k-n+2))\) satisfy
\(xu=0\) for every \(x\in\mathcal K(1,n)\). 
Then we have
\begin{align*}
 0=\kappa(1)u
 &=2\left(\frac{\partial}{\partial t}\otimes1\right)u,\\
 0=\kappa(\xi_i)u
 &=\left(\left(\xi_i\frac{\partial}{\partial t}
       -\frac{\partial}{\partial\xi_i}\right)\otimes1\right)u\\
 &=(\xi_i\otimes1)
   \left(\frac{\partial}{\partial t}\otimes1\right)u
   -\left(\frac{\partial}{\partial\xi_i}\otimes1\right)u\\
 &=-\left(\frac{\partial}{\partial\xi_i}\otimes1\right)u
 \qquad(1\leq i\leq n).
\end{align*}
Hence
\[
 \left(\frac{\partial}{\partial t}\otimes1\right)u=0,
 \qquad
 \left(\frac{\partial}{\partial\xi_i}\otimes1\right)u=0
 \qquad(1\leq i\leq n).
\]
Applying \(\kappa(t)\), we obtain
\[
 0=\kappa(t)u
  =\left(\left(2t\frac{\partial}{\partial t}
       +\sum_{i=1}^n\xi_i\frac{\partial}{\partial\xi_i}\right)
       \otimes1\right)u+(-k-n+2)u
  =(-k-n+2)u.
\]
Since \(n\geq4\) and \(k\geq0\), it follows that \(u=0\).

Now let \(N\) be a nonzero proper \(\mathcal K(1,n)\)-submodule of
\(F(P,\mathsf H_k(-k-n+2))\). The above discussion
shows that \(\mathcal K(1,n)N\ne 0\). 

For \(k\geq1\), \cref{lem:negative-kernel-action}
gives
\[
 0\ne \mathcal K(1,n)N\subseteq\mathcal K(1,n)\ker d_k^-
 \subseteq\operatorname{im}d_{k+1}^-=B_k^-(P).
\]
For \(k=0\), the same lemma gives
\[
 0\ne \mathcal K(1,n)N\subseteq\mathcal K(1,n)F(P,\mathsf H_0(2-n))
 \subseteq\operatorname{im}d_1^-=B_0^-(P).
\]
Therefore, for $k\geq 0$, we have
\[
 0\ne\mathcal K(1,n)N\subseteq N\cap B_k^-(P).
\]
By simplicity of \(B_k^-(P)\), it follows that
\(N\cap B_k^-(P)=B_k^-(P)\). Thus every nonzero submodule contains
\(B_k^-(P)\).
Consequently, 
\(B_k^-(P)\) is the unique simple submodule, and 
\(F(P,\mathsf H_k(-k-n+2))\) is indecomposable.
\end{proof}

\section{Restriction of tensor modules to \texorpdfstring{\(\mathcal K'(1,4)\)}{K'(1,4)}}
\label{sec:derived-contact-n4}

By \cref{thm:contact-simplicity}, the derived algebra
\[
 \mathcal K'(1,4)=[\mathcal K(1,4),\mathcal K(1,4)]
\]
is a simple ideal of codimension one in \(\mathcal K(1,4)\).
Explicitly, we have
\begin{equation}\label{eq:derived-n4-basis}
 \mathcal K'(1,4)
 =\operatorname{span}_{\C}
  \bigl\{\kappa(t^m\xi_I)\bigm|
     m\in\Z,\ I\subseteq\llrr[1][4],\
     (m,I)\ne(-1,\llrr[1][4])\bigr\},
\end{equation}
and hence
\[
 \mathcal K(1,4)
 =\mathcal K'(1,4)\oplus\C\,\kappa(t^{-1}\xi_{\llrr[1][4]}).
\]

In this section, for a \(K_{1,4}\)-module \(P\) and a
\(\mathfrak{cso}(4)\)-module \(M\), we study the restriction of
the tensor module \(F(P,M)\) from \(\mathcal K(1,4)\) to
\(\mathcal K'(1,4)\).

Set
\[
 \mathcal K'_\tau=\tau\bigl(U(\mathcal K'(1,4))\bigr),\qquad
 \mathcal I'_\tau=
 \bigl\{x\in U(\mathfrak{cso}(4))\mid
                  K_{1,4}\otimes x\subseteq\mathcal K'_\tau\bigr\}.
\]

\begin{proposition}\label{prop:derived-n4-criterion}
\begin{enumerate}
\item[\textup{(1)}]
The space \(\mathcal I'_\tau\) is a two-sided ideal of
\(U(\mathfrak{cso}(4))\) containing \(\mathcal C\) and
\(\mathcal P_{1,2,3,4}\).

\item[\textup{(2)}]
Let \(P\) be a simple \(K_{1,4}\)-module and \(M\) a simple
\(\mathfrak{cso}(4)\)-module. If \(\mathcal I'_\tau M\ne0\), then
\(F(P,M)\) is simple as a \(\mathcal K'(1,4)\)-module. In particular,
this holds if \(\mathcal C M\ne0\) or \(\mathcal P_{1,2,3,4}M\ne0\).
\end{enumerate}
\end{proposition}

\begin{proof}
\textup{(1)}
By \cref{eq:derived-n4-basis}, \(\kappa(t)\) and \(\kappa(\xi_s\xi_i)\)
belong to \(\mathcal K'(1,4)\) for \(1\leq s<i\leq4\). The argument of
\cref{lem:coefficient-ideal} therefore shows that \(\mathcal I'_\tau\)
is stable under left and right multiplication by \(H\) and by each
\(R_{s,i}\). Since these elements generate \(U(\mathfrak{cso}(4))\),
\(\mathcal I'_\tau\) is a two-sided ideal.

Fix \(q\in\Z\). By the calculation in \cref{prop:casimir-conductor},
we have
\[
 Y_{q,m}
 =\tau\bigl(\kappa(t^{q-m}\xi_{\llrr[1][4]})\bigr)
  \tau\bigl(\kappa(t^m)\bigr)
  =-m^2t^{q-2}\xi_{\llrr[1][4]}\otimes\mathcal C+m z_1+ z_0,
\]
where $z_1,z_0\in K_{1,n}\otimes U(\mathfrak{cso}(4))$ are independent of $m$.
By \cref{eq:derived-n4-basis}, we have
\[
 -2t^{q-2}\xi_{\llrr[1][4]}\otimes\mathcal C
 =Y_{q,q+4}-2Y_{q,q+3}+Y_{q,q+2}\in\mathcal K'_\tau.
\]
For every \(m\in\Z\), we also have
\[
 Z^{\llrr[1][4]}_{q,m}
 =\tau\bigl(\kappa(t^{q-m})\bigr)\tau\bigl(\kappa(t^m)\bigr)
 \in\mathcal K'_\tau,
\]
and
\[
 t^{q-4}\xi_{\llrr[1][4]}\otimes\mathcal P_{1,2,3,4}
 =\frac{1}{48}\sum_{m=0}^{4}(-1)^m\binom{4}{m}
   Z^{\llrr[1][4]}_{q,m}\in\mathcal K'_\tau.
\]

Hence, for each \(x\in\{\mathcal C,\mathcal P_{1,2,3,4}\}\),
we have \(t^\ell\xi_{\llrr[1][4]}\otimes x\in\mathcal K'_\tau\)
for every \(\ell\in\Z\). 
The remainder of the argument in the proof of \cref{prop:casimir-conductor}
applies to \(\mathcal K'_\tau\) and gives
\(\mathcal C,\mathcal P_{1,2,3,4}\in\mathcal I'_\tau\).

\noindent\textup{(2)}
Since \(\kappa(t)\) and \(\kappa(\xi_s\xi_i)\) belong to
\(\mathcal K'(1,4)\), the proof of \cref{thm:abstract-simplicity-criterion}
applies with \(\mathcal K'_\tau\) and \(\mathcal I'_\tau\) in place of
\(\mathcal K_\tau\) and \(\mathcal I_\tau\), respectively.
The final assertion follows from \textup{(1)}.
\end{proof}

\begin{corollary}\label{cor:derived-n4-highest-weights}
Let \(P\) be a simple \(K_{1,4}\)-module and let
\((\lambda,h)\in\mathfrak h_{\mathfrak{so}}^*\times\C\).
Suppose that \(F(P,\mathsf L(\lambda,h))\) is not simple as a
\(\mathcal K'(1,4)\)-module. Then, for some \(x\in\C\), either
\[
 \lambda=x\varepsilon_1,\quad h\in\{x,-x-2\},
 \qquad\text{or}\qquad
 \lambda=-\varepsilon_1+x\varepsilon_2,\quad h\in\{x-1,-x-1\}.
\]
If, in addition, \(\mathsf L(\lambda,h)\) is finite-dimensional, then
\[
 \lambda=k\varepsilon_1,\qquad h\in\{k,-k-2\}
\]
for some \(k\in\Z_{\geq0}\).
\end{corollary}

\begin{proof}
By \cref{prop:derived-n4-criterion}, both \(\mathcal C\) and
\(\mathcal P_{1,2,3,4}\) annihilate \(\mathsf L(\lambda,h)\), so the
assertions follow as in the proofs of
\cref{thm:highest-weight-parameter-criterion,cor:finite-coefficient-exceptions}
with \(n=4\).
\end{proof}

\begin{lemma}\label{lem:derived-n4-positive-universal}
Let \(P\) be a \(K_{1,4}\)-module and \(k\geq1\). For every nonzero
\(\mathcal K'(1,4)\)-submodule \(N\) of \(F(P,\mathsf H_k(k))\), there
exists a nonzero \(K_{1,4}\)-submodule \(P'\subseteq P\) such that
\(B_k^+(P')=d_{k-1}^+(P'\otimes\mathsf H_{k-1})\subseteq N\).
\end{lemma}

\begin{proof}
In the proof of \cref{lem:positive-universal-submodule}, it suffices
to use the following elements
\[
 \kappa(1),\quad \kappa(\xi_i),\quad \kappa(\xi_s\xi_i),\quad
 \kappa(t\xi_i),\quad \kappa(t^{-1}),\quad
 \kappa(t^{r+1}\xi_{\llrr[1][4]})\quad(r\geq0).
\]
By \cref{eq:derived-n4-basis}, all these elements belong to
\(\mathcal K'(1,4)\). For \(n=4\), the coefficients in
\cref{eq:positive-direct-odd-extraction,eq:positive-negative-power-recursion}
are \(2k\) and \(k+1\), respectively, both nonzero for \(k\geq1\).
Thus the same proof gives a nonzero \(K_{1,4}\)-submodule
\(P'\subseteq P\) such that \(B_k^+(P')\subseteq N\).
\end{proof}

\begin{proposition}\label{prop:derived-n4-positive}
Let \(P\) be a simple \(K_{1,4}\)-module. For \(k\geq1\), every nonzero
\(\mathcal K'(1,4)\)-submodule of \(F(P,\mathsf H_k(k))\) contains
\(B_k^+(P)\). Hence \(B_k^+(P)\) is its unique simple submodule and
\(F(P,\mathsf H_k(k))\) is indecomposable. For \(k\geq0\), the quotient
\[
 F(P,\mathsf H_k(k))/\ker d_k^+\cong\Pi B_{k+1}^+(P)
\]
is simple as a \(\mathcal K'(1,4)\)-module.
\end{proposition}

\begin{proof}
The proofs of \cref{prop:unique-simple-positive-image,cor:positive-simple-quotient}
apply with \cref{lem:derived-n4-positive-universal} in place of
\cref{lem:positive-universal-submodule}.
\end{proof}

\begin{proposition}\label{prop:derived-n4-positive-degree-zero}
Let \(P\) be a simple \(K_{1,4}\)-module. Under the identification
\(F(P,\mathsf H_0(0))=P\), we have
\[
 \ker d_0^+
 =\left\{p\in P\ \middle|\
   \frac{\partial}{\partial t}\,p=0,\quad
   \frac{\partial}{\partial\xi_i}\,p=0
   \quad(1\leq i\leq4)\right\}.
\]
Up to parity change of \(P\), the following statements hold.
\begin{enumerate}
\item[\textup{(1)}]
If \(P\ncong A_{1,4}\), we have \(\ker d_0^+=0\) and
\(F(P,\mathsf H_0(0))=P\) is simple as a \(\mathcal K'(1,4)\)-module.

\item[\textup{(2)}]
If \(P=A_{1,4}\), then \(\ker d_0^+=\C\) is the unique nonzero proper
\(\mathcal K'(1,4)\)-submodule of \(F(P,\mathsf H_0(0))=P\), and
\(A_{1,4}/\C\cong\Pi B_1^+(A_{1,4})\).
\end{enumerate}
In both cases, \(F(P,\mathsf H_0(0))=P\) is indecomposable as a \(\mathcal K'(1,4)\)-module.
\end{proposition}

\begin{proof}
The description of \(\ker d_0^+\) follows from
\cref{prop:positive-degree-zero}. By \cref{prop:derived-n4-positive},
\(P/\ker d_0^+\cong\Pi B_1^+(P)\) is simple over \(\mathcal K'(1,4)\).
Since \(\ker d_0^+=0\) in case \textup{(1)}, this proves \textup{(1)}.
In case \textup{(2)}, \(\ker d_0^+=\C\). The proof of uniqueness in
\cref{prop:positive-degree-zero} applies since
\(\kappa(1)=2\partial/\partial t\) belongs to \(\mathcal K'(1,4)\).
Indecomposability follows in both cases.
\end{proof}

\begin{proposition}\label{prop:derived-n4-negative}
Let \(P\) be a simple \(K_{1,4}\)-module. For every \(k\geq0\),
\(B_k^-(P)\) is the unique simple \(\mathcal K'(1,4)\)-submodule of
\(F(P,\mathsf H_k(-k-2))\). In particular,
\(F(P,\mathsf H_k(-k-2))\) is indecomposable.
\end{proposition}

\begin{proof}
Applying \cref{lem:derived-n4-positive-universal} to \(P^\vee\) and
\(M^\perp\) in the proof of \cref{lem:negative-annihilator-containment},
we obtain \(M\subseteq\ker d_j^-\) for every \(j\geq1\) and every
proper \(\mathcal K'(1,4)\)-submodule \(M\) of
\(F(P,\mathsf H_j(-j-2))\).

The conclusions in \cref{lem:negative-kernel-action} remain valid upon
restriction to \(\mathcal K'(1,4)\). 
For \(n=4\), the proof of \cref{prop:negative-unique-simple-image}
uses elements \(\kappa(1)\), \(\kappa(t)\), and \(\kappa(\xi_i)\)
for \(1\leq i\leq4\).
By \cref{eq:derived-n4-basis}, all these elements belong to
\(\mathcal K'(1,4)\).
The remainder of the proof of \cref{prop:negative-unique-simple-image}
therefore applies with \(n=4\).
\end{proof}

\section{Cuspidal modules}
\label{sec:cuspidal-modules}

We consider \(\mathcal K(1,n)\) for \(n>4\) and
\(\mathcal K'(1,4)\) for \(n=4\), both with the Neveu--Schwarz
grading. Put \(\ell_j=\frac12\kappa(t^{j+1})\) for
\(j\in\Z\). The grading element is
\[
 \ell_0=\frac12\kappa(t)
 =t\frac{\partial}{\partial t}
  +\frac12\sum_{i=1}^n\xi_i\frac{\partial}{\partial\xi_i}.
\]
For \(m\in\Z\) and \(I\subseteq\llrr\), we have
\[
 [\ell_0,\kappa(t^m\xi_I)]
 =\left(m+\frac{|I|}{2}-1\right)\kappa(t^m\xi_I).
\]
Thus
\[
 \mathcal K(1,n)=\bigoplus_{s\in\frac12\Z}\mathcal K(1,n)_s,
\]
where, for \(s\in\frac12\Z\),
\begin{align*}
 \mathcal K(1,n)_s
 &=\{X\in\mathcal K(1,n)\mid[\ell_0,X]=sX\}\\
 &=\operatorname{span}_{\C}
   \left\{\kappa(t^m\xi_I)\ \middle|\
     m\in\Z,\ I\subseteq\llrr,\ m+\frac{|I|}{2}-1=s\right\}.
\end{align*}
Moreover, the even part and the odd part of $\mathcal K(1,n)$ are given by
\[
 \mathcal K(1,n)_{\bar0}
   =\bigoplus_{j\in\Z}\mathcal K(1,n)_j,
 \qquad
 \mathcal K(1,n)_{\bar1}
   =\bigoplus_{j\in\Z}\mathcal K(1,n)_{j+\frac12}.
\]
The derived algebra $\mathcal K'(1,4)$ inherits the grading from $\mathcal K(1,4)$. Thus we have
\[
 \mathcal K'(1,4)
 =\bigoplus_{s\in\frac12\Z}\mathcal K'(1,4)_s,\qquad
 \mathcal K'(1,4)_s
 =\mathcal K'(1,4)\cap\mathcal K(1,4)_s.
\]
Moreover, by
\cref{eq:derived-n4-basis}, we have
\[
 \mathcal K'(1,4)_s=\mathcal K(1,4)_s\quad(s\ne0),\qquad
 \mathcal K(1,4)_0
 =\mathcal K'(1,4)_0
  \oplus\C\,\kappa(t^{-1}\xi_{\llrr[1][4]}).
\]

\begin{definition}\label{def:cuspidal-module}
Let \(V\) be a simple \(\mathcal K(1,n)\)-module for \(n>4\), or a
simple \(\mathcal K'(1,4)\)-module for \(n=4\). For \(\beta\in\C\),
put
\[
 V_\beta=\{v\in V\mid \ell_0v=\beta v\}.
\]
Following \cite{MartinezMathieuZelmanov}, we call \(V\)
cuspidal if there exists \(\gamma\in\C\) such that
\[
 V=\bigoplus_{j\in\frac12\Z}V_{\gamma+j},
 \qquad
 \dim_{\C}V_{\gamma+j}<\infty
 \quad\left(j\in\tfrac12\Z\right),
\]
and the set
\[
 \bigl\{j\in\tfrac12\Z\mid V_{\gamma+j}\ne0\bigr\}
\]
is unbounded both above and below.
\end{definition}

We state the classification results of Mart\'inez, Mathieu and Zelmanov
in \cite{MartinezMathieuZelmanov}.

Recall that \(\mathsf r=\lfloor n/2\rfloor\). 
Via the correspondence
\(\mathsf h_a\longleftrightarrow
  -\mathrm i\kappa(\xi_{2a-1}\xi_{2a})\)
for \(1\leq a\leq\mathsf r\), we identify
\(\mathfrak h_{\mathfrak{so}}\) with the subspace
\(\operatorname{span}_{\C}
  \{-\mathrm i\kappa(\xi_{2a-1}\xi_{2a})\mid
    1\leq a\leq\mathsf r\}\subseteq \mathcal K(1,n)\).

Let \(V\) be a \(\mathcal K(1,n)\)-module. For
\(\lambda=\sum_{a=1}^{\mathsf r}\lambda_a\varepsilon_a
\in\mathfrak h_{\mathfrak{so}}^*\), with \(\lambda_a\in\C\)
for \(1\leq a\leq\mathsf r\), write
\[
 V^\lambda
 =\left\{v\in V\ \middle|\
   -\mathrm i\kappa(\xi_{2a-1}\xi_{2a})v=\lambda_a v
   \quad(1\leq a\leq\mathsf r)\right\}.
\]
In particular, we have
\[
 \mathcal K(1,n)^\lambda
 =\left\{X\in\mathcal K(1,n)\ \middle|\
   [-\mathrm i\kappa(\xi_{2a-1}\xi_{2a}),X]=\lambda_a X
   \quad(1\leq a\leq\mathsf r)\right\}.
\]

Define
\begin{align*}
 \Delta_{\mathrm{cont}}
 &=\left\{\beta\in\mathfrak h_{\mathfrak{so}}^*\setminus\{0\}
     \ \middle|\
     \beta(\mathsf h_a)\in\{-1,0,1\}\text{ for }1\leq a\leq\mathsf r
   \right\},\\
 \Delta_{\mathrm{cont}}^\pm
 &=\left\{\beta\in\Delta_{\mathrm{cont}}
     \ \middle|\
     \pm\sum_{a=1}^{\mathsf r}2^{\mathsf r-a}\beta(\mathsf h_a)>0
   \right\}.
\end{align*}
The triangular decomposition of $\mathcal K(1,n)$ is
\[
 \mathcal K(1,n)
 =\mathcal K(1,n)^-\oplus\mathcal K(1,n)^0\oplus\mathcal K(1,n)^+,
 \qquad
 \mathcal K(1,n)^\pm
 =\bigoplus_{\beta\in\Delta_{\mathrm{cont}}^\pm}
      \mathcal K(1,n)^\beta,
\]
where
\[
 \mathcal K(1,n)^0
 =\left\{X\in\mathcal K(1,n)\ \middle|\
   [\kappa(\xi_{2a-1}\xi_{2a}),X]=0
   \quad(1\leq a\leq\mathsf r)\right\}.
\]
Explicitly,
\[
 \mathcal K(1,n)^0
 =\operatorname{span}_{\C}
  \left\{
   \kappa(t^m\xi_I)
   \ \middle|\
   \begin{gathered}
    m\in\Z,\quad I\subseteq\llrr,\\
    |I\cap\{2a-1,2a\}|\in\{0,2\}
    \quad(1\leq a\leq\mathsf r)
   \end{gathered}
  \right\}.
\]
Note that $\ell_j\in \mathcal K(1,n)^0$ for all $j\in \Z$.
The triangular decomposition of $\mathcal K^\prime (1,4)$ is
\[
 \mathcal K'(1,4)
 =\mathcal K'(1,4)^-\oplus\mathcal K'(1,4)^0\oplus\mathcal K'(1,4)^+,
\]
where $\mathcal K'(1,4)^\sigma
 =\mathcal K'(1,4)\cap\mathcal K(1,4)^\sigma
 $, $(\sigma\in\{-,0,+\})$.
Explicitly, \cref{eq:derived-n4-basis} gives
\[
 \begin{aligned}
  \mathcal K'(1,4)^0
  &=
  \bigoplus_{m\in\Z}
  \left(
   \C\ell_m
   \oplus\C\kappa(t^m\xi_1\xi_2)
   \oplus\C\kappa(t^m\xi_3\xi_4)
  \right)\\
  &\quad\oplus
  \bigoplus_{m\in\Z\setminus\{-1\}}
   \C\kappa(t^m\xi_{\llrr[1][4]}).
 \end{aligned}
\]

Let \(\lambda=\sum_{a=1}^{\mathsf r}\lambda_a\varepsilon_a
\in\mathfrak h_{\mathfrak{so}}^*\setminus\{0\}\) and
\(\delta,u\in\C\). 
Following
\cite[Sections~4.3, 4.4 and~8.2]{MartinezMathieuZelmanov},
we define the simple module \(\operatorname{Tens}(\lambda,\delta,u)\)
for the algebra
\(\mathcal K(1,n)^0\) if \(n>4\), and
\(\mathcal K'(1,4)^0\) if \(n=4\), as follows.

As a superspace,
\[
 \operatorname{Tens}(\lambda,\delta,u)=
 \begin{cases}
  \C[t,t^{-1}],
    & n=2\mathsf r,\\[2pt]
  \C[t,t^{-1}]\oplus\C[t,t^{-1}]\theta,
    & n=2\mathsf r+1,
 \end{cases}
\]
where \(\C[t,t^{-1}]\) is even and \(\C[t,t^{-1}]\theta\) is odd.

For \(n\geq 4\), the even elements of \(\mathcal K(1,n)^0\)
act on \(\C[t,t^{-1}]\) by
\begin{align}
 \ell_j\cdot t^m
   &=(m+u+j\delta)t^{m+j}
   &&(j,m\in\Z), \notag\\
 -\mathrm i\kappa(t^j\xi_{2a-1}\xi_{2a})\cdot t^m
   &=\lambda_a t^{m+j}
   &&(j,m\in\Z,\ 1\leq a\leq\mathsf r).
 \notag
\end{align}
When \(n=2\mathsf r+1\), we have
\begin{align*}
 \ell_j\cdot t^m\theta
   &=\left(m+u+\tfrac12+j\bigl(\delta+\tfrac12\bigr)\right)
     t^{m+j}\theta
   &&(j,m\in\Z),\\
 -\mathrm i\kappa(t^j\xi_{2a-1}\xi_{2a})\cdot t^m\theta
   &=\lambda_a t^{m+j}\theta
   &&(j,m\in\Z,\ 1\leq a\leq\mathsf r),\\
 \kappa(t^j\xi_n)\cdot t^m
   &=\bigl(m+u+(2j-1)\delta\bigr)t^{m+j-1}\theta
   &&(j,m\in\Z),\\
 \kappa(t^j\xi_n)\cdot t^m\theta
   &=-t^{m+j}
   &&(j,m\in\Z),\\
 -\mathrm i\kappa(t^j\xi_{2a-1}\xi_{2a}\xi_n)\cdot t^m
   &=\lambda_a t^{m+j}\theta
   &&(j,m\in\Z,\ 1\leq a\leq\mathsf r),\\
 -\mathrm i\kappa(t^j\xi_{2a-1}\xi_{2a}\xi_n)\cdot t^m\theta
   &=0
   &&(j,m\in\Z,\ 1\leq a\leq\mathsf r).
\end{align*}
Whether \(n\) is odd or even,
every \(\kappa(t^j\xi_I)\in\mathcal K(1,n)^0\) with \(|I|\geq4\)
acts trivially on \(\operatorname{Tens}(\lambda,\delta,u)\).

For \(n>4\), let \(\mathcal K(1,n)^+\) act trivially on
\(\operatorname{Tens}(\lambda,\delta,u)\).
For \(n=4\), let \(\mathcal K'(1,4)^+\) act trivially on the same module.
Consider the induced module
\[
 M_{\mathrm{NS}}(\lambda,\delta,u)=
 \begin{cases}
  U(\mathcal K(1,n))
  \bigotimes_{U(\mathcal K(1,n)^0\oplus\mathcal K(1,n)^+)}\operatorname{Tens}(\lambda,\delta,u),
    & n>4,\\[4pt]
  U(\mathcal K'(1,4))
  \bigotimes_{U(\mathcal K'(1,4)^0\oplus\mathcal K'(1,4)^+)}\operatorname{Tens}(\lambda,\delta,u),
    & n=4.
 \end{cases}
\]
By \cite[Section~8]{MartinezMathieuZelmanov},
\(M_{\mathrm{NS}}(\lambda,\delta,u)\) has a unique maximal proper
submodule. We denote the corresponding simple quotient by
\(V_{\mathrm{NS}}(\lambda,\delta,u)\). Moreover, \(V_{\mathrm{NS}}(\lambda,\delta,u)\cong V_{\mathrm{NS}}(\lambda,\delta,u+k)\) for all $k\in\Z$.

For convenience, for $n\geq 4$,
let 
\[
\mathcal{K} \left( n \right)= \begin{cases}
	\mathcal{K} \left( 1,n \right) & \mathrm{if}\,\, n>4,\\
	\mathcal{K} ^{\prime}\left( 1,4 \right)  & \mathrm{if}\,\,n=4. \\
\end{cases}
\]

\begin{theorem}[Mart\'inez--Mathieu--Zelmanov]
\label{thm:mmz-cuspidal-classification}
Up to parity change, the simple cuspidal $\mathcal{K} \left( n \right)$-modules are
precisely the modules \(V_{\mathrm{NS}}(\lambda,\delta,u)\), where
\(\delta\in\C\), \(u\in\C/\Z\), and
\(\lambda=\sum_{a=1}^{\mathsf r}\lambda_a\varepsilon_a
\in P_{\mathfrak{so}}^+\) satisfies
\begin{equation}\label{eq:cuspidal-admissible-weights}
 \begin{cases}
  \lambda_{\mathsf r-1}+\lambda_{\mathsf r}\geq2,
       & n=2\mathsf r,\\
  \lambda_{\mathsf r}\geq1,
       & n=2\mathsf r+1.
 \end{cases}
\end{equation}
\end{theorem}

Throughout this subsection, we consider \(\mathcal K(n)\)-modules.
When \(n=4\), all tensor modules are restricted to
\(\mathcal K(4)=\mathcal K'(1,4)\).

Let \(\mu\in P_{\mathfrak{so}}^+\) and \(\alpha,h\in\C\). The action of \(\ell_0\) on
\(F(t^\alpha A_{1,n},\mathsf L(\mu,h))\) is given by 
\[
 \ell_0\cdot(t^{\alpha+m}\xi_I\otimes v)
 =\left(\alpha+m+\frac{|I|+h}{2}\right)t^{\alpha+m}\xi_I\otimes v
 \qquad(v\in\mathsf L(\mu,h),\,m\in\Z,\ I\subseteq\llrr).
\]
Thus every nonzero \(\ell_0\)-weight space of
\(F(t^\alpha A_{1,n},\mathsf L(\mu,h))\) has dimension
\(2^{n-1}\dim\mathsf L(\mu,h)\).

\begin{proposition}\label{prop:cuspidal-highest-component}
For \(\alpha,h\in\C\) and \(\mu\in P_{\mathfrak{so}}^+\), put
\begin{equation}\label{eq:cuspidal-parameters}
 \lambda=\mu+\sum_{a=1}^{\mathsf r}\varepsilon_a,\qquad
 \delta=\frac{h+\mathsf r}{2},\qquad
 u\equiv\alpha+\delta\pmod{\Z}.
\end{equation}
Then $\mathcal K(n)^+\cdot F(t^\alpha A_{1,n},\mathsf L(\mu,h))^\lambda=0$, and
\[
 \Pi^{\mathsf r}\bigl(F(t^\alpha A_{1,n},\mathsf L(\mu,h))^\lambda\bigr)
 \cong \operatorname{Tens}(\lambda,\delta,u)
\]
as \(\mathcal K(n)^0\)-modules.
\end{proposition}

\begin{proof}
Let \(v_{\mu,h}\) be a nonzero highest-weight vector of
\(\mathsf L(\mu,h)\). Put
\[
 \zeta_a=\xi_{2a-1}-\mathrm i\xi_{2a}
 \quad(1\leq a\leq\mathsf r),\qquad
 \Omega=\zeta_1\cdots\zeta_{\mathsf r},\qquad
 w_m=t^{\alpha+m}\Omega\otimes v_{\mu,h}
 \quad(m\in\Z).
\]
Since
\begin{align*}
 -\mathrm i\kappa(\xi_{2a-1}\xi_{2a})\cdot \zeta_b
   &=\delta_{a,b}\zeta_b
   &&(1\leq a,b\leq\mathsf r),\\
 -\mathrm i\kappa(\xi_{2a-1}\xi_{2a})\cdot
       (\xi_{2b-1}+\mathrm i\xi_{2b})
   &=-\delta_{a,b}(\xi_{2b-1}+\mathrm i\xi_{2b})
   &&(1\leq a,b\leq\mathsf r),\\
 -\mathrm i\kappa(\xi_{2a-1}\xi_{2a})\cdot \xi_n
   &=0
   &&(1\leq a\leq\mathsf r,\ n=2\mathsf r+1),
\end{align*}
we know that
\[
 \Lambda(n)^{\sum_{a=1}^{\mathsf r}\varepsilon_a}
 =
 \begin{cases}
  \C\Omega, & n=2\mathsf r,\\
  \C\Omega\oplus\C\xi_n\Omega, & n=2\mathsf r+1.
 \end{cases}
\]
Furthermore, we have
\begin{equation}\label{eq:cuspidal-highest-space}
 F(t^\alpha A_{1,n},\mathsf L(\mu,h))^\lambda
 =
 \begin{cases}
  \displaystyle\bigoplus_{m\in\Z}\C w_m,
      & n=2\mathsf r,\\[3pt]
  \displaystyle\bigoplus_{m\in\Z}(\C w_m\oplus\C w'_m),
      & n=2\mathsf r+1,
 \end{cases}
\end{equation}
where \(w'_m=t^{\alpha+m}\xi_n\Omega\otimes v_{\mu,h}\) for odd \(n\).

Let \(\beta=\sum_{a=1}^{\mathsf r}\beta_a\varepsilon_a
\in\Delta_{\mathrm{cont}}^+\).
For \(X\in\mathcal K(n)^\beta\) and
\(v\in F(t^\alpha A_{1,n},\mathsf L(\mu,h))^\lambda\), we have
\begin{align*}
 -\mathrm i\kappa(\xi_{2a-1}\xi_{2a})(Xv)
 &=\bigl[-\mathrm i\kappa(\xi_{2a-1}\xi_{2a}),X\bigr]v
   +X\bigl(-\mathrm i\kappa(\xi_{2a-1}\xi_{2a})v\bigr)\\
 &=\beta_a Xv+X(\lambda_a v)\\
 &=(\beta_a+\lambda_a)Xv
 \qquad(1\leq a\leq\mathsf r).
\end{align*}
Thus \(Xv\in F(t^\alpha A_{1,n},\mathsf L(\mu,h))^{\lambda+\beta}\).
If this weight space were nonzero, there would exist weights
\(\nu=\sum_{a=1}^{\mathsf r}\nu_a\varepsilon_a\) of \(\Lambda(n)\)
and \(\gamma\) of \(\mathsf L(\mu,h)\) such that
\(\nu+\gamma=\lambda+\beta\). 
Note that \(\nu_a\in\{-1,0,1\}\) for all $1\leq a\leq \mathsf r$. 
Since
\(\lambda=\mu+\sum_{a=1}^{\mathsf r}\varepsilon_a\), we have
\[
 0<\sum_{a=1}^{\mathsf r}2^{\mathsf r-a}\beta_a
  =\sum_{a=1}^{\mathsf r}2^{\mathsf r-a}(\nu_a-1)
   +(\gamma-\mu)\left(
       \sum_{a=1}^{\mathsf r}2^{\mathsf r-a}\mathsf h_a
     \right)
  \leq0,
\]
a contradiction. Hence
\[
 \mathcal K(n)^\beta\cdot F(t^\alpha A_{1,n},\mathsf L(\mu,h))^\lambda
 \subseteq F(t^\alpha A_{1,n},\mathsf L(\mu,h))^{\lambda+\beta}=0
 \qquad(\beta\in\Delta_{\mathrm{cont}}^+).
\]
Consequently,
\[
 \mathcal K(n)^+\cdot F(t^\alpha A_{1,n},\mathsf L(\mu,h))^\lambda=0.
\]

Let \(u=\alpha+\delta\).
We compute the action of \(\mathcal K(n)^0\) on $F(t^\alpha A_{1,n},\mathsf L(\mu,h))^\lambda$.
Since \(\Omega=\zeta_1\cdots\zeta_{\mathsf r}\), we have
\begin{align*}
 \sum_{i=1}^n\xi_i\frac{\partial(\Omega)}{\partial\xi_i}
   &=\mathsf r\,\Omega,\\
 \sum_{i=1}^n\xi_i\frac{\partial(\xi_n\Omega)}{\partial\xi_i}
   &=(\mathsf r+1)\xi_n\Omega
   \qquad(n=2\mathsf r+1).
\end{align*}
For \(g=\Omega\) and, when \(n\) is odd, also for \(g=\xi_n\Omega\),
we have
\[
 -\mathrm i\kappa(\xi_{2a-1}\xi_{2a})(g)=g
 \qquad(1\leq a\leq\mathsf r).
\]
Thus we have
\begin{align*}
 \ell_j\cdot(t^{\alpha+m}g\otimes v_{\mu,h})
 &=\left(t^{j+1}\frac{\partial(t^{\alpha+m})}{\partial t}\right)
      g\otimes v_{\mu,h}\\
 &\quad+\frac{j+1}{2}\,t^{\alpha+m+j}
      \left(\sum_{i=1}^n\xi_i\frac{\partial(g)}{\partial\xi_i}
            +hg\right)\otimes v_{\mu,h}
      \qquad(j,m\in\Z).
\end{align*}
Similarly,
\begin{align*}
 &-\mathrm i\kappa(t^j\xi_{2a-1}\xi_{2a})
     \cdot(t^{\alpha+m}g\otimes v_{\mu,h})\\
 &\quad=t^{\alpha+m+j}
     \bigl(-\mathrm i\kappa(\xi_{2a-1}\xi_{2a})(g)
         \otimes v_{\mu,h}+g\otimes\mathsf h_a v_{\mu,h}\bigr)\\
 &\quad=(1+\mu_a)t^{\alpha+m+j}g\otimes v_{\mu,h}
       \qquad(j,m\in\Z,\ 1\leq a\leq\mathsf r).
\end{align*}
Taking \(g=\Omega\) and using \(2\delta=h+\mathsf r\) and
\(\lambda_a=\mu_a+1\), we obtain
\begin{align}
 \ell_j\cdot w_m
   &=\left(\alpha+m+\frac{j+1}{2}(\mathsf r+h)\right)w_{m+j}
   \notag\\
   &=(m+u+j\delta)w_{m+j}
   &&(j,m\in\Z),\notag\\
 -\mathrm i\kappa(t^j\xi_{2a-1}\xi_{2a})\cdot w_m
   &=\lambda_a w_{m+j}
   &&(j,m\in\Z,\ 1\leq a\leq\mathsf r).
 \label{eq:cuspidal-highest-action}
\end{align}
For odd \(n\), taking \(g=\xi_n\Omega\) gives
\begin{align*}
 \ell_j\cdot w'_m
   &=\left(\alpha+m+\frac{j+1}{2}(\mathsf r+1+h)\right)w'_{m+j}\\
   &=\left(m+u+\tfrac12+j\bigl(\delta+\tfrac12\bigr)\right)w'_{m+j}
   &&(j,m\in\Z),\\
 -\mathrm i\kappa(t^j\xi_{2a-1}\xi_{2a})\cdot w'_m
   &=\lambda_a w'_{m+j}
   &&(j,m\in\Z,\ 1\leq a\leq\mathsf r).
\end{align*}

For \(\kappa(t^j\xi_I)\in\mathcal K(n)^0\) with \(\lvert I\rvert\geq4\), we deduce from \cref{eq:cuspidal-highest-space}
that $\kappa(t^j\xi_I)\cdot F(t^\alpha A_{1,n},\mathsf L(\mu,h))^\lambda=0$.

If \(n=2\mathsf r+1\), we have
\begin{align*}
 \kappa(t^j\xi_n)\cdot w'_m
   &=-t^{\alpha+m+j}\frac{\partial(\xi_n\Omega)}{\partial\xi_n}
       \otimes v_{\mu,h}
    =-w_{m+j}
   &&(j,m\in\Z),\\
 -\mathrm i\kappa(t^j\xi_{2a-1}\xi_{2a}\xi_n)\cdot w'_m
   &=0
   &&(j,m\in\Z,\ 1\leq a\leq\mathsf r).
\end{align*}
Thus we obtain
\begin{align*}
 \kappa(t^j\xi_n)\cdot w_m
   &=-\tfrac12[\kappa(t^j\xi_n),\kappa(t^j\xi_n)]\cdot w'_{m-j}\\
   &=\ell_{2j-1}\cdot w'_{m-j}\\
   &=\bigl(m+u+(2j-1)\delta\bigr)w'_{m+j-1}
   &&(j,m\in\Z),\\
 -\mathrm i\kappa(t^j\xi_{2a-1}\xi_{2a}\xi_n)\cdot w_m
   &=-\bigl[\kappa(\xi_n),
       -\mathrm i\kappa(t^j\xi_{2a-1}\xi_{2a}\xi_n)\bigr]\cdot w'_m\\
   &=-\mathrm i\kappa(t^j\xi_{2a-1}\xi_{2a})\cdot w'_m\\
   &=\lambda_a w'_{m+j}
   &&(j,m\in\Z,\ 1\leq a\leq\mathsf r).
\end{align*}

Comparing with the $\mathcal{ K}(n)^0$-action on
\(\operatorname{Tens}(\lambda,\delta,u)\), we obtain the
\(\mathcal K(n)^0\)-module isomorphism
\[
 \operatorname{Tens}(\lambda,\delta,u)\cong 
 \Pi^{\mathsf r}\bigl(F(t^\alpha A_{1,n},\mathsf L(\mu,h))^\lambda\bigr)
\]
given by
\begin{align*}
 t^m       &\longmapsto\Pi^{\mathsf r}w_m
            &&(m\in\Z),\\
 t^m\theta &\longmapsto(-1)^{\mathsf r}\Pi^{\mathsf r}w'_m
            &&(m\in\Z,\ n=2\mathsf r+1).
\end{align*}
\end{proof}

\begin{theorem}\label{thm:cuspidal-realization}
Let \(\lambda\in P_{\mathfrak{so}}^+\) satisfy
\cref{eq:cuspidal-admissible-weights}, let \(\delta\in\C\), and let
\(u\in\C/\Z\). Put
\[
 \mu=\lambda-\sum_{a=1}^{\mathsf r}\varepsilon_a,
 \qquad
 h=2\delta-\mathsf r,
\]
and choose \(\alpha\in\C\) such that \(\alpha+\delta\in u\).
Then \(\mu\in P_{\mathfrak{so}}^+\), and the following
isomorphisms hold as \(\mathcal K(n)\)-modules.

\begin{enumerate}
\item
If \(\mu=0\) and \(h=0\), then
\[
 V_{\mathrm{NS}}(\lambda,\delta,u)
 \cong
 \begin{cases}
  \Pi^{\mathsf r}(A_{1,n}/\C),
     & \alpha\in\Z,\\[2pt]
  \Pi^{\mathsf r}(t^\alpha A_{1,n}),
     & \alpha\notin\Z.
 \end{cases}
\]

\item
If \((\mu,h)=(k\varepsilon_1,k)\) for some \(k\in\Z_{\geq1}\),
then
\[
 V_{\mathrm{NS}}(\lambda,\delta,u)
 \cong \Pi^{\mathsf r+1}B_{k+1}^+(t^\alpha A_{1,n}).
\]

\item
If \((\mu,h)=(k\varepsilon_1,-k-n+2)\) for some \(k\in\Z_{\geq0}\),
then
\[
 V_{\mathrm{NS}}(\lambda,\delta,u)
 \cong \Pi^{\mathsf r}B_k^-(t^\alpha A_{1,n}).
\]

\item
In all other cases,
\[
 V_{\mathrm{NS}}(\lambda,\delta,u)
 \cong \Pi^{\mathsf r}F(t^\alpha A_{1,n},\mathsf L(\mu,h)).
\]
\end{enumerate}
\end{theorem}

\begin{proof}
Since \(\mu_a=\lambda_a-1\) for \(1\leq a\leq\mathsf r\), the condition \cref{eq:cuspidal-admissible-weights} gives
\begin{align*}
 \mu_a-\mu_{a+1}
   &=\lambda_a-\lambda_{a+1}
   &&(1\leq a<\mathsf r),\\
 \mu_{\mathsf r-1}+\mu_{\mathsf r}
   &=\lambda_{\mathsf r-1}+\lambda_{\mathsf r}-2
   &&(n=2\mathsf r),\\
 2\mu_{\mathsf r}
   &=2\lambda_{\mathsf r}-2
   &&(n=2\mathsf r+1).
\end{align*}
Hence
\(\mu\in P_{\mathfrak{so}}^+\).

Let
\(v_{\mu,h}\) be a nonzero even highest-weight vector of
\(\mathsf L(\mu,h)\), and put
\[
 \zeta_a=\xi_{2a-1}-\mathrm i\xi_{2a}
 \quad(1\leq a\leq\mathsf r),\qquad
 \Omega=\zeta_1\cdots\zeta_{\mathsf r},\qquad
 w_0=t^\alpha\Omega\otimes v_{\mu,h}.
\]
By \cref{prop:cuspidal-highest-component} and its proof, the
\(\mathcal K(n)^0\)-module isomorphism
\[
 \operatorname{Tens}(\lambda,\delta,u)
 \longrightarrow
 \Pi^{\mathsf r}
 \bigl(F(t^\alpha A_{1,n},\mathsf L(\mu,h))^\lambda\bigr)
\]
sends \(1\) to \(\Pi^{\mathsf r}w_0\), and
\(\mathcal K(n)^+\cdot F(t^\alpha A_{1,n},\mathsf L(\mu,h))^\lambda=0\).
Thus there is a surjection
\[
 M_{\mathrm{NS}}(\lambda,\delta,u)
 \longrightarrow
 \Pi^{\mathsf r}\bigl(U(\mathcal K(n))\cdot w_0\bigr).
\]
Consequently, for every simple quotient \(S\) of
\(U(\mathcal K(n))\cdot w_0\), uniqueness of the simple quotient
of \(M_{\mathrm{NS}}(\lambda,\delta,u)\) gives
\[
 V_{\mathrm{NS}}(\lambda,\delta,u)\cong\Pi^{\mathsf r}S.
\]

For \textup{(1)} and \textup{(2)}, write
\((\mu,h)=(k\varepsilon_1,k)\), where \(k\geq0\).
By \cref{l1}, we may take
\[
 \mathsf L(k\varepsilon_1,k)=\mathsf H_k(k),\qquad
 v_{\mu,h}=g_k\coloneqq(z_1-\mathrm i z_2)^k.
\]
A direct calculation shows that \(d_k^+(w_0)\ne0\).
By
\cref{cor:positive-simple-quotient,prop:derived-n4-positive},
the quotient
\[
 F(t^\alpha A_{1,n},\mathsf H_k(k))/\ker d_k^+
 \cong\Pi B_{k+1}^+(t^\alpha A_{1,n})
\]
is simple. The image of \(w_0\) generates this quotient, so
\[
 V_{\mathrm{NS}}(\lambda,\delta,u)
 \cong\Pi^{\mathsf r+1}B_{k+1}^+(t^\alpha A_{1,n}).
\]
This proves \textup{(2)}. 

For \(k=0\), we have
\(F(t^\alpha A_{1,n},\mathsf H_0(0))=t^\alpha A_{1,n}\), and
\begin{align*}
 \ker d_0^+
 &=\left\{p\in t^\alpha A_{1,n}\ \middle|\
     \frac{\partial(p)}{\partial t}=0,\quad
     \frac{\partial(p)}{\partial\xi_i}=0
     \quad(1\leq i\leq n)\right\}\\
 &=
 \begin{cases}
  \C, & \alpha\in\Z,\\
  0,  & \alpha\notin\Z.
 \end{cases}
\end{align*}
Thus we obtain
\[
 V_{\mathrm{NS}}(\lambda,\delta,u)
 \cong \Pi^{\mathsf r}\bigl(t^\alpha A_{1,n}/\ker d_0^+\bigr)
 \cong
 \begin{cases}
  \Pi^{\mathsf r}(A_{1,n}/\C), & \alpha\in\Z,\\[2pt]
  \Pi^{\mathsf r}(t^\alpha A_{1,n}), & \alpha\notin\Z,
 \end{cases}
\]
which proves \textup{(1)}.

For \textup{(3)}, let
\((\mu,h)=(k\varepsilon_1,-k-n+2)\), where \(k\geq0\).
Again take \(v_{\mu,h}=g_k\), so that
\(w_0=t^\alpha\Omega\otimes g_k\). Since
\[
 (\mathscr D_1-\mathrm i\mathscr D_2)
 \left(\frac{\xi_1+\mathrm i\xi_2}{2}\right)=1,
 \qquad
 (\mathscr D_1-\mathrm i\mathscr D_2)(t^\alpha\Omega)=0,
\]
the definition of \(d_{k+1}^-\) gives
\begin{align*}
 d_{k+1}^-\left(
   \frac{\xi_1+\mathrm i\xi_2}{2}\,t^\alpha\Omega
   \otimes g_{k+1}\right)
 &=(k+1)(\mathscr D_1-\mathrm i\mathscr D_2)
   \left(\frac{\xi_1+\mathrm i\xi_2}{2}\,t^\alpha\Omega\right)
   \otimes g_k\\
 &=(k+1)w_0.
\end{align*}
Thus \(0\ne w_0\in B_k^-(t^\alpha A_{1,n})\). By
\cref{prop:negative-unique-simple-image,prop:derived-n4-negative},
this submodule is simple. Hence
\[
 U(\mathcal K(n))\cdot w_0=B_k^-(t^\alpha A_{1,n}),
\]
which proves \textup{(3)}.

Finally, in case \textup{(4)},
\cref{cor:finite-coefficient-exceptions,cor:derived-n4-highest-weights}
imply that \(F(t^\alpha A_{1,n},\mathsf L(\mu,h))\) is simple.
Therefore
\[
 U(\mathcal K(n))\cdot w_0
 =F(t^\alpha A_{1,n},\mathsf L(\mu,h)),
\]
and \textup{(4)} follows.
\end{proof}

\begin{theorem}\label{thm:cuspidal-module-list}
Up to parity change, the simple
cuspidal \(\mathcal K(n)\)-modules are precisely the following.
\begin{enumerate}
\item
The module \(A_{1,n}/\C\) and the modules \(t^\alpha A_{1,n}\)
with \(\alpha\in\C\setminus\Z\).

\item $B_k^+(t^\alpha A_{1,n})$, where $\alpha\in\C,\ k\geq2$.

\item $B_k^-(t^\alpha A_{1,n})$, where $\alpha\in\C,\ k\geq0$.

\item
\(F(t^\alpha A_{1,n},\mathsf L(\mu,h))\),
where \(\alpha,h\in\C\), \(\mu\in P_{\mathfrak{so}}^+\), and
\[
 (\mu,h)\notin
 \bigl\{(k\varepsilon_1,k),\ (k\varepsilon_1,-k-n+2)
        \mid k\in\Z_{\geq0}\bigr\}.
\]
\end{enumerate}
\end{theorem}

\vspace*{10pt}
\noindent{\large\bf Acknowledgments}

  R. L\"{u} is partially supported by National Natural Science Foundation of China (Grant No. 12271383). 

\phantomsection


\addcontentsline{toc}{section}{References}
\begin{thebibliography}{99}
\setlength{\itemsep}{2pt}

\bibitem{BalibanuVanDeLeur}
D. Bălibanu and J. van de Leur,
{\em Irreducible Highest Weight Representations of the Simple
$n$-Lie Algebra},
Transformation Groups, vol.~17, no.~3, 2012, pp.~593--613;
erratum, vol.~21, no.~1, 2016, p.~297.

\bibitem{CaiLu}
Y.-a.~Cai and R.~L\"u,
{\em Classification of simple quasifinite modules for contact
superconformal algebras with \(N\ne4\)},
preprint, arXiv:2501.04230v1 [math.RT], 2025.

\bibitem{ChenLiuYang}
H.~Chen, M.~Liu and Y.~Yang,
{\em Finite conformal models and the Kac--van de Leur conjecture},
preprint, arXiv:2611.29212, 2026.

\bibitem{Dzhumadildaev}
A.~S.~Dzhumadil'daev,
{\em Representations of Vector Product $n$-Lie Algebras},
Communications in Algebra, vol.~32, no.~9, 2004, pp.~3315--3326.

\bibitem{Etingof}
P.~Etingof,
{\em Lie Groups and Lie Algebras},
AMR Research Monographs, vol.~4,
Association for Mathematical Research, 2024.

\bibitem{FattoriKac}
D.~Fattori and V.~G.~Kac,
{\em Classification of finite simple Lie conformal superalgebras},
Journal of Algebra, vol.~258, no.~1, 2002, pp.~23--59.

\bibitem{GukovMartinecMooreStrominger}
S.~Gukov, E.~Martinec, G.~Moore and A.~Strominger,
{\em Search for a holographic dual to
\(\mathrm{AdS}_3\times S^3\times S^3\times S^1\)},
Advances in Theoretical and Mathematical Physics, vol.~9, no.~3, 2005,
pp.~435--525.

\bibitem{HeluaniKac}
R.~Heluani and V.~G.~Kac,
{\em Supersymmetric vertex algebras},
Communications in Mathematical Physics, vol.~271, 2007,
pp.~103--178.

\bibitem{HuLuWang}
J.~Hu, R.~L\"u and X.~Wang,
{\em Simple modules over the superconformal algebra
\(\mathcal S'(1,n)\)},
preprint, arXiv:2606.14099, 2026.

\bibitem{KacVanDeLeur}
V.~G.~Kac and J.~W.~van de Leur,
{\em On classification of superconformal algebras},
in {\em Strings '88},
S.~J.~Gates, Jr., C.~R.~Preitschopf and W.~Siegel (eds.),
World Scientific, 1989, pp.~77--106.

\bibitem{Larsson1992}
T.~A.~Larsson,
{\em Conformal fields: A class of representations of
\(\operatorname{Vect}(N)\)},
International Journal of Modern Physics A, vol.~7, 1992,
pp.~6493--6508.

\bibitem{Larsson2001}
T.~A.~Larsson,
{\em Structures Preserved by Consistently Graded Lie Superalgebras},
preprint, arXiv:math-ph/0106004v2, 2001.

\bibitem{MartinezMathieuZelmanov}
C.~Mart\'inez, O.~Mathieu and E.~Zelmanov,
{\em Cuspidal modules over superconformal algebras of rank $\geq1$},
preprint, arXiv:2505.20974v1 [math.RT], 2025.

\bibitem{NeveuSchwarz}
A.~Neveu and J.~H.~Schwarz,
{\em Factorizable dual model of pions},
Nuclear Physics B, vol.~31, 1971, pp.~86--112.

\bibitem{Ramond}
P.~Ramond,
{\em Dual theory for free fermions},
Physical Review D, vol.~3, 1971, pp.~2415--2418.

\bibitem{Schoutens}
K.~Schoutens,
{\em \(O(N)\)-extended superconformal field theory in superspace},
Nuclear Physics B, vol.~295, 1988, pp.~634--652.

\bibitem{Shen1986}
G.~Shen,
{\em Graded modules of graded Lie algebras of Cartan type.
I. Mixed products of modules},
Scientia Sinica, Series A, vol.~29, no.~6, 1986, pp.~570--581.

\bibitem{XueWang}
Y.~Xue and Y.~Wang,
{\em Tensor modules over Witt superalgebras},
Science China Mathematics, vol.~66, no.~7, 2023,
pp.~1429--1448.

\end{thebibliography}
\end{document}